\documentclass[11pt,a4paper,reqno]{amsart}
\usepackage[T1]{fontenc}
\usepackage{lmodern}

\usepackage[margin=2.55cm]{geometry}
\usepackage{amssymb}
\usepackage{enumitem}
\usepackage{xcolor}
\usepackage[colorlinks=true,linkcolor=blue!45!black,citecolor=blue!45!black,urlcolor=blue!45!black]{hyperref}

\newtheorem{theorem}{Theorem}[section]
\newtheorem{proposition}[theorem]{Proposition}
\newtheorem{lemma}[theorem]{Lemma}
\newtheorem{corollary}[theorem]{Corollary}
\theoremstyle{definition}
\newtheorem{definition}[theorem]{Definition}
\newtheorem{remark}[theorem]{Remark}
\numberwithin{equation}{section}

\newcommand{\R}{\mathbb{R}}
\newcommand{\C}{\mathbb{C}}
\newcommand{\D}{\mathbb{D}}
\newcommand{\Sone}{\mathbb{S}^1}
\newcommand{\T}{\R/2\pi\mathbb{Z}}
\newcommand{\Om}{\Omega}
\newcommand{\eps}{\varepsilon}
\newcommand{\dd}{\,\mathrm{d}}
\newcommand{\pd}{\partial}
\newcommand{\dbar}{\partial_{\bar z}}
\newcommand{\dzb}{\partial_{\bar\zeta}}
\newcommand{\cA}{\mathcal{A}}
\newcommand{\cK}{\mathcal{K}}
\newcommand{\cR}{\mathcal{R}}
\newcommand{\cU}{\mathcal{U}}
\newcommand{\QK}{Q_K}
\newcommand{\kK}{\kappa_K}
\newcommand{\rK}{\rho_K}
\newcommand{\xK}{x_K}
\newcommand{\xO}{x_\Om}
\DeclareMathOperator{\dist}{dist}
\DeclareMathOperator{\diam}{diam}
\DeclareMathOperator{\tr}{tr}
\DeclareMathOperator{\Div}{div}
\DeclareMathOperator{\supp}{supp}
\DeclareMathOperator{\wind}{wind}
\DeclareMathOperator{\re}{Re}
\DeclareMathOperator{\im}{Im}

\title[Uniqueness for the planar Lane--Emden equation]{Uniqueness of positive solutions of the planar Lane--Emden equation on bounded convex domains}

\author[D.~Bartolucci]{Daniele Bartolucci}
\address[D.~Bartolucci]{Department of Mathematics, University of Rome ``Tor Vergata'',\newline Via della Ricerca Scientifica 1, 00133 Rome, Italy}
\email{bartoluc@axp.mat.uniroma2.it}

\author[P.~Cosentino]{Paolo Cosentino}
\address[P.~Cosentino]{Department of Mathematics, University of Rome ``Tor Vergata'',\newline Via della Ricerca Scientifica 1, 00133 Rome, Italy}
\email{paolocosentino97@gmail.com}
\email{cosentino.research@gmail.com}

\author[R.~Dutta]{Ramya Dutta}
\address[R.~Dutta]{Institute of Mathematics, Polish Academy of Sciences (IMPAN), ul.~\'Sniadeckich 8, 00-656 Warsaw, Poland}
\email{rdutta@impan.pl}

\author[P.-D.~Thizy]{Pierre-Damien Thizy}
\address[P.-D.~Thizy]{Institut Camille Jordan, Universit\'e Claude Bernard Lyon~1, B\^atiment Braconnier, 21 avenue Claude Bernard, 69622 Villeurbanne Cedex, France}
\email{pierre-damien.thizy@univ-lyon1.fr}


\begin{document}

\begin{abstract}
We prove that, for every bounded convex domain $\Om\subset\R^2$ and every $p>1$, the Lane--Emden problem
\[
-\Delta u=u^p,\quad u>0\ \text{ in }\Om,\qquad u=0\ \text{ on }\pd\Om,
\]
has exactly one solution. No regularity or symmetry of $\pd\Om$ is assumed. This proves the planar uniqueness conjecture formulated by Dancer (1988). More precisely, we show that every solution is a ground state. Consequently every solution has Morse index one, is nondegenerate, and $u^{-(p-1)/2}$ is strictly convex; in particular every solution is quasiconcave. For smooth, positively curved boundaries the solution is compared with the ground state of a convex domain that has the same flux measure on the circle of normal directions. For general convex domains we compare solutions on approximating annuli and pass to the limit.
\end{abstract}

\maketitle

\section{Introduction}

\subsection{Main results}

Let $\Om\subset\R^2$ be a bounded convex domain and let $p>1$. We consider the Lane--Emden problem
\begin{equation}\label{LE}
-\Delta u=u^p\ \text{ in }\Om,\qquad u>0\ \text{ in }\Om,\qquad u=0\ \text{ on }\pd\Om .
\end{equation}
A \emph{solution} of \eqref{LE} is a function in $C^2(\Om)\cap C^0(\overline\Om)$ that satisfies \eqref{LE} pointwise. Solutions coincide with the nonzero weak solutions $u\ge0$ in $H_0^1(\Om)$; see Lemma~\ref{lem:reg}\,(a) and (e).

When $\Om$ is a disc, Gidas, Ni and Nirenberg \cite{GNN79} proved that every solution is radial (see also \cite{BN91}). If $U$ is the radial profile normalized by $U(0)=1$, the solution with central value $A>0$ is $A\,U(A^{(p-1)/2}r)$ up to its first zero; hence the radius of the disc determines $A$, and the solution is unique. On the other hand, Dancer constructed nonconvex domains on which \eqref{LE} has several solutions, and conjectured that uniqueness holds on convex domains \cite{Dan88}. We prove this conjecture in the plane.

\begin{theorem}[Uniqueness]\label{thm:main}
Let $\Om\subset\R^2$ be a bounded convex domain. Then, for every $p>1$, problem \eqref{LE} has exactly one solution.
\end{theorem}

No regularity and no symmetry of $\pd\Om$ is assumed; the boundary may have corners and straight segments. Earlier results cover plane domains that are symmetric and convex in two orthogonal directions \cite{Dan88,DGP99}, exponents close to $1$ \cite{Lin94}, and large exponents on smooth convex plane domains \cite{DGIP19,GILY22}.

Theorem~\ref{thm:main} follows from a description of all solutions. Put $m=p+1$. For a bounded open set $D\subset\R^2$ let
\begin{equation}\label{quotient}
\cR_D(v)=\frac{\int_D|\nabla v|^2\dd x}{\bigl(\int_D|v|^m\dd x\bigr)^{2/m}},\qquad S(D)=\inf\bigl\{R_D(v):\ v\in H_0^1(D),\ v\neq0\bigr\}.
\end{equation}

\begin{definition}
A \emph{ground state} of $D$ is a function $V\in H_0^1(D)$ with $V>0$ in $D$, $-\Delta V=V^p$ weakly in $D$, and $\cR_D(V)=S(D)$.
\end{definition}

\begin{theorem}[Every solution is a ground state]\label{thm:gs}
Let $\Om\subset\R^2$ be a bounded convex domain and $p>1$. Every solution of \eqref{LE} is a ground state of $\Om$.
\end{theorem}

Every bounded domain has a ground state (Lemma~\ref{lem:min}), and on a bounded convex plane domain the ground state is unique \cite{Lin94,BF20}. Hence Theorem~\ref{thm:gs} implies Theorem~\ref{thm:main}. Moreover, the properties known for ground states now hold for every solution. We state two of them.

\begin{corollary}[Power concavity and quasiconcavity]\label{cor:convex}
Let $\Om$ be a bounded convex domain and $u$ the solution of \eqref{LE}. Then
\[
D^2\bigl(u^{-(p-1)/2}\bigr)(x)\ \text{ is positive definite for every }x\in\Om .
\]
In particular $u$ is quasiconcave, that is, its superlevel sets $\{u>t\}$ are convex, and $u$ has exactly one critical point.
\end{corollary}

Corollary~\ref{cor:convex} follows from Theorem~\ref{thm:gs} and the strict power concavity of ground states \cite{Lin94,GS25,GMS26} (Theorem~\ref{thm:known}). It should be compared with a theorem of Hamel, Nadirashvili and Sire \cite{HNS16}: there are smooth bounded convex domains $\Om\subset\R^2$ and functions $f$ such that the problem $-\Delta u=f(u)$ in $\Om$, $u=0$ on $\pd\Om$, has a positive solution which is not quasiconcave. Thus the quasiconcavity of positive solutions on convex plane domains depends on the nonlinearity. Corollary~\ref{cor:convex} shows that it holds for $f(u)=u^p$, $p>1$, for all solutions and on all convex plane domains.

\begin{corollary}[Morse index and nondegeneracy]\label{cor:morse}
Let $\Om$ be a bounded convex domain and $u$ the solution of \eqref{LE}. The operator $L=-\Delta-p\,u^{p-1}$ on $\Om$ with Dirichlet boundary condition has exactly one negative eigenvalue, counted with multiplicity, and $0$ is not an eigenvalue.
\end{corollary}

For ground states these spectral properties are known \cite{Lin94,BF20}; a complete proof is given in Appendix~\ref{app:morse}.

\subsection{Background}

\emph{Uniqueness.} Dancer proved uniqueness on plane domains that are symmetric and convex in two orthogonal directions \cite[Theorem~5]{Dan88}; Damascelli, Grossi and Pacella gave a proof based on the maximum principle \cite[Theorem~4.1]{DGP99} (see also \cite{PS03,Pac05}). Lin proved uniqueness for $p$ close to $1$ and, for every $p>1$, the uniqueness of the least-energy solution on smooth, strictly convex plane domains \cite{Lin94}. Brasco and Franzina extended the latter to every bounded convex plane domain \cite[Theorem~4.5 and the footnote on p.~34]{BF20}. On each smooth bounded convex plane domain, De Marchis, Grossi, Ianni and Pacella proved uniqueness for $p\ge p^*(\Om)$ \cite[Theorem~1.4]{DGIP19}, using the uniform bounds of Kamburov and Sirakov \cite{KS18}; Grossi, Ianni, Luo and Yan gave a second proof, based on the local uniqueness of one-peak solutions and on \cite{GT10}, in \cite{GILY22}. These results rest on the asymptotic analysis of \eqref{LE} as $p\to\infty$, for which we refer to \cite{RW94,RW96,AG04,DIP17,Thi19,DGIP18}, to the related works \cite{CL91,EMP06,Str84,Dru06,DT20}, and, for sign-changing solutions, to \cite{GGP13,DIP15,DIP16,EMP07,GI20} and the survey \cite{DIP19}.

\emph{Convexity of solutions.} The exponent $-(p-1)/2$ in Corollary~\ref{cor:convex} belongs to the theory of power concavity developed in particular by Kennington \cite{Ken85}. For \eqref{LE} it was previously known for ground states \cite{Lin94,GS25,GMS26}. The critical-point theorem of Cabr\'e and Chanillo \cite{CC98} applies to semistable solutions on positively curved plane domains; it cannot be used for \eqref{LE}, because the second variation at any solution $u$, tested on $u$, equals $(1-p)\int_\Om u^{p+1}\dd x<0$.

\subsection{Idea of the proof}

Let $u$ be a solution of \eqref{LE}. Assume first that $\pd\Om$ is of class $C^{3,\alpha}$ with positive curvature $\kappa$, and let $Q=-\pd_\nu u>0$ on $\pd\Om$. The proof of Theorem~\ref{thm:gs} then has three steps.

\medskip\noindent\textbf{1. A comparison domain.} We construct a convex domain $K$, with boundary curvature $\kK$, whose ground state $V$ satisfies
\[
\frac{(\pd_\nu V)^2}{\kK}=\frac{(\pd_\nu u)^2}{\kappa}\qquad\text{at boundary points of $K$ and $\Om$ with the same outward normal}
\]
(Proposition~\ref{prop:presc}). Equivalently, the measures $(\pd_\nu V)^2\dd s$ on $\pd K$ and $(\pd_\nu u)^2\dd s$ on $\pd\Om$ have the same image under the Gauss maps. Serrin's overdetermined problem \cite{Ser71} is the classical example of rigidity from boundary data; here the datum that determines the domain, up to translation, is the flux measure on the circle of normals (Theorem~\ref{thm:rigidflux}). This is a problem of Minkowski type; following Jerison \cite{Jer96} and Colesanti and Fimiani \cite{CF10}, we solve it by minimizing $S$ over convex bodies under a linear constraint on the support function. The Lagrange multiplier is computed with the Poho\v zaev identity \cite{Poh65}. A related sharp estimate for the normal derivative of the minimizer, for other exponents, is due to Frank and Larson \cite{FL24}.

\medskip\noindent\textbf{2. A pointwise comparison.} Since $V^{-(p-1)/2}$ is strictly convex, for each $x\in\Om$ exactly one translate and dilate of $V$ has the same value and the same gradient as $u$ at $x$. Following G\'alvez and Mira \cite{GM20} and Mira \cite{Mir18}, we subtract its Hessian at $x$ from $D^2u(x)$. The difference $E(x)$ is a symmetric trace-free matrix, and $F=E_{11}-iE_{12}$ satisfies $|\dbar F|\le C|F|$ up to the boundary. Hence either $F\equiv0$, or the zeros of $F$ are isolated and have positive index.

\medskip\noindent\textbf{3. An index argument.} The equality of the fluxes in Step~1 determines $F$ on $\pd\Om$: in the frame of the normal and the tangent, its two components are positive multiples of $X$ and of $(\log Q)'X+X'/\omega$, where $X$ is a real function on $\pd\Om$, $\omega=\frac{p+3}{p+1}$, and the prime is the derivative with respect to the normal angle. At a zero of $X$ the second component has the sign of $X'$, so the boundary curve winds at most $0$ times around the points $i\eps$, $\eps>0$, that it does not meet. On the other hand, after a conformal change of variables, the passage to the moving frame multiplies $F$ by a function with a double zero; by Step~2 and the argument principle, the winding number around $i\eps$ is then at least $2$ for small $\eps$, unless $F\equiv0$. Hence $F\equiv0$. In that case $u$ is a translate of $V$, hence a ground state.

\medskip
A boundary of class $C^{3,\alpha}$ whose curvature vanishes somewhere is treated by deforming $\Om$ and $u$ to positively curved domains with the implicit function theorem; when the linearized operator at $u$ has a kernel, additional boundary variations compensate for it (Section~\ref{subsec:flat}). For an arbitrary convex domain we keep $u$ on a smooth convex subdomain $D$ and approximate it only on the thin annulus $\Om\setminus D$, by solutions on smooth positively curved domains with the same values on $\pd D$. Their outer fluxes can be matched only up to a factor $e^{\ell\cdot n}$, $\ell\in\R^2$; the argument principle is then replaced by a degree count on the annulus and a bound for the negative part of a Jacobian (Sections~\ref{sec:annulus}--\ref{sec:general}). A detailed outline of all three stages is given in Section~\ref{sec:strategy}.

\emph{Tools.} We use the Cauchy transform from the theory of generalized analytic functions \cite{Vek62}, the boundary regularity of conformal maps \cite[Chapter~3]{Pom92}, the Dirichlet and Schauder estimates of \cite{GT01}, the $H^2$ estimate on convex domains \cite[Theorem~3.2.1.2]{Gri85}, support functions and surface area measures \cite{Sch14}, Rademacher's theorem and the area formula \cite{EG15}, and Aronszajn's unique continuation theorem \cite{Aro57}.

\subsection{Organization of the paper}

Section~\ref{sec:strategy} outlines the proof. Section~\ref{sec:prelim} contains preliminaries on minimizers, the stress identity and the flux measure. Section~\ref{sec:presc} constructs the comparison domain. Sections~\ref{sec:fit} and \ref{sec:bdry} study the difference of the Hessians and its boundary values. Section~\ref{sec:smooth} proves Theorem~\ref{thm:gs} for boundaries of class $C^{3,\alpha}$: a rigidity statement for two domains with equal flux measures (Theorem~\ref{thm:rigidflux}), the case of positive curvature (Theorem~\ref{thm:poscurv}), and the general case (Theorem~\ref{thm:smooth}). Sections~\ref{sec:annulus} and \ref{sec:general} prove Theorem~\ref{thm:gs} for arbitrary convex domains (Theorem~\ref{thm:general}); they do not use Section~\ref{sec:smooth}. Section~\ref{sec:proofs} contains the proofs of Theorem~\ref{thm:main} and Corollary~\ref{cor:convex}, and Appendix~\ref{app:morse} the proof of Corollary~\ref{cor:morse}.

\section*{AI statement}

At the beginning of September 2026 we uploaded 700 pages of our notes on this problem to ChatGPT. During the following two months we used ChatGPT intensively, in particular Astra~6.1 and Astra~6.2, and on 21 November 2026 we obtained a first complete answer to the uniqueness question. Since then we have been working to simplify the proof and to rewrite it in a more human-readable form. The text of the present version was reorganized and written out in detail with the help of Claude (Anthropic). In the meantime we learned that the preprint \cite{CLPZZ26} had been posted on arXiv. For this reason we are making the present, very preliminary, version available now. The more readable version that we were preparing will follow soon.

\section{Outline of the proof}\label{sec:strategy}

\subsection{Notation}

Throughout the paper $p>1$ is fixed and
\begin{equation}
m=p+1,\quad a=\frac{p-1}{2},\quad \gamma=\frac1a=\frac{2}{p-1},\quad b=\frac{a}{a+1}=\frac{p-1}{p+1},\quad \omega=2-b=\frac{p+3}{p+1}.
\end{equation}
We shall use the relations $\gamma p=\gamma+2$, $\gamma a=1$ and $(\gamma+1)b=1$. We write $n(\theta)=(\cos\theta,\sin\theta)$ and $\tau(\theta)=(-\sin\theta,\cos\theta)$, so that $n'=\tau$ and $\tau'=-n$.

\subsection{Stage A: boundary of class $C^{3,\alpha}$ with positive curvature (Sections~\ref{sec:prelim}--\ref{sec:smooth})}

Let $u$ be a solution of \eqref{LE} on such a domain $\Om$.

\medskip\noindent\textbf{Step 1: the flux measure (Section~\ref{sec:prelim}).} For a convex domain $D$ and a function $v$ vanishing on $\pd D$, the \emph{flux measure} $\mu_v$ is the image of the measure $(\pd_\nu v)^2\dd s$ on $\pd D$ under the Gauss map $\nu:\pd D\to\Sone$:
\begin{equation}\label{fluxdef}
\int_{\Sone}g\dd\mu_v=\int_{\pd D}g(\nu(x))\,(\pd_\nu v(x))^2\dd s(x)\qquad(g\in C(\Sone)).
\end{equation}
Since $\pd\Om$ has positive curvature, each angle $\theta$ is the normal angle of exactly one point $\xO(\theta)\in\pd\Om$. With $Q(\theta)=-\pd_\nu u(\xO(\theta))>0$ and $\kappa(\theta)$ the curvature at $\xO(\theta)$,
\[
\dd\mu_u=\frac{Q(\theta)^2}{\kappa(\theta)}\dd\theta ,\qquad \int_{\Sone}n\dd\mu_u=0 .
\]
The second relation is a consequence of the stress identity (Lemma~\ref{lem:stress}).

\medskip\noindent\textbf{Step 2: a ground state with the same flux measure (Section~\ref{sec:presc}).} Proposition~\ref{prop:presc} provides a convex body $K$ with $C^3$ boundary of positive curvature and a ground state $V$ of its interior such that $\mu_V=\mu_u$. With $\xK(\theta)$, $\kK(\theta)$ and $\QK(\theta)=-\pd_\nu V(\xK(\theta))$ defined as for $\Om$, this means
\begin{equation}\label{intro:meas}
\frac{\QK(\theta)^2}{\kK(\theta)}=\frac{Q(\theta)^2}{\kappa(\theta)}\qquad\text{for all }\theta .
\end{equation}
The body is obtained by minimizing $S$ over polygons with prescribed side normals $n_i$ under the constraint $\sum_im_ih_P(n_i)=1$, where $h_P$ is the support function and $\sum_im_i\delta_{n_i}$ approximates $\mu_u$. The Euler--Lagrange equation says that the flux of the minimizer through the $i$-th side is proportional to $m_i$. A limit of such polygons, suitably dilated, is $K$. Only the existence of $K$ is used, not its uniqueness.

\medskip\noindent\textbf{Step 3: the fitted model (Section~\ref{sec:fit}).} By Theorem~\ref{thm:known}, $W=V^{-a}$ has positive definite Hessian in $K^\circ$; it tends to $+\infty$ at $\pd K$. Hence $\nabla W:K^\circ\to\R^2$ is a diffeomorphism. It follows that for each $x\in\Om$ there is exactly one pair $(r,c)\in(0,\infty)\times\R^2$ such that
\[
V_{r,c}(y)=r^{-\gamma}\,V\Bigl(\frac{y-c}{r}\Bigr),\qquad\text{which solves }-\Delta V_{r,c}=V_{r,c}^p,
\]
has the same value and the same gradient as $u$ at $y=x$. We set
\[
E(x)=D^2u(x)-D^2V_{r,c}(x)\quad\text{with }(r,c)=(r(x),c(x)),\qquad F=E_{11}-iE_{12}.
\]
The matrix $E$ is symmetric, and trace-free because $\Delta u(x)=-u(x)^p=\Delta V_{r,c}(x)$.

\medskip\noindent\textbf{Step 4: a Cauchy--Riemann inequality (Section~\ref{sec:fit}).} The Hessian of the fitted model depends only on the data $(t,\xi)=(u(x),\nabla u(x))$; call it $B(t,\xi)$. Differentiating $D^2v=B(v,\nabla v)$, valid for every model $v=V_{r,c}$, and comparing with the same computation for $u$ gives $\Div E=-(D_\xi B)\,E$. In complex notation this reads $|\dbar F|\le C|F|$. Consequently $F$ either vanishes identically or has isolated zeros of positive index (Corollary~\ref{cor:index}). The constant is uniform up to $\pd\Om$, and $F$ is continuous on $\overline\Om$, because $B$ is of class $C^1$ up to boundary data (Lemma~\ref{lem:bdryB}).

\medskip\noindent\textbf{Step 5: boundary values (Section~\ref{sec:bdry}).} Put $\lambda=\QK/Q$ and $X=1-\lambda^\omega$. On $\pd\Om$ the fitted scale is $r=\lambda^b$, and \eqref{intro:meas} gives $\kK/\kappa=\lambda^2$. Differentiating the boundary conditions along $\pd\Om$ and along the boundary of the fitted model yields (Lemmas~\ref{lem:bdryF} and \ref{lem:tilt}), with $'=\dd/\dd\theta$,
\begin{equation}\label{intro:bdry}
e^{2i\theta}F(\xO(\theta))=Q\kappa\,\Bigl(X+i\Bigl[(\log Q)'X+\frac{X'}{\omega}\Bigr]\Bigr).
\end{equation}
Thus, at a zero of $X$, the imaginary part of the right-hand side has the sign of $X'$.

\medskip\noindent\textbf{Step 6: two computations of a winding number (Section~\ref{sec:smooth}).} Let $\varphi:\D\to\Om$ be a conformal map of the unit disc. On $|\zeta|=1$ the outward normal at $\varphi(\zeta)$ is $e^{i\theta}=\zeta\varphi'(\zeta)/|\varphi'(\zeta)|$, and $\theta$ increases with $\arg\zeta$. By the similarity principle with a multiplier that is real on the circle (Lemma~\ref{lem:mult}), there is a continuous $P$, real on $\pd\D$, such that
\[
\mathcal B(\zeta)=\zeta^2\,e^{-P(\zeta)}\,\varphi'(\zeta)^2\,F(\varphi(\zeta))
\]
is holomorphic in $\D$. By \eqref{intro:bdry}, on the circle $\mathcal B=c\,\bigl(X+i[(\log Q)'X+X'/\omega]\bigr)$ with $c>0$. Suppose $F\not\equiv0$. Then $\mathcal B$ has a zero of order at least $2$ at $0$, and by the argument principle the curve $\mathcal B(\pd\D)$ winds at least twice around $i\eps$ for suitable small $\eps>0$. On the other hand, this curve meets the half-line $\{iy:y>\eps\}$ only at parameters where $X=0$ and $X'>0$, and there $\re\mathcal B$ increases; every crossing is clockwise, so the winding number is at most $0$. This contradiction proves $F\equiv0$.

\medskip\noindent\textbf{Conclusion of Stage A.} If $F\equiv0$, then $u$ and its fitted model agree to second order at every point; differentiating the fitting relations shows that $(r,c)$ is constant, so $u=V_{r,c}$ and $\Om=c+rK^\circ$ (Lemma~\ref{lem:rigid}). Hence $u$ is a ground state of $\Om$. Steps 3--6 are stated as a rigidity theorem for a pair $(\Om,u)$, $(K,V)$ with $\mu_V=\mu_u$ (Theorem~\ref{thm:rigidflux}); Step~2 supplies such a pair.

\medskip\noindent\textbf{Role of the hypotheses in Stage A.} Positive curvature makes the normal angle a global coordinate on $\pd\Om$ and gives $\mu_u$ a positive density, which in turn gives $\pd K$ positive curvature. The $C^{3,\alpha}$ regularity makes this density $C^{1,\delta}$; then $\pd K\in C^{3,\delta'}$ and $V\in C^3(K)$, which is used for the uniform constant in Step~4 and for $X\in C^1$ in Step~6.

\subsection{Stage B: boundary of class $C^{3,\alpha}$, curvature possibly zero (Section~\ref{subsec:flat})}

Let $0\in\Om$ and let $q$ be the gauge of $\Om$. For $t\ge0$ the map
\[
T_t(x)=\frac{2x}{1+\sqrt{1+4t|x|^2}}
\]
sends $\Om$ onto $\{y:\ q(y)+t|y|^2<1\}$, a convex domain whose boundary has positive curvature if $t>0$. A solution $u$ on $\Om$ is continued to solutions on nearby positively curved domains by the implicit function theorem. The linearization $L=-\Delta-pu^{p-1}$ may have a kernel $N$ of dimension $d>0$. In that case the domain is deformed in addition by $d$ vector fields $Y_1,\dots,Y_d$ supported near an arc of positive curvature, chosen such that the matrix $\bigl(\int_{\pd\Om}(Y_i\cdot\nu)\,\pd_\nu u\,\pd_\nu\phi_j\dd s\bigr)_{i,j}$ is invertible for a basis $(\phi_j)$ of $N$; this is possible by unique continuation. The continued solutions are ground states by Stage~A, and the quotient \eqref{quotient} depends continuously on the deformation. Hence $\cR_\Om(u)=S(\Om)$.

\subsection{Stage C: arbitrary convex domains (Sections~\ref{sec:annulus}--\ref{sec:general})}

Stage C uses the tools of Steps~1--5 but neither Step~6 nor Stage~B.

\medskip\noindent\textbf{Step C1: approximation on an annulus.} Fix a solution $u$ on $\Om$, a smooth convex domain $D$ with $\overline D\subset\Om$ such that $\Om\setminus D$ is thin, and smooth convex domains $\Om_j\to\Om$ with positively curved boundaries. On $A_j=\Om_j\setminus\overline D$ the problem $-\Delta u_j=u_j^p$, $u_j=u$ on $\pd D$, $u_j=0$ on $\pd\Om_j$, has a solution obtained by a contraction, because the first Dirichlet eigenvalue of a thin annulus is large; and $u_j\to u$ on $\Om\setminus D$. Nothing is solved inside $D$.

\medskip\noindent\textbf{Step C2: centering by a tilt.} The outer flux measures $\mu_j$ of $u_j$ converge weakly to $\mu_u$, which is centered, but $\mu_j$ need not be centered. There is a unique $\ell_j\in\R^2$ such that $e^{\ell_j\cdot n}\mu_j$ is centered, and $\ell_j\to0$. Proposition~\ref{prop:presc} gives bodies $K_j$ with ground states $V_j$ such that $\mu_{V_j}=e^{\ell_j\cdot n}\mu_j$. Along a subsequence $K_j\to K$ and $V_j\to V$, the ground state of $K$.

\medskip\noindent\textbf{Step C3: the boundary identity with a tilt.} If $\QK^2/\kK=e^{\ell\cdot n}Q^2/\kappa$, then, after a pointwise linear change of the real and imaginary parts with positive determinant, the boundary values \eqref{intro:bdry} become (Lemma~\ref{lem:tilt})
\[
g(\theta)=X(\theta)+i\bigl(X'(\theta)-\ell\cdot\tau(\theta)\bigr),\qquad X=1-\lambda^\omega e^{-\ell\cdot n}.
\]
Its winding number satisfies $\wind(g,\xi)\le1$ for almost every $\xi\in\C$ (Lemma~\ref{lem:outer}).

\medskip\noindent\textbf{Step C4: the annulus theorem (Theorem~\ref{thm:annulus}).} Let $\Gamma\subset A_j$ be a positively oriented $C^1$ Jordan curve enclosing $\overline D$, and let $A$ be the annulus between $\Gamma$ and $\pd\Om_j$. The linear change of Step~C3, extended to $\overline A$, turns $F=F[u_j,V_j]$ into a map $G$ with $\wind_\Gamma(G,0)=\wind_\Gamma(F,0)+2$. If $F\neq0$ on $\Gamma$ and $\wind_\Gamma(F,0)\ge0$, the degree of $G$ on $A$ at almost every small value $\xi$ is at most $1-2=-1$, so $\xi$ has a preimage at which $\det DG<0$. But $|\dbar F|\le C|F|$ implies $(\det DG)_-\le C|G|^2$, and the area formula gives $\pi\eps^2\le C\eps^2\,|\{0<|G|<\eps\}|=o(\eps^2)$, a contradiction.

\medskip\noindent\textbf{Step C5: conclusion.} If $F[u,V]\not\equiv0$ on $\Om$, its zeros are isolated and have positive index. Hence there is a Jordan curve $\Gamma\subset\Om\setminus\overline D$ around $D$ on which $F[u,V]\ne0$ and $\wind_\Gamma(F[u,V],0)\ge0$. Since $F[u_j,V_j]\to F[u,V]$ uniformly on $\Gamma$, the same holds for $F[u_j,V_j]$ when $j$ is large, which contradicts Step~C4. Therefore $F[u,V]\equiv0$. Lemma~\ref{lem:rigid} then gives $u=V_{r,c}$, and a comparison of flux moments at the end of the proof of Theorem~\ref{thm:general} gives $r=1$.

\section{Preliminaries}\label{sec:prelim}

A \emph{convex body} is a compact convex set $K\subset\R^2$ with nonempty interior $K^\circ$; we write $S(K)=S(K^\circ)$ and $\cR_K=\cR_{K^\circ}$. Its support function is $h_K(n)=\max_{x\in K}x\cdot n$ for $n\in\Sone$, and we also write $h_K(\theta)=h_K(n(\theta))$. For $c\in\R^2$ and $\rho>0$, $h_{c+\rho K}(n)=c\cdot n+\rho\,h_K(n)$. Functions in $H_0^1(D)$ are extended by zero outside $D$; this does not change the Dirichlet integral. $B_\rho(x)$ is the open disc of radius $\rho$ centred at $x$.

\subsection{Minimizers}

\begin{lemma}\label{lem:min}
Let $D\subset\R^2$ be a bounded domain.
\begin{enumerate}[label=\textup{(\alph*)},leftmargin=*]
\item $S(D)>0$, and there is $v\in H_0^1(D)$ with $v\ge0$, $\int_Dv^m\dd x=1$ and $\int_D|\nabla v|^2\dd x=S(D)$.
\item Every such $v$ is a weak solution of $-\Delta v=S(D)\,v^p$ and is positive in $D$.
\item $V=S(D)^{1/(p-1)}v$ is a ground state of $D$. Conversely, if $V$ is a ground state of $D$, then $v=V/\|V\|_{L^m(D)}$ is as in \textup{(a)}.
\item If $D\subset D'$, then $S(D')\le S(D)$. For $\rho>0$ and $c\in\R^2$,
\begin{equation}\label{scalingS}
S(c+\rho D)=\rho^{-4/m}S(D).
\end{equation}
\item If $V$ is a ground state of $D$, then $V_{r,c}(y)=r^{-\gamma}V((y-c)/r)$ is a ground state of $c+rD$.
\end{enumerate}
\end{lemma}

\begin{proof}
(a) $\cR_D$ is invariant under $v\mapsto tv$, $t\ne0$, and $\cR_D(|v|)=\cR_D(v)$. Take a minimizing sequence $v_j\ge0$ with $\int v_j^m=1$. It is bounded in $H_0^1(D)$ by Poincar\'e's inequality. Since the embedding $H_0^1(D)\hookrightarrow L^m(D)$ is compact in dimension two, a subsequence satisfies $v_j\rightharpoonup v$ in $H_0^1$ and $v_j\to v$ in $L^m$. Then $v\ge0$, $\int v^m=1$ and $\int|\nabla v|^2\le\liminf_j\int|\nabla v_j|^2=S(D)$, so $v$ is a minimizer. $S(D)>0$ by the Sobolev inequality $\|v\|_{L^m(D)}\le C\|\nabla v\|_{L^2(D)}$.

(b) Let $\phi\in C_c^\infty(D)$, $A(t)=\int|\nabla(v+t\phi)|^2$ and $M(t)=\int|v+t\phi|^m$. Since $A(0)=S(D)$, $M(0)=1$ and $t\mapsto A(t)M(t)^{-2/m}$ is minimal at $t=0$,
\[
0=A'(0)-\frac{2S(D)}{m}M'(0)=2\int_D\nabla v\cdot\nabla\phi\dd x-2S(D)\int_Dv^{m-1}\phi\dd x .
\]
Thus $-\Delta v=S(D)v^p\ge0$ weakly, and $v>0$ by the strong maximum principle since $v\not\equiv0$.

(c) For $t>0$, $-\Delta(tv)=t^{1-p}S(D)(tv)^p$; the coefficient is $1$ exactly when $t^{p-1}=S(D)$. The converse holds because $\cR_D$ is invariant under multiplication by constants.

(d) The first claim follows by extending functions by zero. For the second, $v\mapsto v_\rho$, $v_\rho(y)=v((y-c)/\rho)$, is a bijection $H_0^1(D)\to H_0^1(c+\rho D)$ with
\[
\int_{c+\rho D}|\nabla v_\rho|^2\dd y=\int_D|\nabla v|^2\dd x,\qquad\int_{c+\rho D}|v_\rho|^m\dd y=\rho^2\int_D|v|^m\dd x ,
\]
so $\cR_{c+\rho D}(v_\rho)=\rho^{-4/m}\cR_D(v)$.

(e) By the computation in (d), $V_{r,c}$ minimizes $\cR_{c+rD}$. Moreover $\Delta V_{r,c}(y)=r^{-\gamma-2}(\Delta V)((y-c)/r)=-r^{-\gamma-2}V((y-c)/r)^p=-V_{r,c}(y)^p$, since $\gamma+2=\gamma p$.
\end{proof}

\subsection{Regularity and uniform bounds}

\begin{lemma}\label{lem:reg}
Let $D\subset\R^2$ be a bounded convex domain with $\diam D\le D_0$, let $\sigma>0$, and let $v\in H_0^1(D)$, $v\ge0$, $v\not\equiv0$, be a weak solution of $-\Delta v=\sigma v^p$. Put $M=\sigma\|v\|_{L^\infty(D)}^p$.
\begin{enumerate}[label=\textup{(\alph*)},leftmargin=*]
\item $v\in H^2(D)\cap C^\infty(D)\cap C^0(\overline D)$, $v>0$ in $D$ and $v=0$ on $\pd D$.
\item $\|v\|_{L^\infty(D)}\le C_1\,\sigma\,\|\nabla v\|_{L^2(D)}^p$ with $C_1=C_1(p,D_0)$.
\item For every $x\in D$, with $d_x=\dist(x,\pd D)$ and an absolute constant $C_2$,
\begin{equation}\label{lip}
0<v(x)\le MD_0\,d_x,\qquad|\nabla v(x)|\le C_2MD_0 .
\end{equation}
\item If $\pd D\in C^{3,\alpha}$ with $0<\alpha<1$, then $v\in C^{3,\delta}(\overline D)$ for $\delta=\min\{\alpha,p-1\}$.
\item Every solution of \eqref{LE} in the sense of Section~1 belongs to $H_0^1(\Om)$ and is a weak solution.
\end{enumerate}
\end{lemma}

\begin{proof}
(a) By the Sobolev embedding, $v\in L^{2p}(D)$, so $f=\sigma v^p\in L^2(D)$. On a bounded convex domain the solution in $H_0^1$ of $-\Delta z=f\in L^2$ belongs to $H^2$ \cite[Theorem~3.2.1.2]{Gri85}; hence $v\in H^2(D)\subset C^{0,1/2}(\overline D)$, and $v=0$ on $\pd D$ because its trace vanishes. Then $f$ is H\"older continuous and $v\in C^2(D)$ by interior Schauder estimates \cite{GT01}. The strong maximum principle gives $v>0$; then $v^p$ is as smooth as $v$, and $v\in C^\infty(D)$ by iteration.

(b) Fix $x_0\in D$, so that $D\subset B=B_{D_0}(x_0)$, and let $g\in H_0^1(B)\cap H^2(B)$ solve $-\Delta g=f\mathbf 1_D$. Then $g\ge0$, $g$ is continuous, and $\|g\|_{L^\infty(B)}\le C(D_0)\|f\|_{L^2(D)}$ by the $H^2$ estimate on $B$ and the embedding $H^2(B)\hookrightarrow C^0(\overline B)$. The function $g-v$ is harmonic in $D$, continuous on $\overline D$ and nonnegative on $\pd D$, hence $v\le g$. Finally $\|f\|_{L^2(D)}=\sigma\|v\|_{L^{2p}(D)}^p\le\sigma\bigl(C(p,D_0)\|\nabla v\|_{L^2(D)}\bigr)^p$ by the Sobolev inequality on $B$.

(c) Let $\ell$ be a supporting line of $D$ and $t(x)=\dist(x,\ell)$; then $0\le t\le D_0$ on $\overline D$. The function $\beta=MD_0t-\tfrac12Mt^2$ satisfies $-\Delta\beta=M\ge\sigma v^p=-\Delta v$ in $D$ and $\beta\ge0=v$ on $\pd D$, hence $v\le\beta\le MD_0\,t$ in $D$. Given $x\in D$, choose $y\in\pd D$ with $|x-y|=d_x$. A supporting line of $D$ at $y$ also supports $B_{d_x}(x)\subset D$ at $y$, so it is orthogonal to $x-y$ and $t(x)=d_x$. This proves the first part of \eqref{lip}. For the second, the interior gradient estimate for Poisson's equation \cite[Theorem~3.9]{GT01} on the disc $B_{d_x/2}(x)$, on which $v\le\tfrac32MD_0d_x$ and $|f|\le M$, gives with an absolute constant $C$
\[
\frac{d_x}{2}\,|\nabla v(x)|\le C\Bigl(\tfrac32MD_0d_x+\frac{d_x^2}{4}M\Bigr)\le\tfrac74\,C\,MD_0\,d_x .
\]

(d) By (c), $v$ is Lipschitz, so $f=\sigma v^p$ is Lipschitz on $\overline D$ and $v\in C^{2,\alpha}(\overline D)$ by the global Schauder estimate \cite[Theorem~6.14]{GT01}. Then $\nabla f=\sigma p\,v^{p-1}\nabla v\in C^{0,\delta}(\overline D)$, because $v^{p-1}\in C^{0,\min\{1,p-1\}}(\overline D)$. Hence $f\in C^{1,\delta}(\overline D)$ and $v\in C^{3,\delta}(\overline D)$ \cite[Theorem~6.19]{GT01}.

(e) Let $u$ be a solution of \eqref{LE} and let $z\in H_0^1(\Om)$ solve $-\Delta z=u^p\in L^\infty(\Om)$. By \cite[Theorem~3.2.1.2]{Gri85}, $z\in H^2(\Om)\subset C^0(\overline\Om)$ and $z=0$ on $\pd\Om$. Then $z-u$ is harmonic in $\Om$, continuous on $\overline\Om$ and zero on $\pd\Om$, so $u=z\in H_0^1(\Om)$.
\end{proof}

\begin{remark}\label{rem:uniform}
Let $v$ be a minimizer as in Lemma~\ref{lem:min}\,(a) on a convex domain $D$ with $\diam D\le D_0$ and $S(D)\le S_0$. Then $\sigma=S(D)$ and $\|\nabla v\|_{L^2}^2=S(D)$, so Lemma~\ref{lem:reg}\,(b),(c) give $\|v\|_\infty+\|\nabla v\|_\infty\le\Lambda$ with $\Lambda=\Lambda(p,D_0,S_0)$.
\end{remark}

\subsection{Functions vanishing outside a convex set}

\begin{lemma}\label{lem:zeroext}
Let $P$ be a convex body and $z\in H^1(\R^2)$ with $z=0$ a.e.\ outside $P$.
\begin{enumerate}[label=\textup{(\alph*)},leftmargin=*]
\item $z\in H_0^1(P^\circ)$.
\item If $D$ is a convex domain with $\overline D\subset P^\circ$ and $z=0$ a.e.\ in $D$, then $z\in H_0^1(P^\circ\setminus\overline D)$.
\end{enumerate}
\end{lemma}

\begin{proof}
(a) Translate so that $0\in P^\circ$. For $\lambda>1$ the function $z(\lambda\,\cdot)\in H^1(\R^2)$ vanishes a.e.\ outside the compact subset $\lambda^{-1}P$ of $P^\circ$, so its mollifications belong to $C_c^\infty(P^\circ)$ and $z(\lambda\,\cdot)\in H_0^1(P^\circ)$; and $z(\lambda\,\cdot)\to z$ in $H^1$ as $\lambda\downarrow1$.

(b) Translate so that $0\in D$. Choose $\chi_1\in C_c^\infty(P^\circ)$ with $\chi_1=1$ on a neighbourhood of $\overline D$ and $\chi_2\in C^\infty(\R^2)$ with $\chi_2=0$ near $\overline D$ and $\chi_2=1$ on $\supp(1-\chi_1)$. By (a) there are $\phi_k\in C_c^\infty(P^\circ)$ with $\phi_k\to(1-\chi_1)z$ in $H^1$; then $\chi_2\phi_k\in C_c^\infty(P^\circ\setminus\overline D)$ and $\chi_2\phi_k\to\chi_2(1-\chi_1)z=(1-\chi_1)z$. For $\lambda<1$ the function $(\chi_1z)(\lambda\,\cdot)$ vanishes a.e.\ on $\lambda^{-1}D$, which is a neighbourhood of $\overline D$, and outside $\lambda^{-1}\supp\chi_1$, which is a compact subset of $P^\circ$ for $\lambda$ close to $1$. Its mollifications belong to $C_c^\infty(P^\circ\setminus\overline D)$, and $(\chi_1z)(\lambda\,\cdot)\to\chi_1z$ in $H^1$ as $\lambda\uparrow1$.
\end{proof}

\subsection{The stress identity and the flux measure}

Let $D$ be a bounded convex domain. Its outward unit normal $\nu(x)$ is unique except at countably many points of $\pd D$ \cite[Section~2.2]{Sch14}. Let $\mathcal N\subset\overline D$ be relatively open with $\pd D\subset\mathcal N$, let $\sigma>0$, and let $v$ satisfy
\begin{equation}\label{collarclass}
v\in H^2(\mathcal N\cap D)\cap W^{1,\infty}(\mathcal N\cap D),\quad v\ge0,\quad-\Delta v=\sigma v^p\ \text{a.e.\ in }\mathcal N\cap D,\quad v=0\ \text{on }\pd D .
\end{equation}
For $\mathcal N=\overline D$ these are the functions of Lemma~\ref{lem:reg}. Since $v$ has zero trace on $\pd D$, its tangential derivative vanishes a.e.\ on $\pd D$, so that the trace of $\nabla v$ is
\begin{equation}\label{tracegrad}
\nabla v=(\pd_\nu v)\,\nu\qquad\text{a.e.\ on }\pd D ,
\end{equation}
and $|\pd_\nu v|\le\|\nabla v\|_{L^\infty}$. The flux measure $\mu_v$ is defined by \eqref{fluxdef}; it is a finite positive Borel measure on $\Sone$. A measure $\mu$ on $\Sone$ is called \emph{centered} if $\int_{\Sone}n\dd\mu(n)=0$.

\begin{lemma}[Stress identity]\label{lem:stress}
Let $D$, $\mathcal N$ and $v$ be as in \eqref{collarclass} and define on $\mathcal N\cap D$ the symmetric matrix field
\begin{equation}\label{stress}
T=\nabla v\otimes\nabla v+\Bigl(\frac{\sigma v^m}{m}-\frac{|\nabla v|^2}{2}\Bigr)I .
\end{equation}
Then $T\in H^1(\mathcal N\cap D)\cap L^\infty$, $\sum_i\pd_iT_{ij}=0$ a.e.\ for $j=1,2$, and for every Lipschitz vector field $Y:\overline D\to\R^2$ whose support is a compact subset of $\mathcal N$, with $(DY)_{ij}=\pd_jY_i$ and $A:B=\sum_{i,j}A_{ij}B_{ij}$,
\begin{equation}\label{stressid}
\int_{\pd D}(Y\cdot\nu)\,(\pd_\nu v)^2\dd s=2\int_{\mathcal N\cap D}T:DY\dd x .
\end{equation}
In particular, if $\mathcal N=\overline D$, then $\mu_v$ is centered and
\begin{equation}\label{center}
\int_{\Sone}n\dd\mu_v(n)=0,\qquad\int_{\Sone}h_D\dd\mu_v=\int_{\pd D}(x\cdot\nu)(\pd_\nu v)^2\dd s=\frac{4\sigma}{m}\int_Dv^m\dd x .
\end{equation}
\end{lemma}

\begin{proof}
Since $v$ and $\nabla v$ are bounded and $D^2v\in L^2$, the gradients $\nabla(v^m)=m\,v^{m-1}\nabla v$ and $\nabla(\pd_iv\,\pd_jv)$ belong to $L^2$; thus $T\in H^1\cap L^\infty$. Writing $v_i=\pd_iv$ and using $m-1=p$,
\[
\sum_i\pd_iT_{ij}=(\Delta v)v_j+\sum_iv_iv_{ij}+\sigma v^{m-1}v_j-\sum_kv_kv_{kj}=(\Delta v+\sigma v^p)\,v_j=0 .
\]
Let $Z_i=\sum_jT_{ij}Y_j$, extended by zero to $D\setminus\supp Y$. Then $Z\in H^1(D)$ and, by the symmetry of $T$, $\Div Z=\sum_{i,j}(\pd_iT_{ij})Y_j+\sum_{i,j}T_{ij}\pd_iY_j=T:DY$. On $\pd D$ we have $v=0$ and \eqref{tracegrad}, hence
\[
T\nu=(\pd_\nu v)^2\nu-\tfrac12(\pd_\nu v)^2\nu=\tfrac12(\pd_\nu v)^2\nu,\qquad Z\cdot\nu=Y\cdot T\nu=\tfrac12(Y\cdot\nu)(\pd_\nu v)^2 .
\]
The divergence theorem on the Lipschitz domain $D$ gives \eqref{stressid}. Let $\mathcal N=\overline D$. For $Y\equiv e_j$ the right-hand side vanishes, which is the first relation in \eqref{center}. For $Y(x)=x$ we have $T:DY=\tr T=|\nabla v|^2+2(\sigma v^m/m-|\nabla v|^2/2)=2\sigma v^m/m$, and $x\cdot\nu(x)=h_D(\nu(x))$ a.e.\ on $\pd D$; this is the second relation.
\end{proof}

\begin{lemma}[Scaling of the flux measure]\label{lem:scaleflux}
Let $D$, $v$ be as in Lemma~\ref{lem:reg}, $t,r>0$ and $c\in\R^2$. Then $\mu_{tv}=t^2\mu_v$, and for $v_{r,c}(y)=r^{-\gamma}v((y-c)/r)$ on $c+rD$,
\begin{equation}\label{scaleflux}
\mu_{v_{r,c}}=r^{-2\gamma-1}\mu_v .
\end{equation}
\end{lemma}

\begin{proof}
The first claim holds because $\pd_\nu(tv)=t\,\pd_\nu v$. At $y=c+rx\in\pd(c+rD)$ the normal is $\nu(x)$, $\pd_\nu v_{r,c}(y)=r^{-\gamma-1}\pd_\nu v(x)$ and $\dd s(y)=r\dd s(x)$. Hence $\int g(\nu)(\pd_\nu v_{r,c})^2\dd s(y)=r^{-2\gamma-2}\,r\int g(\nu)(\pd_\nu v)^2\dd s(x)$.
\end{proof}

\subsection{Normal-angle coordinates on a positively curved boundary}\label{subsec:normal}

Let $D$ be a bounded convex domain with $\pd D\in C^{k,\alpha}$, $k\ge2$, and curvature $\kappa>0$. Let $\Gamma(s)$ be the counterclockwise arclength parametrization of $\pd D$, of period $\ell=|\pd D|$, and let $\theta(s)$ be a continuous choice of the angle of the outward normal, $\nu(\Gamma(s))=n(\theta(s))$. Then $\Gamma'(s)=\tau(\theta(s))$, $\theta'(s)=\kappa(\Gamma(s))>0$ and $\theta(s+\ell)=\theta(s)+2\pi$. Hence $s\mapsto\theta$ has an inverse $s(\theta)$ of class $C^{k-1,\alpha}$, and
\begin{equation}\label{normalparam}
x_D(\theta)=\Gamma(s(\theta)),\qquad\frac{\dd x_D}{\dd\theta}=\frac{\tau(\theta)}{\kappa(\theta)},\qquad\kappa(\theta):=\kappa(x_D(\theta)),
\end{equation}
defines a $2\pi$-periodic parametrization of $\pd D$ by the normal angle, of class $C^{k-1,\alpha}$. For a function $v$ on $\overline D$ which is $C^1$ up to the boundary and vanishes on $\pd D$, put $\beta(\theta)=-\pd_\nu v(x_D(\theta))$. Since $\dd s=\dd\theta/\kappa$, definition \eqref{fluxdef} becomes
\begin{equation}\label{fluxdens}
\dd\mu_v=\frac{\beta(\theta)^2}{\kappa(\theta)}\dd\theta .
\end{equation}

\begin{lemma}\label{lem:datum}
Let $\Om$ be a bounded convex domain whose boundary is of class $C^{3,\alpha}$, $0<\alpha<1$, and has positive curvature, and let $u$ be a solution of \eqref{LE}. Then $u\in C^{3,\delta}(\overline\Om)$ for some $\delta\in(0,1)$, the function $Q(\theta)=-\pd_\nu u(\xO(\theta))$ is positive and of class $C^2$, and
\begin{equation}
\dd\mu_u=f_\Om(\theta)\dd\theta,\qquad f_\Om=\frac{Q^2}{\kappa}\in C^{1,\delta}(\T),\qquad f_\Om>0,\qquad\int_0^{2\pi}n(\theta)f_\Om(\theta)\dd\theta=0 .
\end{equation}
\end{lemma}

\begin{proof}
Regularity is Lemma~\ref{lem:reg}\,(d),(e). Here $\xO\in C^{2,\alpha}$ and $\kappa\in C^{1,\alpha}$ as functions of $\theta$, and $Q(\theta)=-\nabla u(\xO(\theta))\cdot n(\theta)$ with $\nabla u\in C^{2,\delta}(\overline\Om)$; hence $Q\in C^2$ and $f_\Om\in C^{1,\delta}$ after decreasing $\delta$ to at most $\alpha$. Hopf's lemma gives $Q>0$. The formula for $\mu_u$ is \eqref{fluxdens}, and the last relation is \eqref{center}.
\end{proof}

\subsection{Ground states on convex plane domains}

The following theorem is the only external result on \eqref{LE} used in the proofs.

\begin{theorem}[Ground states on convex plane domains]\label{thm:known}
Let $D\subset\R^2$ be a bounded convex domain and $p>1$.
\begin{enumerate}[label=\textup{(\roman*)},leftmargin=*]
\item $D$ has exactly one ground state $V$.
\item The function $V^{-a}$, $a=(p-1)/2$, satisfies
\begin{equation}
\xi^{T}D^2\bigl(V^{-a}\bigr)(y)\,\xi>0\qquad\text{for all }y\in D,\ \xi\in\R^2\setminus\{0\}.
\end{equation}
\end{enumerate}
\end{theorem}

For (i) in the stated generality we refer to Brasco and Franzina \cite[Theorem~4.5]{BF20}, who extend the proof of Lin \cite[Theorem~1]{Lin94} to domains with corners or flat sides. Statement (ii) is contained in \cite[Theorem~1.1]{GS25}: for $N=2$ and $q=p>1$, the ground state is strongly $\frac{1-p}{2}$-concave on every $D'\Subset D$, which means that $D^2(V^{-a})\ge c(D')I$ on $D'$ with $c(D')>0$. As explained after \cite[Remark~1.2]{GS25}, the strictness follows from the convexity of $V^{-a}$, proved by Lin \cite[Theorem~2]{Lin94}, and the constant rank theorem; a version of the latter that applies to this equation is \cite[Corollary~2.7]{GMS26}.

\section{A ground state with prescribed flux measure}\label{sec:presc}

\begin{proposition}\label{prop:presc}
Let $f\in C^{1,\delta}(\T)$, $0<\delta<1$, satisfy $f>0$ and $\int_0^{2\pi}n(\theta)f(\theta)\dd\theta=0$, and let $\dd\mu=f\dd\theta$. Then there are a convex body $K$ and a ground state $V$ of $K^\circ$ such that:
\begin{enumerate}[label=\textup{(\roman*)},leftmargin=*]
\item $\pd K$ is of class $C^{3,\delta'}$ for some $\delta'\in(0,1)$ and has positive curvature;
\item $\mu_V=\mu$; that is, in the notation of Section~\ref{subsec:normal}, with $\QK(\theta)=-\pd_\nu V(\xK(\theta))>0$,
\begin{equation}\label{measK}
\frac{\QK(\theta)^2}{\kK(\theta)}=f(\theta)\qquad\text{for all }\theta ;
\end{equation}
\item $K=\rho P$ and $V(y)=\rho^{-\gamma}S(P)^{1/(p-1)}v(y/\rho)$, where $P$ is a convex body with $\int_{\Sone}h_P\dd\mu=1$ which minimizes $S$ among all convex bodies $C$ with $\int_{\Sone}h_C\dd\mu=1$, $v$ is a minimizer on $P$ as in Lemma~\ref{lem:min}\,\textup{(a)}, and
\begin{equation}\label{rhoformula}
\rho=\Bigl(\frac4m\,S(P)^{\frac{p+1}{p-1}}\Bigr)^{1/(2\gamma+1)} .
\end{equation}
\end{enumerate}
\end{proposition}

The proposition asserts the existence of the pair $(K,V)$; uniqueness is not needed. Part (iii) is used only in Section~\ref{sec:general}. The proof occupies this section. We fix $f$ and $\mu$ as in the proposition and write
\[
f_{\min}=\min f>0,\qquad|\mu|=\mu(\Sone)=\int_0^{2\pi}f\dd\theta .
\]

\subsection{Discretization of the measure}

For an integer $N\ge8$ let $\delta_N=2\pi/N$ and $I_i=[(i-1)\delta_N,i\delta_N)$, $i=1,\dots,N$. Define
\begin{equation}
w_i=\int_{I_i}n(\theta)f(\theta)\dd\theta,\qquad m_i=|w_i|,\qquad n_i=\frac{w_i}{m_i},\qquad\mu_N=\sum_{i=1}^Nm_i\,\delta_{n_i}.
\end{equation}

\begin{lemma}\label{lem:discr}
\begin{enumerate}[label=\textup{(\alph*)},leftmargin=*]
\item $\mu(I_i)\cos\delta_N\le m_i\le\mu(I_i)$, and $n_i=n(\theta_i)$ with $(i-1)\delta_N<\theta_i<i\delta_N$.
\item $\sum_im_in_i=0$.
\item For $g\in C(\Sone)$ with modulus of continuity $\varpi_g$ in the angle,
\[
\Bigl|\int g\dd\mu_N-\int g\dd\mu\Bigr|\le|\mu|\bigl(\varpi_g(\delta_N)+\|g\|_\infty(1-\cos\delta_N)\bigr).
\]
In particular $\mu_N\rightharpoonup\mu$ weakly as $N\to\infty$.
\item There is $N_0$ such that for $N\ge N_0$ and every unit vector $e$,
$\ \sum_im_i(e\cdot n_i)_+\ge f_{\min}$.
\end{enumerate}
\end{lemma}

\begin{proof}
(a) Let $\bar\theta$ be the midpoint of $I_i$. Then $m_i\ge w_i\cdot n(\bar\theta)=\int_{I_i}\cos(\theta-\bar\theta)f\dd\theta\ge\mu(I_i)\cos\delta_N$, and $m_i\le\int_{I_i}|n|f=\mu(I_i)$. Moreover $w_i\cdot\tau((i-1)\delta_N)=\int_{I_i}\sin(\theta-(i-1)\delta_N)f\dd\theta>0$ and $w_i\cdot\tau(i\delta_N)=\int_{I_i}\sin(\theta-i\delta_N)f\dd\theta<0$, so the angle of $w_i$ lies strictly between $(i-1)\delta_N$ and $i\delta_N$.

(b) $\sum_im_in_i=\sum_iw_i=\int_0^{2\pi}nf\dd\theta=0$.

(c) $\int g\dd\mu_N-\int g\dd\mu=\sum_i\bigl[(m_i-\mu(I_i))g(n_i)+\int_{I_i}(g(n_i)-g(n(\theta)))f\dd\theta\bigr]$. By (a), $|m_i-\mu(I_i)|\le(1-\cos\delta_N)\mu(I_i)$ and $|g(n_i)-g(n(\theta))|\le\varpi_g(\delta_N)$ on $I_i$.

(d) Apply (c) to $g(n)=(e\cdot n)_+$, for which $\varpi_g(\delta)\le\delta$ and $\|g\|_\infty\le1$: the sum is at least $\int(e\cdot n)_+\dd\mu-|\mu|(\delta_N+\delta_N^2/2)$, and $\int(e\cdot n)_+\dd\mu\ge f_{\min}\int_{-\pi/2}^{\pi/2}\cos t\dd t=2f_{\min}$.
\end{proof}

\subsection{The polygonal problem}

For $N\ge N_0$ let
\[
\cK_N=\Bigl\{P\text{ convex body}:\ \sum_{i=1}^Nm_i\,h_P(n_i)=1\Bigr\},\qquad\Sigma_N=\inf_{P\in\cK_N}S(P).
\]
By Lemma~\ref{lem:discr}\,(b), $\sum_im_ih_{c+P}(n_i)=\sum_im_ih_P(n_i)$ for all $c\in\R^2$: the class $\cK_N$ is translation invariant.

\begin{lemma}[A priori bounds]\label{lem:apriori}
Let $N\ge N_0$, $D_0=1/f_{\min}$ and $S_0=|\mu|^{4/m}S(B_1(0))$.
\begin{enumerate}[label=\textup{(\alph*)},leftmargin=*]
\item Every $P\in\cK_N$ has $\diam P\le D_0$; consequently $S(P)\ge S(B_{D_0}(0))>0$.
\item $\Sigma_N\le S_0$.
\end{enumerate}
\end{lemma}

\begin{proof}
(a) Let $y,y+Le\in P$ with $|e|=1$ and $L=\diam P$; by translation invariance we may assume $y=0$. Then $h_P(n)\ge\max\{0,Le\cdot n\}=L(e\cdot n)_+$, so $1=\sum_im_ih_P(n_i)\ge L\sum_im_i(e\cdot n_i)_+\ge Lf_{\min}$ by Lemma~\ref{lem:discr}\,(d). Then $P^\circ\subset B_{D_0}(y)$ and Lemma~\ref{lem:min}\,(d) applies.

(b) The disc $\overline{B_\rho(0)}$ with $\rho=1/\mu_N(\Sone)$ belongs to $\cK_N$. Since $\mu_N(\Sone)=\sum_im_i\le|\mu|$, \eqref{scalingS} gives $S(B_\rho(0))=\rho^{-4/m}S(B_1(0))\le S_0$.
\end{proof}

\begin{lemma}[Existence of an optimal polygon]\label{lem:exist}
For $N\ge N_0$ there are numbers $h_1,\dots,h_N$ such that
\[
P=\bigcap_{i=1}^N\{x:\ x\cdot n_i\le h_i\}
\]
is a convex body in $\cK_N$ with $h_P(n_i)=h_i$ for all $i$ and $S(P)=\Sigma_N$.
\end{lemma}

\begin{proof}
Let $P_k\in\cK_N$ with $S(P_k)\to\Sigma_N$, translated so that $0\in P_k$; then $P_k\subset\overline{B_{D_0}(0)}$ by Lemma~\ref{lem:apriori}. By Blaschke's selection theorem a subsequence converges in Hausdorff distance to a compact convex set $P_*$, and $h_{P_k}\to h_{P_*}$ uniformly, so $\sum_im_ih_{P_*}(n_i)=1$. Let $v_k$ be minimizers on $P_k$ as in Lemma~\ref{lem:min}\,(a), extended by zero. They are bounded in $H_0^1(B_{2D_0}(0))$; after passing to a subsequence, $v_k\rightharpoonup v$ in $H^1$ and $v_k\to v$ in $L^m$, so $\int v^m=1$. If $x\notin P_*$, then $x\notin P_k$ for large $k$; hence $v=0$ a.e.\ outside $P_*$. A compact convex set with empty interior has measure zero, so $P_*^\circ\neq\emptyset$. By Lemma~\ref{lem:zeroext}\,(a), $v\in H_0^1(P_*^\circ)$. Therefore $S(P_*)\le\int|\nabla v|^2\le\liminf_k\int|\nabla v_k|^2=\Sigma_N\le S(P_*)$, the last inequality because $P_*\in\cK_N$. Now put $h_i=h_{P_*}(n_i)$ and $P=\bigcap_i\{x\cdot n_i\le h_i\}$. Then $P\supset P_*$, and $P$ is bounded because every unit vector $e$ has $e\cdot n_i>0$ for some $i$ (Lemma~\ref{lem:discr}\,(d)). By construction $h_{P_*}(n_i)\le h_P(n_i)\le h_i$, so $h_P(n_i)=h_i$ and $P\in\cK_N$. Finally $\Sigma_N\le S(P)\le S(P_*)=\Sigma_N$ by Lemma~\ref{lem:min}\,(d).
\end{proof}

For a polygon $P$ as in Lemma~\ref{lem:exist} let $E_i=P\cap\{x\cdot n_i=h_i\}$ be the face with normal $n_i$. It is nonempty, and it is either a vertex or a side of $P$.

\begin{lemma}[Every prescribed normal carries a side]\label{lem:sides}
Let $P$ be as in Lemma~\ref{lem:exist}. Then each $E_i$ is a segment of positive length.
\end{lemma}

\begin{proof}
Suppose that $E_i=\{x_0\}$. Let $\tau_\pm$ be the unit vectors along the two sides of $P$ issuing from $x_0$; by convexity
\[
P\subset x_0+\{s\tau_-+s'\tau_+:\ s,s'\ge0\}.
\]
The vector $n_i$ lies in the normal cone at $x_0$ and is not normal to either of these sides, so $n_i\cdot\tau_\pm<0$. For $t>0$ let $P_t=P\cap\{x\cdot n_i\le h_i-t\}$. If $x=x_0+s\tau_-+s'\tau_+\in P\setminus P_t$, then $s|n_i\cdot\tau_-|+s'|n_i\cdot\tau_+|<t$, hence
\begin{equation}\label{cut}
P\setminus P_t\subset B_{Ct}(x_0),\qquad C=2\max_\pm|n_i\cdot\tau_\pm|^{-1}.
\end{equation}
Since $P_t\subset P$ and $h_{P_t}(n_i)\le h_i-t$,
\[
b_t:=\sum_km_kh_{P_t}(n_k)\le1-m_it ,
\]
and $b_t\to1$ as $t\to0$. The body $b_t^{-1}P_t$ belongs to $\cK_N$, and by \eqref{scalingS}, $S(b_t^{-1}P_t)=b_t^{4/m}S(P_t)$.

To bound $S(P_t)$, let $v$ be a minimizer on $P$ as in Lemma~\ref{lem:min}\,(a) and $\Lambda=\|\nabla v\|_{L^\infty(P)}<\infty$ (Lemma~\ref{lem:reg}). Let $\chi_t(x)=\chi(|x-x_0|/(Ct))$, where $\chi(s)=0$ for $s\le1$, $\chi(s)=s-1$ for $1\le s\le2$ and $\chi(s)=1$ for $s\ge2$. By \eqref{cut}, $\chi_tv$ is Lipschitz on $P_t$ and vanishes on $\pd P_t$, so $\chi_tv\in H_0^1(P_t^\circ)$. On $P\cap B_{2Ct}(x_0)$ we have $0\le v\le\Lambda|x-x_0|\le2C\Lambda t$, since $v(x_0)=0$, and therefore $|\nabla(\chi_tv)|\le|\nabla v|+v\,|\nabla\chi_t|\le\Lambda+2C\Lambda t\,(Ct)^{-1}=3\Lambda$. Consequently
\[
\int_{P_t}|\nabla(\chi_tv)|^2\le S(P)+9\Lambda^2\cdot4\pi C^2t^2,\qquad\int_{P_t}(\chi_tv)^m\ge1-(2C\Lambda t)^m\cdot4\pi C^2t^2 .
\]
With $C_1=36\pi C^2\Lambda^2$ and $C_2=4\pi C^2(2C\Lambda)^m$ we obtain, as $t\downarrow0$,
\begin{equation}
S(b_t^{-1}P_t)\le(1-m_it)^{4/m}\,\frac{S(P)+C_1t^2}{(1-C_2t^{m+2})^{2/m}}=S(P)-\frac{4m_i}{m}S(P)\,t+O(t^2)<S(P)
\end{equation}
for small $t>0$. This contradicts $S(P)=\Sigma_N$.
\end{proof}

\subsection{First variation: the flux through each side}

\begin{lemma}
Let $P$ be as in Lemma~\ref{lem:exist} and let $v$ be a minimizer on $P$ as in Lemma~\ref{lem:min}\,(a). Then
\begin{equation}\label{fluxpoly}
\int_{E_i}(\pd_\nu v)^2\dd s=\frac{4S(P)}{m}\,m_i\quad(i=1,\dots,N),\qquad\text{that is,}\qquad\mu_v=\frac{4S(P)}{m}\,\mu_N .
\end{equation}
\end{lemma}

\begin{proof}
By Lemma~\ref{lem:sides}, $P$ has exactly $N$ sides $E_1,\dots,E_N$, in the cyclic order of the angles $\theta_i$. Let $x_i$ be the common vertex of $E_i$ and $E_{i+1}$ (indices modulo $N$). Fix $(b_i)\in\R^N$ with $\sum_im_ib_i=0$ and, for small $|t|$, let $x_i(t)$ be the solution of
\[
n_i\cdot x=h_i+tb_i,\qquad n_{i+1}\cdot x=h_{i+1}+tb_{i+1}.
\]
This linear system is invertible, so $x_i(t)=x_i+ty_i$ with $y_i\in\R^2$ independent of $t$. The points $x_{i-1}(t)$ and $x_i(t)$ lie on the line $\{n_i\cdot x=h_i+tb_i\}$, and $x_i(t)-x_{i-1}(t)$ depends continuously on $t$. Hence for small $|t|$ the $x_i(t)$ are the vertices, in cyclic order, of the convex polygon
\[
P^t=\bigcap_i\{x:\ x\cdot n_i\le h_i+tb_i\},\qquad h_{P^t}(n_i)=h_i+tb_i ,
\]
and $P^t\in\cK_N$ because $\sum_im_ib_i=0$.

Fix $o\in P^\circ$, and let $Y$ be the continuous vector field on $P$ which is affine on each triangle with vertices $o,x_{i-1},x_i$ and satisfies $Y(o)=0$, $Y(x_i)=y_i$. Then $Y$ is Lipschitz, and $\Phi_t=\mathrm{id}+tY$ maps the triangle $(o,x_{i-1},x_i)$ affinely onto $(o,x_{i-1}(t),x_i(t))$; for small $|t|$ it is a bi-Lipschitz homeomorphism of $P$ onto $P^t$. On $E_i$ the function $Y\cdot n_i$ is affine and equals $b_i$ at both endpoints, so
\begin{equation}\label{Ynormal}
Y\cdot\nu=b_i\qquad\text{on }E_i .
\end{equation}
The function $v\circ\Phi_t^{-1}$ belongs to $H_0^1((P^t)^\circ)$. Changing variables, with $H=DY$ (constant on each triangle),
\begin{align*}
A(t)&:=\int_{P^t}|\nabla(v\circ\Phi_t^{-1})|^2\dd y=\int_P\bigl|(I+tH)^{-T}\nabla v\bigr|^2\det(I+tH)\dd x,\\
M(t)&:=\int_{P^t}(v\circ\Phi_t^{-1})^m\dd y=\int_Pv^m\det(I+tH)\dd x .
\end{align*}
Since $(I+tH)^{-T}=I-tH^T+O(t^2)$ and $\det(I+tH)=1+t\tr H+t^2\det H$, and since $\xi\cdot H^T\xi=(\xi\otimes\xi):H$,
\[
A'(0)=\int_P\bigl[|\nabla v|^2\Div Y-2(\nabla v\otimes\nabla v):DY\bigr]\dd x,\qquad M'(0)=\int_Pv^m\Div Y\dd x .
\]
By optimality of $P$, $A(t)M(t)^{-2/m}\ge S(P^t)\ge S(P)=A(0)M(0)^{-2/m}$ for small $|t|$, with $A(0)=S(P)$ and $M(0)=1$. Hence, with $T$ as in \eqref{stress} for $\sigma=S(P)$, and by \eqref{stressid} and \eqref{Ynormal},
\[
0=A'(0)-\frac{2S(P)}{m}M'(0)=-2\int_PT:DY\dd x=-\int_{\pd P}(Y\cdot\nu)(\pd_\nu v)^2\dd s=-\sum_ib_i\int_{E_i}(\pd_\nu v)^2\dd s .
\]
This holds for all $(b_i)$ orthogonal to $(m_i)$, so $\int_{E_i}(\pd_\nu v)^2\dd s=\ell\,m_i$ for some $\ell\in\R$. Since $x\cdot\nu=h_i$ on $E_i$, \eqref{center} gives
\[
\ell=\ell\sum_im_ih_i=\sum_ih_i\int_{E_i}(\pd_\nu v)^2\dd s=\frac{4S(P)}{m}\int_Pv^m\dd x=\frac{4S(P)}{m}.\qedhere
\]
\end{proof}

\subsection{Polar parametrization and Hausdorff convergence}\label{subsec:polar}

Let $e(\vartheta)=(\cos\vartheta,\sin\vartheta)$ and $e^\perp(\vartheta)=(-\sin\vartheta,\cos\vartheta)$. For a convex body $P$ with $0\in P^\circ$, the gauge $g_P(x)=\inf\{\lambda>0:x\in\lambda P\}$ is convex and positively homogeneous of degree one, $\pd P=\{g_P=1\}$, and
\begin{equation}\label{polar}
x_P(\vartheta)=R_P(\vartheta)\,e(\vartheta),\qquad R_P(\vartheta)=\frac1{g_P(e(\vartheta))},
\end{equation}
parametrizes $\pd P$ counterclockwise by the polar angle of the position vector.

\begin{lemma}\label{lem:polar}
Let $P$ be a convex body with $B_r(0)\subset P\subset B_R(0)$.
\begin{enumerate}[label=\textup{(\alph*)},leftmargin=*]
\item $g_P$ is $1/r$-Lipschitz, $r\le R_P\le R$, and $R_P$ is Lipschitz with $|R_P'|\le R^2/r$ a.e.
\item For a.e.\ $\vartheta$, $\pd P$ has at $x_P(\vartheta)$ the outward unit normal
\begin{equation}
\nu_P=\frac{R_Pe-R_P'e^\perp}{J_P},\qquad J_P=\sqrt{R_P^2+R_P'^2}=|x_P'|,\qquad x_P\cdot\nu_P=\frac{R_P^2}{J_P}\ge r ,
\end{equation}
and $\dd s=J_P\dd\vartheta$, $J_P\le R+R^2/r$.
\item Let $P_j$ be convex bodies with $B_r(0)\subset P_j\subset B_R(0)$ and $P_j\to P$ in Hausdorff distance. Then $R_{P_j}\to R_P$ uniformly, and $R_{P_j}'\to R_P'$, $J_{P_j}\to J_P$, $\nu_{P_j}\to\nu_P$ almost everywhere.
\end{enumerate}
\end{lemma}

\begin{proof}
(a) Since $B_r(0)\subset P\subset B_R(0)$, $|x|/R\le g_P(x)\le|x|/r$. By convexity and homogeneity, $g_P(x)-g_P(y)\le g_P(x-y)\le|x-y|/r$. By Rademacher's theorem \cite{EG15}, $g_P$ is differentiable a.e.; by homogeneity the set of $\vartheta$ such that $g_P$ is not differentiable at $e(\vartheta)$ is a null set. At a point of differentiability, $R_P'=-\nabla g_P(e)\cdot e^\perp/g_P(e)^2$, and $|\nabla g_P|\le1/r$, $g_P(e)\ge1/R$.

(b) $x_P'=R_P'e+R_Pe^\perp$, so $|x_P'|=J_P$. If $g_P$ is differentiable at $e=e(\vartheta)$, Euler's relation gives $\nabla g_P(e)\cdot e=g_P(e)=1/R_P$, hence
\[
\nabla g_P(e)=\frac{e}{R_P}-\frac{R_P'}{R_P^2}\,e^\perp=\frac{R_Pe-R_P'e^\perp}{R_P^2},
\]
and $\nabla g_P(x_P)=\nabla g_P(e)$ is a positive multiple of the outward normal of $\{g_P\le1\}$ at $x_P$. This gives $\nu_P$, and $x_P\cdot\nu_P=R_P^2/J_P$. Finally $x_P\cdot\nu_P=h_P(\nu_P)\ge r$ because $B_r(0)\subset P$.

(c) Let $\eps_j$ be the Hausdorff distance of $P_j$ and $P$. Since $\overline{B_1(0)}\subset r^{-1}P$, we get $P_j\subset P+\eps_j\overline{B_1(0)}\subset(1+\eps_j/r)P$, and symmetrically $P\subset(1+\eps_j/r)P_j$. Hence $g_P\le(1+\eps_j/r)g_{P_j}$ and $g_{P_j}\le(1+\eps_j/r)g_P$, so $g_{P_j}\to g_P$ uniformly on $\Sone$ and $R_{P_j}\to R_P$ uniformly. Let $e$ be a point at which $g_P$ and all $g_{P_j}$ are differentiable; this excludes a null set of angles. Any limit point $q$ of the bounded sequence $\nabla g_{P_j}(e)$ satisfies $g_P(y)\ge g_P(e)+q\cdot(y-e)$ for all $y$, by passing to the limit in the same inequality for $g_{P_j}$; hence $q=\nabla g_P(e)$. So $\nabla g_{P_j}(e)\to\nabla g_P(e)$, and the remaining claims follow from the formulas in (a) and (b).
\end{proof}

\begin{lemma}[Convergence of flux measures]\label{lem:fluxconv}
Let $P_j$, $P$ be as in Lemma~\ref{lem:polar}\,\textup{(c)} and let $Z\subset P^\circ$ be a compact set containing $\overline{B_{r/2}(0)}$. Let $\sigma_j,\sigma>0$, and let $v_j$, $v$ be functions as in \eqref{collarclass}, for $D=P_j^\circ$, $\mathcal N=P_j\setminus Z$ and $\sigma_j$, respectively for $D=P^\circ$, $\mathcal N=P\setminus Z$ and $\sigma$. Let $T_j$, $T$ be their stress tensors \eqref{stress}, extended by zero outside $P_j\setminus Z$ and $P\setminus Z$. Assume that
\[
T_j\to T\ \text{ in }L^1(\R^2)\qquad\text{and}\qquad\sup_j\|\pd_\nu v_j\|_{L^\infty(\pd P_j)}<\infty .
\]
Then $\mu_{v_j}\rightharpoonup\mu_v$ weakly.
\end{lemma}

\begin{proof}
Let $d=\dist(Z,\pd P)>0$. For large $j$ we have $Z\subset P_j^\circ$ and $\pd P_j\subset\{x:\dist(x,\pd P)<d/3\}$. Choose $\chi\in C^\infty(\R^2)$ with $\chi=1$ on $\{\dist(\cdot,\pd P)\le d/3\}$ and $\chi=0$ on $\{\dist(\cdot,\pd P)\ge2d/3\}$; then $\chi=0$ on a neighbourhood of $Z$.

Write $x_j,R_j,J_j,\nu_j$ for the quantities of Lemma~\ref{lem:polar} attached to $P_j$, and $c_j=x_j\cdot\nu_j\ge r$; similarly $x,R,J,\nu,c$ for $P$. Put
\[
\beta_j(\vartheta)=\bigl(\pd_\nu v_j(x_j(\vartheta))\bigr)^2J_j(\vartheta),\qquad\text{so that}\qquad\int_{\pd P_j}\psi\,(\pd_\nu v_j)^2\dd s=\int_0^{2\pi}\psi(x_j(\vartheta))\,\beta_j(\vartheta)\dd\vartheta ,
\]
and define $\beta$ likewise. The $\beta_j$ are uniformly bounded. Let $\psi\in C^\infty(\T)$. The vector field $Y(x)=\chi(x)\,\psi(\arg x)\,x$ is Lipschitz, its support in $P_j$ is a compact subset of $P_j\setminus Z$, and it equals $\psi(\vartheta)x_j(\vartheta)$ at $x_j(\vartheta)$, so $Y\cdot\nu_j=\psi\,c_j$ there. By \eqref{stressid} on $P_j$ and on $P$,
\[
\int_0^{2\pi}\psi\,c_j\beta_j\dd\vartheta=2\int_{\R^2}T_j:DY\dd x\ \longrightarrow\ 2\int_{\R^2}T:DY\dd x=\int_0^{2\pi}\psi\,c\,\beta\dd\vartheta .
\]
Since $c_j\beta_j$ is bounded in $L^\infty$ and smooth functions are dense in $L^1(\T)$, it follows that $\int k\,c_j\beta_j\to\int k\,c\,\beta$ for every $k\in L^1(\T)$. Now let $g\in C(\Sone)$, $k_j=g(\nu_j)/c_j$ and $k=g(\nu)/c$. Then $|k_j|\le\|g\|_\infty/r$ and $k_j\to k$ a.e.\ by Lemma~\ref{lem:polar}\,(c), so $k_j\to k$ in $L^1$, and
\[
\int g\dd\mu_{v_j}-\int g\dd\mu_v=\int_0^{2\pi}(k_j-k)\,c_j\beta_j\dd\vartheta+\int_0^{2\pi}k\,(c_j\beta_j-c\beta)\dd\vartheta\ \longrightarrow\ 0.\qedhere
\]
\end{proof}

\subsection{Passage to the limit and normalization}

\begin{lemma}\label{lem:limit}
There are a convex body $P_\infty$ and a minimizer $v_\infty$ on $P_\infty$ as in Lemma~\ref{lem:min}\,\textup{(a)} such that:
\begin{enumerate}[label=\textup{(\alph*)},leftmargin=*]
\item the flux measure of $v_\infty$ is
\begin{equation}\label{fluxlimit}
\mu_{v_\infty}=\frac{4S(P_\infty)}{m}\,\mu ;
\end{equation}
\item $\int_{\Sone}h_{P_\infty}\dd\mu=1$;
\item $S(P_\infty)\le S(C)$ for every convex body $C$ with $\int_{\Sone}h_C\dd\mu=1$.
\end{enumerate}
\end{lemma}

\begin{proof}
For $N\ge N_0$ let $P_N$ be an optimal polygon (Lemma~\ref{lem:exist}), translated so that $0\in P_N$, and let $v_N$ be a minimizer on it. By Lemma~\ref{lem:apriori}, $P_N\subset\overline{B_{D_0}(0)}$ and $S(B_{D_0}(0))\le S(P_N)\le S_0$. Exactly as in the proof of Lemma~\ref{lem:exist}, along a subsequence $P_N\to P_\infty$ in Hausdorff distance, $v_N\rightharpoonup v_\infty$ in $H^1(\R^2)$ and $v_N\to v_\infty$ in $L^m$, where $P_\infty$ is a convex body, $v_\infty\in H_0^1(P_\infty^\circ)$, $v_\infty\ge0$ and $\int v_\infty^m=1$. In particular
\[
S(P_\infty)\le\int|\nabla v_\infty|^2\le\liminf_N\int|\nabla v_N|^2=\liminf_NS(P_N).
\]
Conversely, let $\phi\in C_c^\infty(P_\infty^\circ)$, $\phi\neq0$. Its support has positive distance $d$ from $\pd P_\infty$, so it is contained in $P_N^\circ$ as soon as $\|h_{P_N}-h_{P_\infty}\|_\infty<d/2$. Hence $\limsup_NS(P_N)\le \cR_{P_\infty}(\phi)$, and taking the infimum over $\phi$ gives $\limsup_NS(P_N)\le S(P_\infty)$. Therefore $S(P_N)\to S(P_\infty)=\int|\nabla v_\infty|^2$: $v_\infty$ is a minimizer on $P_\infty$, and $\nabla v_N\to\nabla v_\infty$ strongly in $L^2$, since weak convergence and convergence of the norms imply strong convergence.

(a) Translate all sets so that $\overline{B_{2r}(0)}\subset P_\infty^\circ$ for some $r>0$, and let $Z=\overline{B_{r/2}(0)}$. Then $B_r(0)\subset P_N\subset B_{3D_0}(0)$ for large $N$. By Remark~\ref{rem:uniform}, $\sup_N\|\nabla v_N\|_\infty<\infty$. The stress tensors $T_N$, $T_\infty$ of $v_N$, $v_\infty$ (with $\sigma=S(P_N)$, $S(P_\infty)$), extended by zero, satisfy $T_N\to T_\infty$ in $L^1(\R^2)$, and hence also after multiplication by $\mathbf 1_{\R^2\setminus Z}$, because $S(P_N)\to S(P_\infty)$ and
\begin{align*}
\|\nabla v_N\otimes\nabla v_N-\nabla v_\infty\otimes\nabla v_\infty\|_1&\le(\|\nabla v_N\|_2+\|\nabla v_\infty\|_2)\,\|\nabla v_N-\nabla v_\infty\|_2,\\
\|v_N^m-v_\infty^m\|_1&\le m\bigl(\|v_N\|_m^{m-1}+\|v_\infty\|_m^{m-1}\bigr)\|v_N-v_\infty\|_m .
\end{align*}
Lemma~\ref{lem:fluxconv} gives $\mu_{v_N}\rightharpoonup\mu_{v_\infty}$. On the other hand, $\mu_{v_N}=\frac{4S(P_N)}{m}\mu_N\rightharpoonup\frac{4S(P_\infty)}{m}\mu$ by \eqref{fluxpoly} and Lemma~\ref{lem:discr}\,(c).

(b) The constraint is invariant under the translations made above. Since $\int h_{P_N}\dd\mu_N=\sum_im_ih_{P_N}(n_i)=1$,
\[
\Bigl|1-\int h_{P_\infty}\dd\mu\Bigr|\le\|h_{P_N}-h_{P_\infty}\|_\infty\,\mu_N(\Sone)+\Bigl|\int h_{P_\infty}\dd\mu_N-\int h_{P_\infty}\dd\mu\Bigr|\longrightarrow0
\]
by Lemma~\ref{lem:discr}\,(c).

(c) Let $t_N=\int h_C\dd\mu_N$; then $t_N\to\int h_C\dd\mu=1$. For large $N$, $t_N>0$ and $t_N^{-1}C\in\cK_N$, hence $S(P_N)=\Sigma_N\le S(t_N^{-1}C)=t_N^{4/m}S(C)$ by \eqref{scalingS}. Let $N\to\infty$.
\end{proof}

\begin{lemma}[Normalization]\label{lem:normal}
Let $P_\infty$, $v_\infty$ be as in Lemma~\ref{lem:limit}, and put
\[
c_0=\frac4m\,S(P_\infty)^{\frac{p+1}{p-1}},\qquad\rho=c_0^{1/(2\gamma+1)},\qquad K=\rho P_\infty,\qquad V(y)=\rho^{-\gamma}S(P_\infty)^{\frac1{p-1}}\,v_\infty(y/\rho).
\]
Then $V$ is a ground state of $K^\circ$ and $\mu_V=\mu$.
\end{lemma}

\begin{proof}
$U=S(P_\infty)^{1/(p-1)}v_\infty$ is a ground state of $P_\infty^\circ$ by Lemma~\ref{lem:min}\,(c), and $V=U_{\rho,0}$ is a ground state of $K^\circ$ by Lemma~\ref{lem:min}\,(e). By Lemma~\ref{lem:scaleflux} and \eqref{fluxlimit}, $\mu_U=S(P_\infty)^{2/(p-1)}\mu_{v_\infty}=c_0\,\mu$ and $\mu_V=\rho^{-2\gamma-1}\mu_U=\mu$.
\end{proof}

\subsection{Regularity of the limit body}

It remains to prove part (i) of Proposition~\ref{prop:presc} for the body $K$ and the ground state $V$ of Lemma~\ref{lem:normal}; formula \eqref{measK} is then \eqref{fluxdens} applied to $\mu_V=\mu$. Recall that $V\in H^2(K^\circ)$ and $\|\nabla V\|_{L^\infty}<\infty$ (Lemma~\ref{lem:reg}). For a convex body $K$, the \emph{arclength measure} $\cA_K$ is the image of the arclength of $\pd K$ under the Gauss map: $\int_{\Sone}\phi\dd\cA_K=\int_{\pd K}\phi(\nu)\dd s$. By definition \eqref{fluxdef},
\begin{equation}\label{muleA}
\mu_V\le\|\nabla V\|_\infty^2\,\cA_K .
\end{equation}

\begin{lemma}\label{lem:support}
Let $K$ be a convex body and $h_K(\theta)=h_K(n(\theta))$. Then $h_K+h_K''=\cA_K$ in the sense of distributions on $\T$.
\end{lemma}

\begin{proof}
\emph{Polygons.} Let $K$ be a convex polygon with side normals $n(\theta_1),\dots,n(\theta_k)$, $\theta_1<\dots<\theta_k<\theta_1+2\pi$, side lengths $\ell_j$, and let $x_j$ be the common vertex of the sides $j$ and $j+1$. For $\theta\in[\theta_j,\theta_{j+1}]$ we have $h_K(\theta)=x_j\cdot n(\theta)$, so $h_K''+h_K=0$ on $(\theta_j,\theta_{j+1})$. At $\theta_j$ the derivative $h_K'=x\cdot\tau$ jumps by $(x_j-x_{j-1})\cdot\tau(\theta_j)=\ell_j$. Hence $h_K+h_K''=\sum_j\ell_j\delta_{\theta_j}=\cA_K$.

\emph{General case.} Translate so that $B_r(0)\subset K$. Let $K_j=\bigcap_{i=1}^{j}\{x\cdot n(2\pi i/j)\le h_K(2\pi i/j)\}$, $j\ge8$. These polygons contain $K$, are contained in a fixed disc, and $h_{K_j}\to h_K$ uniformly, because $h_{K_j}=h_K$ at the angles $2\pi i/j$ and all $h_{K_j}$ have a common Lipschitz constant. For $\phi\in C^\infty(\T)$, by the polygonal case, $\int\phi\dd\cA_{K_j}=\int_0^{2\pi}h_{K_j}(\phi+\phi'')\dd\theta\to\int_0^{2\pi}h_K(\phi+\phi'')\dd\theta$. On the other hand, in the notation of Lemma~\ref{lem:polar}, $\int\phi\dd\cA_{K_j}=\int_0^{2\pi}\phi(\nu_{K_j})J_{K_j}\dd\vartheta\to\int_0^{2\pi}\phi(\nu_K)J_K\dd\vartheta=\int\phi\dd\cA_K$ by Lemma~\ref{lem:polar}\,(c) and dominated convergence.
\end{proof}

\begin{lemma}\label{lem:supportfn}
Let $g\in C(\T)$ satisfy $g+g''\ge0$ in the sense of distributions. Then $g$ is the support function of a compact convex set.
\end{lemma}

\begin{proof}
Let $G(sn(\theta))=s\,g(\theta)$ for $s\ge0$. Assume first $g\in C^\infty$. In the orthonormal frame $(n,\tau)$, $\nabla G=g\,n+g'\tau$ at $sn(\theta)$, $s>0$; differentiating in $s$ and in $\theta$ gives
\[
D^2G[n,\cdot]=0,\qquad D^2G[\tau,\tau]=\frac{g+g''}{s}\ge0 .
\]
So $G$ is convex on every segment not containing $0$. On the line $\R n(\theta)$, $G$ is linear on each side of $0$ with slopes $-g(\theta+\pi)$ and $g(\theta)$, and
\[
g(\theta)+g(\theta+\pi)=\int_0^\pi\sin t\,(g+g'')(\theta+t)\dd t\ge0
\]
by two integrations by parts. Hence $G$ is convex on $\R^2$. For general $g$, mollify on the circle: $g_\eps=g*\eta_\eps$ satisfies $g_\eps+g_\eps''\ge0$ and $g_\eps\to g$ uniformly, so $G$ is a uniform limit on compact sets of convex functions. A convex, positively homogeneous function $G:\R^2\to\R$ is the support function of $\{y:\ y\cdot n\le G(n)\ \forall n\in\Sone\}$ \cite[Theorem~1.7.1]{Sch14}.
\end{proof}

\begin{lemma}\label{lem:regK}
Let $K$, $V$ be as in Lemma~\ref{lem:normal}. Then:
\begin{enumerate}[label=\textup{(\alph*)},leftmargin=*]
\item $\pd K$ is of class $C^{1,1}$ and there is $c>0$ such that every $x\in\pd K$ lies on the boundary of a disc of radius $c$ contained in $K$.
\item $V\in C^1(K)$ and $0<q_*\le-\pd_\nu V\le q^*<\infty$ on $\pd K$.
\item For each $\theta$ there is exactly one point $\xK(\theta)\in\pd K$ with outward normal $n(\theta)$, and, with $\QK(\theta)=-\pd_\nu V(\xK(\theta))$,
\begin{equation}\label{rhoK}
\cA_K=\rK\dd\theta,\qquad\rK(\theta)=\frac{f(\theta)}{\QK(\theta)^2},\qquad\frac{\dd\xK}{\dd\theta}=\rK(\theta)\,\tau(\theta)\ \text{ a.e.}
\end{equation}
\item $\rK\in C^{1,\delta'}(\T)$ for some $\delta'\in(0,1)$, $\pd K\in C^{3,\delta'}$, the curvature of $\pd K$ at $\xK(\theta)$ is $\kK(\theta)=1/\rK(\theta)>0$, and $V\in C^{3,\delta'}(K)$.
\end{enumerate}
\end{lemma}

\begin{proof}
(a) By \eqref{muleA} and Lemma~\ref{lem:support}, $h_K+h_K''=\cA_K\ge2c\dd\theta$ with $2c=f_{\min}/\|\nabla V\|_\infty^2$. By Lemma~\ref{lem:supportfn}, $h_K-c$ is the support function of a compact convex set $K_0$. Since support functions are additive under Minkowski addition and determine the set, $K=K_0+\overline{B_c(0)}$. Thus $\pd K=\{x:\dist(x,K_0)=c\}$. Let $\pi_0$ be the nearest-point projection onto $K_0$; it is $1$-Lipschitz, and outside $K_0$ the function $\dist(\cdot,K_0)$ is differentiable with gradient $(x-\pi_0x)/|x-\pi_0x|$, which has length one and is Lipschitz on $\{\dist(\cdot,K_0)\ge c/2\}$. By the implicit function theorem $\pd K$ is a $C^{1,1}$ curve. For $x\in\pd K$, the disc $B_c(\pi_0x)\subset K$ has $x$ on its boundary.

(b) Since $\pd K\in C^{1,1}$ and $V^p\in L^\infty$, the solution of the Dirichlet problem belongs to $W^{2,s}(K^\circ)$ for every $s<\infty$ \cite[Theorem~9.15]{GT01}, hence $V\in C^{1,\beta}(K)$ for every $\beta<1$. As $V>0$, $-\Delta V\ge0$ and the interior disc condition (a) holds, Hopf's lemma \cite[Lemma~3.4]{GT01} gives $\pd_\nu V<0$ on $\pd K$; by continuity and compactness the bounds follow.

(c) If $\pd K$ contained a segment of length $l>0$ with normal $n_0$, then $\mu_V(\{n_0\})\ge q_*^2\,l>0$, which is impossible since $\mu_V=f\dd\theta$. Hence each supporting line meets $K$ in a single point $\xK(\theta)$. The Gauss map $\nu:\pd K\to\Sone$ is continuous because $\pd K\in C^1$, onto, and one-to-one by the previous sentence; its inverse $\xK$ is therefore continuous. From $h_K(\theta')\ge\xK(\theta)\cdot n(\theta')$, with equality at $\theta'=\theta$, and the same inequality with $\theta,\theta'$ exchanged, one gets $h_K'=\xK\cdot\tau$. With $h_K=\xK\cdot n$ this gives $\xK=h_Kn+h_K'\tau$, and therefore, in the sense of distributions,
\[
\xK'=(h_K'n+h_K\tau)+(h_K''\tau-h_K'n)=(h_K+h_K'')\,\tau=\cA_K\,\tau .
\]
Since $\xK\circ\nu=\mathrm{id}$, definition \eqref{fluxdef} reads $\mu_V=(\QK)^2\cA_K$. With $\mu_V=f\dd\theta$ and (b) this gives \eqref{rhoK}.

(d) By \eqref{rhoK} and (b), $f_{\min}/(q^*)^2\le\rK\le\max f/q_*^2$. So $\xK$ is Lipschitz, and the arclength $s(\theta)=\int_0^\theta\rK$ is bi-Lipschitz. Since $\nabla V\in C^{0,\beta}(K)$, the function $\QK=-\nabla V(\xK)\cdot n$ is H\"older continuous, and so is $\rK$. Then $\theta'(s)=1/\rK(\theta(s))$ is H\"older continuous, that is, $\pd K\in C^{2,\beta'}$ for some $\beta'>0$. By the Schauder estimate \cite[Theorem~6.14]{GT01}, $V\in C^{2,\beta'}(K)$. Now $\xK\in C^{1,\beta'}$ and $\nabla V\in C^{1,\beta'}(K)$ give $\QK\in C^{1,\beta'}$, and since $f\in C^{1,\delta}$, $\rK\in C^{1,\delta'}$ with $\delta'=\min\{\delta,\beta'\}$. Hence $\theta'(s)=1/\rK(\theta(s))$ is of class $C^{1,\delta'}$, so $\pd K\in C^{3,\delta'}$ with curvature $1/\rK$. Finally $V\in C^{3,\delta'}(K)$ by Lemma~\ref{lem:reg}\,(d), after decreasing $\delta'$.
\end{proof}

\begin{proof}[Proof of Proposition~\ref{prop:presc}]
Take $K$ and $V$ from Lemma~\ref{lem:normal}. Part (i) is Lemma~\ref{lem:regK}\,(d). Part (ii) is Lemma~\ref{lem:normal} together with \eqref{fluxdens}, or equivalently \eqref{rhoK}. Part (iii) holds with $P=P_\infty$ and $v=v_\infty$, by Lemma~\ref{lem:limit}\,(b),(c) and the definitions in Lemma~\ref{lem:normal}.
\end{proof}

\section{The fitted model and the difference of the Hessians}\label{sec:fit}

In Sections~\ref{subsec:fit}--\ref{subsec:rigid}, $K$ is an arbitrary convex body and $V$ is the ground state of $K^\circ$ (Theorem~\ref{thm:known}); no regularity of $\pd K$ is assumed. We put $W=V^{-a}$ on $K^\circ$. For $r>0$, $c\in\R^2$, let $V_{r,c}(y)=r^{-\gamma}V((y-c)/r)$ on $c+rK^\circ$ (a ground state, Lemma~\ref{lem:min}\,(e)).

\subsection{The fit}\label{subsec:fit}

\begin{lemma}\label{lem:fit}
\begin{enumerate}[label=\textup{(\alph*)},leftmargin=*]
\item $\nabla W:K^\circ\to\R^2$ is a $C^\infty$ diffeomorphism.
\item For every $x\in\R^2$, $t>0$ and $\xi\in\R^2$ there is exactly one $(r,c)\in(0,\infty)\times\R^2$ such that $x\in c+rK^\circ$, $V_{r,c}(x)=t$ and $\nabla V_{r,c}(x)=\xi$. It is given by
\begin{equation}\label{fit}
\eta=(\nabla W)^{-1}\bigl(-a\,t^{-a-1}\xi\bigr),\qquad r=\frac{t^{-a}}{W(\eta)},\qquad c=x-r\eta ,
\end{equation}
and $\eta=(x-c)/r$. The maps $(t,\xi)\mapsto\eta,r$ are $C^\infty$ on $(0,\infty)\times\R^2$.
\end{enumerate}
\end{lemma}

\begin{proof}
(a) $V\in C^\infty(K^\circ)$ and $V>0$, so $W\in C^\infty(K^\circ)$, and $D^2W$ is positive definite by Theorem~\ref{thm:known}. For $\eta_1\ne\eta_2$ in $K^\circ$ and $d=\eta_2-\eta_1$,
\[
(\nabla W(\eta_2)-\nabla W(\eta_1))\cdot d=\int_0^1d^{T}D^2W(\eta_1+sd)\,d\dd s>0,
\]
so $\nabla W$ is injective. Given $q\in\R^2$, the function $\eta\mapsto W(\eta)-q\cdot\eta$ tends to $+\infty$ at $\pd K$, because $V$ is continuous on $K$ and vanishes on $\pd K$ (Lemma~\ref{lem:reg}\,(a)); its minimum is attained at an interior point, where $\nabla W=q$. So $\nabla W$ is onto, and its inverse is smooth by the inverse function theorem.

(b) Since $\gamma a=1$, for $y\in c+rK^\circ$,
\begin{equation}\label{powers}
V_{r,c}(y)^{-a}=r\,W\Bigl(\frac{y-c}r\Bigr),\qquad\nabla\bigl(V_{r,c}^{-a}\bigr)(y)=\nabla W\Bigl(\frac{y-c}r\Bigr),\qquad D^2\bigl(V_{r,c}^{-a}\bigr)(y)=\frac1r\,D^2W\Bigl(\frac{y-c}r\Bigr).
\end{equation}
The conditions $V_{r,c}(x)=t$, $\nabla V_{r,c}(x)=\xi$ are equivalent to $V_{r,c}(x)^{-a}=t^{-a}$, $\nabla(V_{r,c}^{-a})(x)=-a\,t^{-a-1}\xi$. By \eqref{powers} with $\eta=(x-c)/r$ these read $rW(\eta)=t^{-a}$, $\nabla W(\eta)=-a\,t^{-a-1}\xi$, and by (a) they have the unique solution \eqref{fit}.
\end{proof}

\begin{definition}\label{def:B}
For $(t,\xi)\in(0,\infty)\times\R^2$ let $\eta(t,\xi)$, $r(t,\xi)$ be given by \eqref{fit} and
\begin{equation}\label{defB}
B(t,\xi)=r(t,\xi)^{-\gamma-2}\,D^2V(\eta(t,\xi)) .
\end{equation}
Let $\mathcal O\subset\R^2$ be open and let $u\in C^2(\mathcal O)$ satisfy $u>0$ and $-\Delta u=u^p$ in $\mathcal O$; then $u\in C^\infty(\mathcal O)$. For $x\in\mathcal O$ let
\begin{equation}\label{defE}
E(x)=D^2u(x)-B\bigl(u(x),\nabla u(x)\bigr)=\begin{pmatrix}A&D\\ D&-A\end{pmatrix},\qquad F=A-iD .
\end{equation}
We write $F=F[u,V]$ when the pair has to be specified.
\end{definition}

By Lemma~\ref{lem:fit}, $B(t,\xi)=D^2V_{r,c}(x)$ for the unique model with value $t$ and gradient $\xi$ at $x$; it depends on $(t,\xi)$ but not on $x$. In \eqref{defE} the model is differentiated with its parameters $(r,c)$ held fixed; differentiating $x\mapsto V_{r(x),c(x)}(x)=u(x)$ instead would give $D^2u$. The matrix form of $E$ in \eqref{defE} is justified by (a) of the next lemma.

\begin{lemma}\label{lem:CR}
\begin{enumerate}[label=\textup{(\alph*)},leftmargin=*]
\item $\tr B(t,\xi)=-t^p$. Thus $E$ is trace-free and $|E|^2:=\sum_{i,j}E_{ij}^2=2|F|^2$.
\item For all $(t,\xi)\in(0,\infty)\times\R^2$ and $j=1,2$,
\begin{equation}\label{Bid}
\sum_i\pd_tB_{ij}(t,\xi)\,\xi_i+\sum_{i,k}\pd_{\xi_k}B_{ij}(t,\xi)\,B_{ki}(t,\xi)=-p\,t^{p-1}\xi_j .
\end{equation}
\item In $\mathcal O$, for $j=1,2$,
\begin{equation}\label{divE}
\sum_i\pd_iE_{ij}=-\sum_{i,k}\pd_{\xi_k}B_{ij}(u,\nabla u)\,E_{ki} .
\end{equation}
\item With $z=x_1+ix_2$ and $\dbar=\frac12(\pd_1+i\pd_2)$: $\ 2\dbar F=(\Div E)_1-i(\Div E)_2$, where $(\Div E)_j=\sum_i\pd_iE_{ij}$. Consequently
\begin{equation}\label{CRineq}
|\dbar F(x)|\le2\sqrt2\,\max_{i,j,k}\bigl|\pd_{\xi_k}B_{ij}(u(x),\nabla u(x))\bigr|\ |F(x)|\qquad(x\in\mathcal O).
\end{equation}
\item For every compact set $U\subset\mathcal O$ there is a constant $C_U$ such that $|\dbar F|\le C_U|F|$ on $U$.
\end{enumerate}
\end{lemma}

\begin{proof}
(a) With $\eta,r$ as in \eqref{fit}, $t=V_{r,c}(x)=r^{-\gamma}V(\eta)$. Hence $\tr B=r^{-\gamma-2}\Delta V(\eta)=-r^{-\gamma-2}V(\eta)^p=-r^{-\gamma p}V(\eta)^p=-t^p$. Since $\Delta u=-u^p$, $\tr E=0$.

(b) Fix $(t,\xi)$, a point $x$, and the model $v=V_{r,c}$ of Lemma~\ref{lem:fit}\,(b). For every $y$ in its domain, the unique model with value $v(y)$ and gradient $\nabla v(y)$ at $y$ is $v$ itself, so
\[
v_{ij}(y)=B_{ij}\bigl(v(y),\nabla v(y)\bigr).
\]
Differentiate in $y_i$ and sum over $i$: $\ \pd_j\Delta v=\sum_i\pd_tB_{ij}\,v_i+\sum_{i,k}\pd_{\xi_k}B_{ij}\,v_{ki}$. Since $\Delta v=-v^p$, the left side is $-pv^{p-1}v_j$. At $y=x$ we have $v=t$, $\nabla v=\xi$, $v_{ki}=B_{ki}(t,\xi)$, which is \eqref{Bid}.

(c) By the chain rule, $\Delta u=-u^p$, and $u_{ki}=B_{ki}(u,\nabla u)+E_{ki}$,
\begin{align*}
\sum_i\pd_iE_{ij}&=\pd_j\Delta u-\sum_i\pd_tB_{ij}\,u_i-\sum_{i,k}\pd_{\xi_k}B_{ij}\,u_{ki}\\
&=\Bigl[-pu^{p-1}u_j-\sum_i\pd_tB_{ij}\,u_i-\sum_{i,k}\pd_{\xi_k}B_{ij}\,B_{ki}\Bigr]-\sum_{i,k}\pd_{\xi_k}B_{ij}\,E_{ki},
\end{align*}
where $B$ and its derivatives are evaluated at $(u,\nabla u)$. The bracket vanishes by \eqref{Bid} with $(t,\xi)=(u,\nabla u)$.

(d) $2\dbar F=(\pd_1+i\pd_2)(A-iD)=(\pd_1A+\pd_2D)+i(\pd_2A-\pd_1D)$, while $(\Div E)_1=\pd_1A+\pd_2D$ and $(\Div E)_2=\pd_1D-\pd_2A$. By \eqref{divE}, $|(\Div E)_j|\le\Lambda_B\sum_{i,k}|E_{ki}|=\Lambda_B(2|A|+2|D|)\le2\sqrt2\,\Lambda_B|F|$, where $\Lambda_B=\max|\pd_{\xi_k}B_{ij}|$; and $|\dbar F|\le\frac12(|(\Div E)_1|+|(\Div E)_2|)$.

(e) The set $\{(u(x),\nabla u(x)):x\in U\}$ is a compact subset of $(0,\infty)\times\R^2$, on which the continuous function $D_\xi B$ is bounded; apply \eqref{CRineq}.
\end{proof}

\subsection{Zeros of \texorpdfstring{$F$}{F} and their index}

Let $\dd A$ denote the Lebesgue measure on $\C$, and $\dzb=\frac12(\pd_{\re\zeta}+i\,\pd_{\im\zeta})$.

\begin{lemma}[Similarity principle]\label{lem:simil}
Let $U\subset\C$ be a bounded open set and let $G\in C^1(U)$ be bounded with $|\dzb G|\le C|G|$ in $U$. Let $\mathfrak a_0=(\dzb G)/G$ where $G\ne0$ in $U$ and $\mathfrak a_0=0$ elsewhere in $\C$, and
\begin{equation}
T(\zeta)=\frac1\pi\int_{U}\frac{\mathfrak a_0(w)}{\zeta-w}\dd A(w)\qquad(\zeta\in\C).
\end{equation}
Then $T$ is continuous and bounded on $\C$, $T(\zeta)\to0$ as $|\zeta|\to\infty$, and $e^{-T}G$ is holomorphic in $U$.
\end{lemma}

\begin{proof}
We have $|\mathfrak a_0|\le C$ and $\dzb G=\mathfrak a_0G$ in $U$. Let $\rho$ be such that $U\subset B_\rho(0)$. $T$ is the convolution of the bounded, compactly supported function $\mathfrak a_0$ with the locally integrable kernel $1/(\pi\zeta)$; hence $T$ is continuous on $\C$, and $|T(\zeta)|\le C\rho^2/(|\zeta|-\rho)$ for $|\zeta|>\rho$. If $\mathfrak a\in C_c^\infty(\C)$, its Cauchy transform $T_{\mathfrak a}(\zeta)=\frac1\pi\int_\C\frac{\mathfrak a(w)}{\zeta-w}\dd A(w)$ is smooth and $\dzb T_{\mathfrak a}=\mathfrak a$, because $1/(\pi\zeta)$ is a fundamental solution of $\dzb$ \cite[Chapter~I]{Vek62}.

Fix $s>2$ and let $\mathfrak a_k\in C_c^\infty(B_{2\rho}(0))$ with $\mathfrak a_k\to \mathfrak a_0$ in $L^s(\C)$; put $T_k=T_{\mathfrak a_k}$. With $s'=s/(s-1)<2$, H\"older's inequality gives, for all $\zeta$,
\[
|T_k(\zeta)-T(\zeta)|\le\frac1\pi\,\|\mathfrak a_k-\mathfrak a_0\|_{L^s}\Bigl(\int_{B_{2\rho}(0)}\frac{\dd A(w)}{|\zeta-w|^{s'}}\Bigr)^{1/s'}\le\frac1\pi\,\|\mathfrak a_k-\mathfrak a_0\|_{L^s}\Bigl(\int_{B_{2\rho}(0)}\frac{\dd A(w)}{|w|^{s'}}\Bigr)^{1/s'},
\]
so $T_k\to T$ uniformly on $\C$. In $U$, $e^{-T_k}G$ is of class $C^1$ and $\dzb(e^{-T_k}G)=e^{-T_k}(-\mathfrak a_kG+\mathfrak a_0G)=e^{-T_k}(\mathfrak a_0-\mathfrak a_k)G\to0$ in $L^s(U)$, while $e^{-T_k}G\to e^{-T}G$ uniformly. Hence $\dzb(e^{-T}G)=0$ in the sense of distributions, and $e^{-T}G$ is holomorphic by Weyl's lemma.
\end{proof}

For a closed curve $\Gamma:\R/2\pi\mathbb Z\to\C$ and $w_0\notin\Gamma$, $\wind(\Gamma,w_0)$ denotes the increment over one period of a continuous argument of $\Gamma-w_0$, divided by $2\pi$. For a function $G$ defined on a closed curve $\Gamma$ we write $\wind_\Gamma(G,w_0)=\wind(G\circ\Gamma,w_0)$.

\begin{corollary}[Zeros and index]\label{cor:index}
Let $\mathcal O$, $u$, $F$ be as in Definition~\ref{def:B} and assume that $\mathcal O$ is connected.
\begin{enumerate}[label=\textup{(\alph*)},leftmargin=*]
\item Either $F\equiv0$ in $\mathcal O$, or the zeros of $F$ in $\mathcal O$ are isolated.
\item Let $U$ be a bounded open set with $\overline U\subset\mathcal O$ whose boundary is a $C^1$ Jordan curve $\Gamma$, positively oriented, and assume $F\ne0$ on $\Gamma$. Then $\wind_\Gamma(F,0)$ is the number of zeros in $U$ of a holomorphic function, counted with multiplicity. In particular $\wind_\Gamma(F,0)\ge0$.
\end{enumerate}
\end{corollary}

\begin{proof}
(a) Let $B$ be a disc with $\overline B\subset\mathcal O$. By Lemma~\ref{lem:CR}\,(e) and Lemma~\ref{lem:simil} there is a continuous $T$ such that $e^{-T}F$ is holomorphic in $B$. Hence either $F\equiv0$ in $B$ or the zeros of $F$ in $B$ are isolated. It follows that the set of non-isolated zeros of $F$ is open in $\mathcal O$; it is also closed in $\mathcal O$. As $\mathcal O$ is connected, this set is empty or equal to $\mathcal O$.

(b) By Lemma~\ref{lem:CR}\,(e) with the compact set $\overline U$ and Lemma~\ref{lem:simil}, there is $T\in C^0(\C)$ such that $f=e^{-T}F$ is holomorphic in $U$; it is continuous on $\overline U$ and does not vanish on $\Gamma$. Along $\Gamma$, a continuous argument of $F$ is the sum of a continuous argument of $f$ and of the periodic function $\im T$; hence $\wind_\Gamma(F,0)=\wind_\Gamma(f,0)$. By the argument principle, $\wind_\Gamma(f,0)$ is the number of zeros of $f$ in $U$. (If $\varphi_U:\D\to U$ is a conformal map, it extends to a homeomorphism of the closures \cite[Chapter~2]{Pom92}, and the argument principle is applied to $f\circ\varphi_U$ on the circles $|\zeta|=\rho$, $\rho\uparrow1$.)
\end{proof}

\subsection{Rigidity}\label{subsec:rigid}

\begin{lemma}\label{lem:rigid}
Let $\Om\subset\R^2$ be a bounded domain and $u\in C^2(\Om)\cap C^0(\overline\Om)$ with $u>0$, $-\Delta u=u^p$ in $\Om$ and $u=0$ on $\pd\Om$. If $F[u,V]\equiv0$ in $\Om$, then there are $r>0$ and $c\in\R^2$ with $\Om=c+rK^\circ$ and $u=V_{r,c}$. In particular $u$ is a ground state of $\Om$.
\end{lemma}

\begin{proof}
Put $w=u^{-a}$. For $x\in\Om$ let $\eta(x),r(x),c(x)$ be the fit \eqref{fit} for $(t,\xi)=(u(x),\nabla u(x))$; these are smooth functions. By construction and by $E=0$, the functions $u$ and $V_{r(x),c(x)}$ have the same value, gradient and Hessian at $x$. Since $D^2(v^{-a})=-a\,v^{-a-1}D^2v+a(a+1)v^{-a-2}\nabla v\otimes\nabla v$, the same holds for their powers $-a$, and \eqref{powers} gives, for every $x\in\Om$,
\[
w(x)=r(x)\,W(\eta(x)),\qquad\nabla w(x)=\nabla W(\eta(x)),\qquad D^2w(x)=\frac{1}{r(x)}D^2W(\eta(x)).
\]
Differentiating the second identity gives $D^2w=D^2W(\eta)\,D\eta$. Comparing with the third and using that $D^2W(\eta)$ is invertible, $D\eta=r^{-1}I$. Differentiating the first identity,
\[
\nabla w=W(\eta)\nabla r+r\,(D\eta)^{T}\nabla W(\eta)=W(\eta)\nabla r+\nabla w ,
\]
hence $\nabla r=0$. Then $c=x-r\eta$ gives $Dc=I-\eta\otimes\nabla r-r\,D\eta=0$. As $\Om$ is connected, $r$ and $c$ are constant, and $u=V_{r,c}$ on $\Om\subset c+rK^\circ$. If the inclusion were strict, a segment in the convex set $c+rK^\circ$ from a point of $\Om$ to a point outside $\Om$ would contain a point of $\pd\Om$, at which $u=0<V_{r,c}$; this contradicts the continuity of $u$ and $V_{r,c}$. So $\Om=c+rK^\circ$, and $u$ is a ground state by Lemma~\ref{lem:min}\,(e).
\end{proof}

\subsection{Behaviour at a positively curved boundary of \texorpdfstring{$K$}{K}}\label{subsec:bdryB}

In this subsection we assume in addition that
\begin{equation}\label{standing}
\pd K\in C^{3,\delta'}\ \text{ for some }\delta'\in(0,1),\qquad\kK>0 .
\end{equation}
Then $V\in C^{3,\delta_V}(K)$ with $\delta_V=\min\{\delta',p-1\}$, by Lemma~\ref{lem:reg}\,(d). The restriction $\delta_V\le p-1$ matters only for $1<p<2$: at $x_0\in\pd K$, with $Q_0=-\pd_\nu V(x_0)>0$, one has $V(x_0-s\nu)=Q_0s+O(s^2)$ and $\frac{\mathrm d}{\mathrm ds}V(x_0-s\nu)^p\sim p\,Q_0^{\,p}s^{p-1}$ as $s\downarrow0$. In the notation of Section~\ref{subsec:normal}, $\xK\in C^{2,\delta'}(\T)$ and $\QK=-\pd_\nu V\circ\xK$ is positive (Hopf's lemma) and of class $C^2$. Let $q_*=\min\QK>0$.

For a function $u$ as in Definition~\ref{def:B}, the datum $t=u(x)$ tends to $0$ when $x$ approaches a part of $\pd\mathcal O$ where $u=0$, and then $\eta$ tends to $\pd K$, where $W=+\infty$. We therefore replace $\nabla W$ by coordinates that are regular up to $\pd K$. Recall $1/(a+1)=1-b$.

\begin{lemma}\label{lem:bdryB}
Assume \eqref{standing}. Let $\cU=\{(t,\xi):\ t>0,\ \xi\in\R^2\}\cup\{(t,\xi):\ \xi\ne0,\ 0\le t<L_0|\xi|^{1-b}\}$, where $L_0>0$ is defined in the proof.
\begin{enumerate}[label=\textup{(\alph*)},leftmargin=*]
\item The maps $\eta$, $r$ and $B$ extend to $C^1$ maps on $\cU$.
\item For $\theta\in\T$ and $Q_0>0$, at the datum $(t,\xi)=(0,-Q_0\,n(\theta))$,
\begin{equation}
\eta=\xK(\theta),\qquad r=\Bigl(\frac{\QK(\theta)}{Q_0}\Bigr)^{b},\qquad B=r^{-\gamma-2}D^2V(\xK(\theta)).
\end{equation}
For every $x_0\in\R^2$, $B$ is the Hessian at $x_0$ of $V_{r,c}$ with $c=x_0-r\,\xK(\theta)$; this function vanishes at $x_0$ and has gradient $-Q_0\,n(\theta)$ there.
\item Let $\Om$ be a bounded convex domain with $C^2$ boundary, let $\mathcal O\subset\Om$ be open such that $\mathcal O\cup\pd\Om$ is a neighbourhood of $\pd\Om$ in $\overline\Om$, and let $u$ be as in Definition~\ref{def:B}, with all derivatives up to order two continuous on $\mathcal O\cup\pd\Om$, $u=0$ and $\pd_\nu u<0$ on $\pd\Om$. Then $E$ and $F$ extend continuously to $\mathcal O\cup\pd\Om$, and for every compact set $U\subset\mathcal O\cup\pd\Om$ there is a constant $C_U$ such that
\begin{equation}\label{CRunif}
|\dbar F|\le C_U\,|F|\qquad\text{in }U\cap\mathcal O .
\end{equation}
\end{enumerate}
\end{lemma}

\begin{proof}
\emph{Boundary coordinates.} There is $s_1>0$ such that $(s,\theta)\mapsto\xK(\theta)-s\,n(\theta)$ is a $C^2$ diffeomorphism of $[0,s_1)\times\T$ onto a neighbourhood $\mathcal C$ of $\pd K$ in $K$ on which $|\nabla V|\ge q_*/2$. On $\mathcal C$ define
\[
L_V=V\,|\nabla V|^{-(1-b)},\qquad N_V=-\frac{\nabla V}{|\nabla V|}\in\Sone .
\]
Both are of class $C^2$ on $\mathcal C$ since $V\in C^3(K)$. In $\mathcal C\cap K^\circ$, since $(1-b)(a+1)=1$,
\begin{equation}\label{gradW}
\nabla W=-a\,V^{-a-1}\nabla V=a\,V^{-a-1}|\nabla V|\,N_V=a\,L_V^{-(a+1)}\,N_V .
\end{equation}
Let $\Psi(s,\theta)=(L_V,\vartheta_V)(\xK(\theta)-s\,n(\theta))$, where $\vartheta_V$ is the angle of $N_V$. On $\pd K$ we have $V=0$ and $N_V=\nu$, hence $\Psi(0,\theta)=(0,\theta)$, and, with $\beta=-\pd_\nu V=|\nabla V|$ on $\pd K$,
\[
\pd_sL_V\big|_{s=0}=(-\pd_\nu V)\,|\nabla V|^{-(1-b)}=\beta^{\,b}>0,\qquad\pd_\theta L_V\big|_{s=0}=0,\qquad\pd_\theta\vartheta_V\big|_{s=0}=1 .
\]
Thus $D\Psi(0,\theta)$ is triangular with determinant $\QK(\theta)^b>0$. Extending $\Psi$ to $s<0$ as a $C^1$ map (for instance by $\Psi(s,\theta)=2\Psi(0,\theta)-\Psi(-s,\theta)$), the inverse function theorem applies at each point $(0,\theta)$. Since $\Psi$ is injective on the compact set $\{0\}\times\T$ and a local diffeomorphism near it, and $L_V>0$ exactly for $s>0$, there are $s_0,L_0>0$ and an open set $\mathcal N\subset[0,s_0)\times\T$ containing $\{0\}\times\T$ such that $\Psi:\mathcal N\to[0,L_0)\times\T$ is a $C^1$ diffeomorphism. Let $\hat\eta(L,\vartheta)\in\mathcal C$ be the point with coordinates $\Psi^{-1}(L,\vartheta)$; it is a $C^1$ function on $[0,L_0)\times\T$ and $\hat\eta(0,\theta)=\xK(\theta)$.

(a) Let $t>0$, $\xi\neq0$ and $L:=t\,|\xi|^{-(1-b)}<L_0$. Then
\[
-a\,t^{-a-1}\xi=a\,t^{-a-1}|\xi|\cdot\Bigl(-\frac{\xi}{|\xi|}\Bigr)=a\,L^{-(a+1)}\Bigl(-\frac{\xi}{|\xi|}\Bigr),
\]
so by \eqref{gradW} the point $\hat\eta(L,\arg(-\xi))$ solves $\nabla W(\eta)=-a\,t^{-a-1}\xi$; by Lemma~\ref{lem:fit}\,(a) it equals $\eta(t,\xi)$. The matching of gradients, $\xi=r^{-\gamma-1}\nabla V(\eta)$, gives $r=(|\nabla V(\eta)|/|\xi|)^{b}$, because $(\gamma+1)b=1$. Therefore, on $\{\xi\ne0,\ 0<t<L_0|\xi|^{1-b}\}$,
\begin{equation}\label{bdryformulas}
\eta(t,\xi)=\hat\eta\bigl(t|\xi|^{-(1-b)},\arg(-\xi)\bigr),\quad r(t,\xi)=\Bigl(\frac{|\nabla V(\eta)|}{|\xi|}\Bigr)^{b},\quad B(t,\xi)=r^{-\gamma-2}D^2V(\eta).
\end{equation}
The right-hand sides are $C^1$ functions of $(t,\xi)$ for $\xi\ne0$ and $0\le t<L_0|\xi|^{1-b}$, since $\hat\eta\in C^1$, $\nabla V\in C^2(K)$, $D^2V\in C^1(K)$ and $|\nabla V|\ge q_*/2$ on $\mathcal C$. They define the extension.

(b) Put $t=0$, $\xi=-Q_0\,n(\theta)$ in \eqref{bdryformulas}: $\eta=\hat\eta(0,\theta)=\xK(\theta)$ and $|\nabla V(\xK(\theta))|=\QK(\theta)$. For $c=x_0-r\xK(\theta)$, the point $x_0$ corresponds to $\xK(\theta)\in\pd K$, so $V_{r,c}(x_0)=0$, $\nabla V_{r,c}(x_0)=r^{-\gamma-1}\nabla V(\xK(\theta))=-r^{-\gamma-1}\QK(\theta)\,n(\theta)=-Q_0\,n(\theta)$, and $D^2V_{r,c}(x_0)=r^{-\gamma-2}D^2V(\xK(\theta))$.

(c) The set $\mathcal D_U=\{(u(x),\nabla u(x)):x\in U\}$ is compact, and $\mathcal D_U\subset\cU$: its points with $t=0$ come from $x\in\pd\Om$, where $\nabla u=(\pd_\nu u)\nu\ne0$. Since $B\in C^1(\cU)$, $E=D^2u-B(u,\nabla u)$ extends continuously to $\mathcal O\cup\pd\Om$. As $\cU$ is relatively open in $[0,\infty)\times\R^2$ and $D_\xi B$ is continuous on $\cU$, it is bounded on $\mathcal D_U$; \eqref{CRunif} follows from \eqref{CRineq}.
\end{proof}

\section{Boundary values of \texorpdfstring{$F$}{F}}\label{sec:bdry}

In this section we consider the following data.
\begin{equation}\label{bdrysetting}
\left\{\ \begin{minipage}{0.88\textwidth}
$\Om$ is a bounded convex domain with $\pd\Om\in C^{3,\alpha}$ and curvature $\kappa>0$; $K$ and $V$ satisfy \eqref{standing}; $\mathcal O\subset\Om$ is open and $\mathcal O\cup\pd\Om$ is a neighbourhood of $\pd\Om$ in $\overline\Om$; $u\in C^3(\mathcal O)$ has all derivatives up to order three continuous on $\mathcal O\cup\pd\Om$, $u>0$ and $-\Delta u=u^p$ in $\mathcal O$, and $u=0$ on $\pd\Om$.
\end{minipage}\right.
\end{equation}
The case $\mathcal O=\Om$ is that of a solution of \eqref{LE} (Lemma~\ref{lem:datum}). Both $\pd\Om$ and $\pd K$ are parametrized by the normal angle (Section~\ref{subsec:normal}), and primes denote $\dd/\dd\theta$. By Hopf's lemma, $Q(\theta)=-\pd_\nu u(\xO(\theta))>0$; moreover $Q=-\nabla u(\xO)\cdot n\in C^2(\T)$, and $\QK\in C^2(\T)$ (Section~\ref{subsec:bdryB}). By Lemma~\ref{lem:bdryB}\,(c), $F=F[u,V]$ is continuous on $\mathcal O\cup\pd\Om$. Let
\begin{equation}
\lambda=\frac{\QK}{Q}>0,\qquad H=\frac{\kK}{\lambda^{b}\,\kappa}>0,\qquad X=1-H,\qquad Y=(\log Q)'-H\,(\log\QK)' .
\end{equation}

\begin{lemma}\label{lem:hessbdry}
Let $D$ be a bounded convex domain with $C^2$ boundary of curvature $k>0$, let $v$ be a function whose derivatives up to order two are continuous on a neighbourhood of $\pd D$ in $\overline D$, with $v=0$ on $\pd D$, and let $\beta(\theta)=-\pd_\nu v(x_D(\theta))$. Then, at $x_D(\theta)$,
\begin{equation}
D^2v[\tau,\tau]=-k\,\beta,\qquad D^2v[n,\tau]=-k\,\beta' ,
\end{equation}
where $n=n(\theta)$, $\tau=\tau(\theta)$ and $k=k(\theta)$.
\end{lemma}

\begin{proof}
Since $v=0$ on $\pd D$, $\nabla v(x_D(\theta))=-\beta(\theta)\,n(\theta)$. Differentiate in $\theta$, using $x_D'=\tau/k$ from \eqref{normalparam} and $n'=\tau$: $\ \frac1k\,D^2v\,\tau=-\beta'n-\beta\tau$. Take the scalar products with $\tau$ and with $n$.
\end{proof}

\begin{lemma}[Boundary values]\label{lem:bdryF}
Assume \eqref{bdrysetting}. For every $\theta\in\T$,
\begin{equation}\label{bdryF}
e^{2i\theta}\,F(\xO(\theta))=Q(\theta)\,\kappa(\theta)\,\bigl(X(\theta)+i\,Y(\theta)\bigr).
\end{equation}
\end{lemma}

\begin{proof}
Fix $\theta_0$ and write $x_0=\xO(\theta_0)$, $n=n(\theta_0)$, $\tau=\tau(\theta_0)$; all functions of $\theta$ below are evaluated at $\theta_0$.

\emph{The Hessian of $u$.} By Lemma~\ref{lem:hessbdry} for $D=\Om$, $v=u$ (so $k=\kappa$, $\beta=Q$),
\[
D^2u(x_0)[\tau,\tau]=-\kappa Q,\qquad D^2u(x_0)[n,\tau]=-\kappa Q' .
\]

\emph{The Hessian of the fitted model.} By Lemma~\ref{lem:bdryB}\,(b) with $Q_0=Q(\theta_0)$, $B(u(x_0),\nabla u(x_0))=D^2V_0(x_0)$, where $V_0=V_{r_0,c_0}$, $r_0=\lambda(\theta_0)^b$ and $c_0=x_0-r_0\xK(\theta_0)$. The domain of $V_0$ is $c_0+r_0K^\circ$. Its boundary point with normal angle $\theta$ is $c_0+r_0\xK(\theta)$, its curvature there is $\kK(\theta)/r_0$, and its flux there is $-\pd_\nu V_0=r_0^{-\gamma-1}\QK(\theta)$. Lemma~\ref{lem:hessbdry} for $D=c_0+r_0K^\circ$, $v=V_0$, at $\theta=\theta_0$ gives
\[
D^2V_0(x_0)[\tau,\tau]=-\frac{\kK}{r_0}\,r_0^{-\gamma-1}\QK,\qquad D^2V_0(x_0)[n,\tau]=-\frac{\kK}{r_0}\,r_0^{-\gamma-1}\QK' .
\]
Since $r_0^{\gamma+1}=\lambda^{b(\gamma+1)}=\lambda=\QK/Q$, we have $r_0^{-\gamma-1}\QK=Q$ and $r_0^{-\gamma-1}\QK'=Q\,(\log\QK)'$. Moreover $\kK/(r_0\kappa)=H$.

\emph{The difference.} Subtracting,
\begin{equation}\label{Ecomp}
\begin{aligned}
E_{\tau\tau}&:=E(x_0)[\tau,\tau]=Q\kappa\,(H-1)=-Q\kappa\,X,\\
E_{n\tau}&:=E(x_0)[n,\tau]=Q\kappa\,\bigl(-(\log Q)'+H\,(\log\QK)'\bigr)=-Q\kappa\,Y.
\end{aligned}
\end{equation}

\emph{Rotation to the frame.} With $E=\bigl(\begin{smallmatrix}A&D\\D&-A\end{smallmatrix}\bigr)$, $n=(\cos\theta,\sin\theta)$ and $\tau=(-\sin\theta,\cos\theta)$,
\[
E[n,n]=A\cos2\theta+D\sin2\theta,\qquad E[n,\tau]=D\cos2\theta-A\sin2\theta ,
\]
so $e^{2i\theta}(A-iD)=(A\cos2\theta+D\sin2\theta)+i(A\sin2\theta-D\cos2\theta)=E[n,n]-iE[n,\tau]$. As $E$ is trace-free, $E[n,n]=-E[\tau,\tau]$. Therefore $e^{2i\theta_0}F(x_0)=-E_{\tau\tau}-iE_{n\tau}=Q\kappa\,(X+iY)$ by \eqref{Ecomp}.
\end{proof}

The next lemma is the only place where a relation between the flux measures of $u$ and $V$ is used. By \eqref{fluxdens}, the hypothesis \eqref{tiltmeas} says that $\mu_V=e^{\ell\cdot n}\mu_u$, where $\mu_u$ is the flux measure of $u$ on $\pd\Om$; for $\ell=0$ it says $\mu_V=\mu_u$.

\begin{lemma}[Tilted equality of the flux measures]\label{lem:tilt}
Assume \eqref{bdrysetting} and that, for some $\ell\in\R^2$,
\begin{equation}\label{tiltmeas}
\frac{\QK(\theta)^2}{\kK(\theta)}=e^{\ell\cdot n(\theta)}\,\frac{Q(\theta)^2}{\kappa(\theta)}\qquad\text{for all }\theta\in\T .
\end{equation}
Then $X\in C^2(\T)$ and
\begin{equation}\label{tiltid}
H=\lambda^{\omega}e^{-\ell\cdot n},\qquad\omega\,Y-\bigl(\omega(\log Q)'+\ell\cdot\tau\bigr)X=X'-\ell\cdot\tau .
\end{equation}
In particular, if $\ell=0$, then $X=1-\lambda^\omega$ and
\begin{equation}\label{untilted}
Y=(\log Q)'\,X+\frac{X'}{\omega}.
\end{equation}
\end{lemma}

\begin{proof}
Put $\psi(\theta)=\ell\cdot n(\theta)$, so that $\psi'=\ell\cdot\tau$. By \eqref{tiltmeas}, $\kK/\kappa=\lambda^2e^{-\psi}$, hence $H=\lambda^{2-b}e^{-\psi}=\lambda^\omega e^{-\psi}$, which is of class $C^2$. Then $H'=H\,(\omega(\log\lambda)'-\psi')$, that is,
\[
X'=-H'=-\omega H(\log\lambda)'+H\psi' .
\]
Since $\log\QK=\log Q+\log\lambda$ and $H=1-X$,
\[
\omega Y=\omega(1-H)(\log Q)'-\omega H(\log\lambda)'=\omega X(\log Q)'+X'-H\psi'=\omega X(\log Q)'+X'-\psi'+X\psi' .\qedhere
\]
\end{proof}

\section{Domains with boundary of class \texorpdfstring{$C^{3,\alpha}$}{C3,alpha}}\label{sec:smooth}

\subsection{A multiplier that is real on the circle}

Let $\D=\{\zeta\in\C:|\zeta|<1\}$.

\begin{lemma}\label{lem:mult}
Let $G\in C^0(\overline\D)\cap C^1(\D)$ satisfy $|\dzb G|\le C|G|$ in $\D$. Then there is $P\in C^0(\overline\D)$, real-valued on $\pd\D$, such that $e^{-P}G$ is holomorphic in $\D$.
\end{lemma}

\begin{proof}
Let $\mathfrak a_0$ and $T$ be as in Lemma~\ref{lem:simil} for $U=\D$, and define the reflection of $T$ by
\[
T^*(\zeta)=\overline{T(1/\bar\zeta)}=\frac{\zeta}{\pi}\int_{\D}\frac{\overline{\mathfrak a_0(w)}}{1-\zeta\bar w}\dd A(w)\quad(\zeta\in\overline\D\setminus\{0\}),\qquad T^*(0)=0,\qquad P=T+T^* .
\]
The second formula follows by conjugating $T(1/\bar\zeta)=\frac1\pi\int\frac{\mathfrak a_0(w)\bar\zeta}{1-\bar\zeta w}\dd A(w)$. It shows that $T^*$ is holomorphic in $\D$, because the integrand is holomorphic in $\zeta$ for $|\zeta|<1$, $|w|<1$. $T^*$ is continuous on $\overline\D$, since $T$ is continuous on $\C\setminus\D$ and $T(\zeta)\to0$ as $|\zeta|\to\infty$. By Lemma~\ref{lem:simil}, $e^{-T}G$ is holomorphic in $\D$; hence so is $e^{-P}G=e^{-T^*}\cdot e^{-T}G$, and $P\in C^0(\overline\D)$. For $|\zeta|=1$ we have $1/\bar\zeta=\zeta$, so $P=T+\overline T=2\re T$ is real.
\end{proof}

\subsection{Rigidity for equal flux measures}

\begin{theorem}[Rigidity for equal flux measures]\label{thm:rigidflux}
Let $\Om$ be a bounded convex domain and $K$ a convex body whose boundaries are of class $C^{3,\alpha}$ for some $\alpha\in(0,1)$ and have positive curvature. Let $u$ be a solution of \eqref{LE} on $\Om$ and $V$ the ground state of $K^\circ$. If $\mu_V=\mu_u$, then $F[u,V]\equiv0$ in $\Om$, and there is $c\in\R^2$ such that
\[
\Om=c+K^\circ,\qquad u(x)=V(x-c)\quad(x\in\Om).
\]
In particular $u$ is the ground state of $\Om$.
\end{theorem}

The flux measure $\mu_u$ is defined by \eqref{fluxdef} for every solution $u$; the theorem does not assume that $u$ is a ground state, and $K$ is not assumed to be related to $\Om$ otherwise than through $\mu_V=\mu_u$.

\begin{proof}
\emph{Step 1: setting.} By Lemmas~\ref{lem:reg}\,(d) and \ref{lem:datum}, the data \eqref{bdrysetting} are satisfied with $\mathcal O=\Om$, and $F=F[u,V]$ satisfies, by Lemma~\ref{lem:bdryB}\,(c) with $U=\overline\Om$,
\begin{equation}\label{CRglobal}
F\in C^0(\overline\Om)\cap C^1(\Om),\qquad|\dbar F|\le C_F|F|\quad\text{in }\Om .
\end{equation}
By \eqref{fluxdens}, $\mu_V=\mu_u$ is \eqref{tiltmeas} with $\ell=0$. Hence, by \eqref{bdryF} and \eqref{untilted}, with $X=1-\lambda^\omega\in C^2(\T)$,
\begin{equation}\label{bdryF0}
e^{2i\theta}F(\xO(\theta))=Q\kappa\,\bigl(X+iY\bigr),\qquad Y=(\log Q)'X+\frac{X'}{\omega}.
\end{equation}

\emph{Step 2: conformal parametrization.} Let $\varphi:\D\to\Om$ be an orientation-preserving conformal map. Since $\pd\Om\in C^{3,\alpha}$, $\varphi$ extends to a $C^1$ diffeomorphism of $\overline\D$ onto $\overline\Om$ with $\varphi'\neq0$ on $\overline\D$ (Kellogg--Warschawski theorem, \cite[Chapter~3]{Pom92}). The curve $t\mapsto\varphi(e^{it})$ parametrizes $\pd\Om$ counterclockwise with velocity $ie^{it}\varphi'(e^{it})$. Multiplication by $-i$ turns the counterclockwise unit tangent into the outward unit normal; hence, identifying $\R^2$ with $\C$, there is a $C^1$ function $\theta(t)$ with
\begin{equation}\label{thetat}
e^{i\theta(t)}=\frac{\zeta\varphi'(\zeta)}{|\varphi'(\zeta)|},\qquad\varphi(\zeta)=\xO(\theta(t)),\qquad\frac{\dd\theta}{\dd t}=\kappa(\theta(t))\,|\varphi'(\zeta)|>0\qquad(\zeta=e^{it}).
\end{equation}
The last formula holds because $\dd\theta/\dd s=\kappa$ and $\dd s/\dd t=|\varphi'|$. Define
\begin{equation}
G(\zeta)=\varphi'(\zeta)^2\,F(\varphi(\zeta))\qquad(\zeta\in\overline\D).
\end{equation}
Then $G\in C^0(\overline\D)\cap C^1(\D)$. Since $\varphi$ is holomorphic, $\dzb(F\circ\varphi)=((\dbar F)\circ\varphi)\,\overline{\varphi'}$, and by \eqref{CRglobal}
\begin{equation}\label{CRG}
|\dzb G|=|\varphi'|^3\,|(\dbar F)\circ\varphi|\le C_F\,|\varphi'|^3\,|F\circ\varphi|=C_F\,|\varphi'|\,|G|\le C_F\,\|\varphi'\|_\infty\,|G| .
\end{equation}

\emph{Step 3: a holomorphic function with a double zero.} Suppose $F\not\equiv0$. By \eqref{CRG} and Lemma~\ref{lem:mult} there is $P\in C^0(\overline\D)$, real on $\pd\D$, such that $e^{-P}G$ is holomorphic in $\D$; it is not identically zero. Let
\begin{equation}
\mathcal B(\zeta)=\zeta^2\,e^{-P(\zeta)}\,\varphi'(\zeta)^2\,F(\varphi(\zeta)) .
\end{equation}
$\mathcal B$ is continuous on $\overline\D$, holomorphic in $\D$, not identically zero, and has a zero of order at least $2$ at $\zeta=0$. For $\zeta=e^{it}$, \eqref{thetat} gives $\zeta^2\varphi'(\zeta)^2=|\varphi'(\zeta)|^2e^{2i\theta(t)}$. With \eqref{bdryF0} we get
\begin{equation}\label{calBbdry}
\mathcal B(e^{it})=c(t)\,\bigl(X(\theta(t))+i\,Y(\theta(t))\bigr),
\end{equation}
where $c(t)=e^{-P(e^{it})}\,|\varphi'(e^{it})|^2\,Q(\theta(t))\,\kappa(\theta(t))$ is continuous and positive.

\emph{Step 4: choice of $\eps$.} Choose $r_0\in(0,1)$ such that $0$ is the only zero of $\mathcal B$ in $\{|\zeta|\le r_0\}$, and let $\eps_0=\min_{|\zeta|=r_0}|\mathcal B|>0$. By \eqref{calBbdry} and \eqref{bdryF0}, $\mathcal B(e^{it})$ lies on the positive imaginary axis only if $X(\theta(t))=0$ and $X'(\theta(t))>0$. Such zeros of $X$ are isolated, hence countable, so the set of the corresponding values $\im\mathcal B(e^{it})$ is countable. Fix $\eps\in(0,\eps_0)$ outside this set. Then $\mathcal B\neq i\eps$ on $\pd\D$.

\emph{Step 5: $\wind(\mathcal B(\pd\D),i\eps)\ge2$.} For $r\in(0,1]$ such that $\mathcal B\ne i\eps$ on $\{|\zeta|=r\}$, let $N_r$ be the number of zeros of $\mathcal B-i\eps$ in $\{|\zeta|<r\}$, counted with multiplicity. Since $|i\eps|<|\mathcal B|$ on $\{|\zeta|=r_0\}$, Rouch\'e's theorem gives $N_{r_0}=$ (number of zeros of $\mathcal B$ in $\{|\zeta|<r_0\}$) $\ge2$. As $\mathcal B-i\eps$ is continuous on $\overline\D$ and does not vanish on $\pd\D$, there is $r_1\in[r_0,1)$ such that it does not vanish on $\{r_1\le|\zeta|\le1\}$. For $r\in[r_1,1)$ the argument principle gives $\wind(\mathcal B(r\,\pd\D),i\eps)=N_r\ge N_{r_0}\ge2$, and the curves $t\mapsto\mathcal B(re^{it})$, $r\in[r_1,1]$, are homotopic in $\C\setminus\{i\eps\}$. Hence
\begin{equation}\label{windlow}
\wind(\mathcal B(\pd\D),i\eps)\ge2 .
\end{equation}

\emph{Step 6: $\wind(\mathcal B(\pd\D),i\eps)\le0$.} Let $\Lambda_\eps=\{iy:\ y>\eps\}$. Suppose $\mathcal B(e^{it_*})\in\Lambda_\eps$ and put $\theta_*=\theta(t_*)$. By \eqref{calBbdry} and \eqref{bdryF0}, $X(\theta_*)=0$ and $c(t_*)X'(\theta_*)/\omega>\eps$, so
\begin{equation}
X(\theta_*)=0,\qquad X'(\theta_*)>\frac{\omega\,\eps}{\max c}>0 .
\end{equation}
The set of such $t_*$ is finite: at an accumulation point we would have $X=0$ and $X'\ge\omega\eps/\max c>0$ by continuity, so this zero of $X$ would be isolated. Near $t_*$, by \eqref{thetat},
\[
\re\mathcal B(e^{it})=c(t)\,X(\theta(t))=c(t)\Bigl(X'(\theta_*)\,\kappa(\theta_*)\,|\varphi'(e^{it_*})|\,(t-t_*)+o(|t-t_*|)\Bigr),
\]
which is negative for $t<t_*$ and positive for $t>t_*$, while $\im\mathcal B>\eps$ near $t_*$. Thus the curve crosses $\Lambda_\eps$ from the left half-plane to the right half-plane at each such $t_*$, and it does not meet $\Lambda_\eps$ at any other parameter. Let $\arg_\eps$ be the branch of the argument of $w-i\eps$ on $\C\setminus(\Lambda_\eps\cup\{i\eps\})$ with values in $(-\frac{3\pi}2,\frac\pi2)$. The $2\pi$-periodic function $t\mapsto\arg_\eps\mathcal B(e^{it})$ is continuous except at the crossing times, where it jumps by $+2\pi$ (from $-\frac{3\pi}2$ to $\frac\pi2$). Hence the sum of its increments over the intervals between consecutive crossing times is $-2\pi$ times the number of crossings, and this sum is the increment over one period of a continuous argument of $\mathcal B(e^{it})-i\eps$. Therefore
\begin{equation}\label{windup}
\wind(\mathcal B(\pd\D),i\eps)=-\#\{t_*\in[0,2\pi):\ \mathcal B(e^{it_*})\in\Lambda_\eps\}\le0 .
\end{equation}
The inequalities \eqref{windlow} and \eqref{windup} contradict each other. Therefore $F\equiv0$.

\emph{Step 7: conclusion.} By Lemma~\ref{lem:rigid} there are $r>0$, $c\in\R^2$ with $\Om=c+rK^\circ$ and $u=V_{r,c}$, a ground state of $\Om$; it is the ground state by Theorem~\ref{thm:known}\,(i). By Lemma~\ref{lem:scaleflux}, $\mu_u=\mu_{V_{r,c}}=r^{-2\gamma-1}\mu_V=r^{-2\gamma-1}\mu_u$, and $\mu_u(\Sone)>0$; hence $r=1$.
\end{proof}

\subsection{Boundaries of positive curvature}

\begin{theorem}\label{thm:poscurv}
Let $\Om$ be a bounded convex domain whose boundary is of class $C^{3,\alpha}$, $0<\alpha<1$, and has positive curvature. Then every solution of \eqref{LE} is a ground state of $\Om$.
\end{theorem}

\begin{proof}
Let $u$ be a solution. By Lemma~\ref{lem:datum}, $\mu_u=f_\Om\dd\theta$ with $f_\Om\in C^{1,\delta}(\T)$ positive and $\int_0^{2\pi}nf_\Om\dd\theta=0$. Proposition~\ref{prop:presc}, applied to $f=f_\Om$, gives a convex body $K$ with $C^{3,\delta'}$ boundary of positive curvature and a ground state $V$ of $K^\circ$ with $\mu_V=\mu_u$. Its proof does not use the present theorem. Theorem~\ref{thm:rigidflux}, with the exponent $\min\{\alpha,\delta'\}$, shows that $u$ is a ground state of $\Om$.
\end{proof}

\subsection{Boundaries whose curvature may vanish}\label{subsec:flat}

\begin{theorem}\label{thm:smooth}
Let $\Om$ be a bounded convex domain whose boundary is of class $C^{3,\alpha}$, $0<\alpha<1$. Then every solution of \eqref{LE} is a ground state of $\Om$.
\end{theorem}

The curvature $\kappa\ge0$ of $\pd\Om$ may vanish, for instance along straight segments. Throughout this subsection $\Om$ is as in Theorem~\ref{thm:smooth}, $0\in\Om$, and $u$ is a fixed solution of \eqref{LE}; thus $u\in C^{3,\delta}(\overline\Om)$ (Lemma~\ref{lem:reg}) and $\pd_\nu u<0$ on $\pd\Om$ (Hopf's lemma). No assumption is made on the linearized operator. Fix $q_0>2$ and let
\[
X_0=W^{2,q_0}(\Om)\cap W_0^{1,q_0}(\Om),\qquad L=-\Delta-p\,u^{p-1}:X_0\to L^{q_0}(\Om),\qquad N=\ker L .
\]
Since $-\Delta:X_0\to L^{q_0}(\Om)$ is an isomorphism \cite[Theorem~9.15]{GT01} and $X_0\hookrightarrow L^{q_0}(\Om)$ is compact, $L$ is a Fredholm operator of index zero; in particular $d=\dim N<\infty$. Moreover $X_0\subset C^1(\overline\Om)$.

\begin{lemma}[Positively curved deformations]\label{lem:Tt}
Let $q=g_{\overline\Om}$ be the gauge of $\overline\Om$ (Section~\ref{subsec:polar}), and for $t\ge0$ let
\begin{equation}
G_t(y)=q(y)+t|y|^2,\quad\Om^t=\{y:\ G_t(y)<1\},\quad T_t(x)=\lambda_t(x)\,x,\quad\lambda_t(x)=\frac{2}{1+\sqrt{1+4t|x|^2}} .
\end{equation}
\begin{enumerate}[label=\textup{(\alph*)},leftmargin=*]
\item $q\in C^{3,\alpha}(\R^2\setminus\{0\})$ is convex and positively homogeneous of degree one, and $\Om=\{q<1\}$.
\item $(t,x)\mapsto T_t(x)$ is of class $C^\infty$ on $\{(t,x):4t|x|^2>-1\}$, $T_0=\mathrm{id}$, and for $t\ge0$, $T_t$ is a diffeomorphism of $\R^2$ onto $\{y:t|y|^2<1\}$ with $T_t(\Om)=\Om^t$ and $T_t(\pd\Om)=\pd\Om^t=\{G_t=1\}$.
\item For $t>0$, $\Om^t$ is a bounded convex domain, $\pd\Om^t$ is of class $C^{3,\alpha}$, and its curvature at $y$, with unit tangent $\tau$, is
\[
\kappa_t(y)=\frac{D^2q(y)[\tau,\tau]+2t}{|\nabla G_t(y)|}>0 .
\]
\end{enumerate}
\end{lemma}

\begin{proof}
(a) $q(x)=|x|/R_\Om(\arg x)$, where $R_\Om=R_{\overline\Om}$ is the radial function \eqref{polar}; $R_\Om\in C^{3,\alpha}$ by the implicit function theorem, since $\pd\Om\in C^{3,\alpha}$ and $x\cdot\nu>0$ on $\pd\Om$. The other properties were recalled in Section~\ref{subsec:polar}.

(b) Put $\sigma=\sqrt{1+4t|x|^2}$, so that $\lambda_t=2/(1+\sigma)$ and $t|x|^2=(\sigma^2-1)/4$. Then $t\lambda_t^2|x|^2=(\sigma-1)/(\sigma+1)$, hence
\begin{equation}\label{lambdaeq}
\lambda_t+t\,\lambda_t^2|x|^2=1 .
\end{equation}
For $y=T_t(x)$ this gives $t|y|^2=1-\lambda_t(x)\in[0,1)$ and $x=y/(1-t|y|^2)$; so $T_t$ is a bijection of $\R^2$ onto $\{t|y|^2<1\}$ with smooth inverse. By homogeneity and \eqref{lambdaeq},
\[
G_t(T_t(x))=\lambda_t\,q(x)+t\lambda_t^2|x|^2=1-\lambda_t(x)\,\bigl(1-q(x)\bigr).
\]
Thus $G_t(T_tx)<1$ if and only if $q(x)<1$, and $G_t(T_tx)=1$ if and only if $q(x)=1$. Since $G_t(y)\ge t|y|^2$, the set $\{G_t\le1\}$ is contained in $\{t|y|^2\le1\}$, and $G_t>1$ where $t|y|^2=1$. This proves the claims.

(c) $G_t$ is convex, so $\Om^t$ is convex; it is bounded since $\Om^t\subset\Om$. On $\{G_t=1\}$, Euler's relation $y\cdot\nabla q=q$ gives $y\cdot\nabla G_t=q+2t|y|^2=1+t|y|^2>0$, so $\nabla G_t\ne0$ and $\{G_t=1\}$ is a curve of class $C^{3,\alpha}$ with outward normal $\nu=\nabla G_t/|\nabla G_t|$. Let $y(s)$ be its counterclockwise arclength parametrization; then $y'=\tau$ and $y''=-\kappa_t\nu$, and
\[
0=\frac{\dd^2}{\dd s^2}G_t(y(s))=D^2G_t[\tau,\tau]+\nabla G_t\cdot y''=D^2q[\tau,\tau]+2t-\kappa_t\,|\nabla G_t| .
\]
Finally $D^2q\ge0$ because $q$ is convex.
\end{proof}

\begin{lemma}[Displacement fields]\label{lem:fields}
Let $\mathcal I_1\subset\pd\Om$ be an open arc on which $\kappa\ge k_0>0$, let $\mathcal I_0\subset\mathcal I_1$ be a compact arc, and let $\mathcal W\subset\R^2$ be a bounded open set with $\mathcal W\cap\pd\Om\ne\emptyset$ and $\overline{\mathcal W}\cap\pd\Om\subset\mathcal I_0$. Let $\phi_1,\dots,\phi_d$ be a basis of $N$. Then there are $Y_1,\dots,Y_d\in C_c^\infty(\mathcal W;\R^2)$ such that the matrix
\begin{equation}
M_{ji}=-\int_{\pd\Om}(Y_i\cdot\nu)\,(\pd_\nu u)\,(\pd_\nu\phi_j)\dd s\qquad(1\le i,j\le d)
\end{equation}
is invertible.
\end{lemma}

Such an arc $\mathcal I_1$ exists, because $\kappa$ is continuous and $\int_{\pd\Om}\kappa\dd s=2\pi$.

\begin{proof}
For $Y\in C_c^\infty(\mathcal W;\R^2)$ define the linear functional $\Lambda_Y$ on $N$ by $\Lambda_Y(\phi)=-\int_{\pd\Om}(Y\cdot\nu)(\pd_\nu u)(\pd_\nu\phi)\dd s$. It suffices to show that the functionals $\Lambda_Y$ span the dual of $N$. Otherwise there is $\phi\in N\setminus\{0\}$ with $\Lambda_Y(\phi)=0$ for all $Y$. Taking $Y=\chi\,e$ with $\chi\in C_c^\infty(\mathcal W)$ and $e\in\R^2$ arbitrary, we get $(e\cdot\nu)(\pd_\nu u)(\pd_\nu\phi)=0$ on $\mathcal W\cap\pd\Om$ for every $e$; with $e=\nu(x)$ at a given point $x$, and since $\pd_\nu u<0$, this gives $\pd_\nu\phi=0$ on $\mathcal W\cap\pd\Om$. As $\phi\in C^1(\overline\Om)$ vanishes on $\pd\Om$, both $\phi$ and $\nabla\phi$ vanish on the arc $\mathcal W\cap\pd\Om$. Let $B\subset\mathcal W$ be a disc centred on this arc, and let $\tilde\phi=\phi$ in $B\cap\Om$, $\tilde\phi=0$ in $B\setminus\Om$. Then $\tilde\phi\in W^{2,q_0}(B)$ and $-\Delta\tilde\phi=\tilde c\,\tilde\phi$ a.e.\ in $B$, where $\tilde c=p\,u^{p-1}\mathbf 1_\Om$ is bounded. Since $\tilde\phi$ vanishes on the nonempty open set $B\setminus\overline\Om$, the unique continuation theorem \cite{Aro57} gives $\tilde\phi\equiv0$ in $B$, and then, by the same theorem, $\phi\equiv0$ in the connected set $\Om$. This is a contradiction.
\end{proof}

Fix $\mathcal I_1,\mathcal I_0,\mathcal W$ and $Y_1,\dots,Y_d$ as in Lemma~\ref{lem:fields}, and a disc $B_*$ containing $\overline\Om\cup\overline{\mathcal W}$. For $(t,s)\in\R\times\R^d$ close to $(0,0)$ let
\begin{equation}
T_{t,s}=T_t+\sum_{i=1}^ds_iY_i ,\qquad C(t,s)=(DT_{t,s})^{-1}\ \text{ on }\overline\Om .
\end{equation}
By Lemma~\ref{lem:Tt}\,(b) there are $t_0,s_0>0$ such that for $|t|<t_0$, $|s|<s_0$ the map $T_{t,s}$ is a $C^\infty$ diffeomorphism of $B_*$ onto its image, and $(t,s)\mapsto T_{t,s}$ is smooth with values in $C^3(\overline{B_*})$. Let
\[
E_0=\Bigl\{w\in X_0:\ \int_\Om w\,\phi\dd x=0\ \text{ for all }\phi\in N\Bigr\},
\]
and define $\mathfrak F:(-t_0,t_0)\times B_{s_0}(0)\times X_0\to L^{q_0}(\Om)$ by
\begin{equation}\label{frakF}
\mathfrak F(t,s,w)=-\sum_{i,j,k}C_{ji}\,\pd_j\bigl(C_{ki}\,\pd_k(u+w)\bigr)-\bigl((u+w)_+\bigr)^p ,\qquad C=C(t,s).
\end{equation}

\begin{lemma}[Continuation of the solution]\label{lem:cont}
\begin{enumerate}[label=\textup{(\alph*)},leftmargin=*]
\item For $v\in W^{2,q_0}(\Om)$ and $T=T_{t,s}$: $\ [\Delta(v\circ T^{-1})]\circ T=\sum_{i,j,k}C_{ji}\,\pd_j(C_{ki}\,\pd_kv)$. Hence $\mathfrak F(t,s,w)=0$ if and only if $\tilde u=(u+w)\circ T_{t,s}^{-1}$ satisfies $-\Delta\tilde u=(\tilde u_+)^p$ a.e.\ in $T_{t,s}(\Om)$.
\item $\mathfrak F$ is of class $C^1$, $\mathfrak F(0,0,0)=0$, and at $(0,0,0)$
\[
D_w\mathfrak F=L,\qquad\pd_{s_i}\mathfrak F=-L(Y_i\cdot\nabla u)\quad(i=1,\dots,d).
\]
\item The map $(w,s)\mapsto Lw-\sum_is_i\,L(Y_i\cdot\nabla u)$ is an isomorphism of $E_0\times\R^d$ onto $L^{q_0}(\Om)$.
\item There are $t_1\in(0,t_0)$ and a continuous map $t\mapsto(w(t),s(t))\in E_0\times\R^d$ on $[0,t_1)$ with $(w(0),s(0))=(0,0)$ and $\mathfrak F(t,s(t),w(t))=0$.
\end{enumerate}
\end{lemma}

\begin{proof}
(a) Let $y=T(x)$. Since $(DT)_{ij}=\pd y_i/\pd x_j$, we have $C_{ji}=\pd x_j/\pd y_i$, and the chain rule gives $(\pd_{y_i}g)\circ T=\sum_jC_{ji}\,\pd_j(g\circ T)$ for functions $g$ on $T(\Om)$. Applying this to $g=v\circ T^{-1}$ and then to $g=\pd_{y_i}(v\circ T^{-1})$ gives the formula.

(b) The first term of \eqref{frakF} is affine and continuous in $w\in W^{2,q_0}(\Om)$, with coefficients depending smoothly on $(t,s)$. The function $h(\sigma)=(\sigma_+)^p$ is of class $C^1$ on $\R$ because $p>1$; hence $v\mapsto h(v)$ is $C^1$ from $C^0(\overline\Om)$ to $C^0(\overline\Om)$, with derivative $\psi\mapsto h'(v)\psi$, and $W^{2,q_0}(\Om)\hookrightarrow C^0(\overline\Om)$. At $(0,0,0)$ we have $C=I$ and $u>0$, so $\mathfrak F=-\Delta u-u^p=0$ and $D_w\mathfrak F=-\Delta-p\,u^{p-1}=L$. Let $Y=Y_i$. For $t=0$, $C=I-s_i\,DY+O(|s|^2)$, that is, $\pd_{s_i}C_{jk}=-\pd_kY_j$ at $s=0$. Differentiating \eqref{frakF} with $w=0$,
\[
\pd_{s_i}\mathfrak F=\sum_{j,k}(\pd_kY_j)\,\pd_{jk}u+\sum_{j,k}\pd_k\bigl((\pd_kY_j)\,\pd_ju\bigr)=\sum_j(\Delta Y_j)\,\pd_ju+2\sum_{j,k}(\pd_kY_j)\,\pd_{jk}u .
\]
On the other hand $L(\pd_ju)=0$, by differentiating $-\Delta u=u^p$; hence $L(Y_j\pd_ju)=-(\Delta Y_j)\pd_ju-2\nabla Y_j\cdot\nabla\pd_ju$, and summing over $j$ gives $\pd_{s_i}\mathfrak F=-L(Y\cdot\nabla u)$.

(c) For $w\in X_0$ and $\phi\in N$, Green's formula gives $\int_\Om(Lw)\phi=\int_\Om w\,L\phi=0$. Thus the range of $L$ is contained in $N^\perp=\{f\in L^{q_0}(\Om):\int f\phi_j=0,\ j=1,\dots,d\}$; both are closed subspaces of codimension $d$, so they coincide. Since $X_0=N\oplus E_0$, $L:E_0\to N^\perp$ is an isomorphism. Let $g_i=Y_i\cdot\nabla u\in C^2(\overline\Om)$; on $\pd\Om$, $g_i=(Y_i\cdot\nu)\,\pd_\nu u$. By Green's formula and $L\phi_j=0$, $\phi_j=0$ on $\pd\Om$,
\[
\int_\Om\phi_j\,Lg_i\dd x=\int_\Om\bigl(g_i\,\Delta\phi_j-\phi_j\,\Delta g_i\bigr)\dd x=\int_{\pd\Om}g_i\,\pd_\nu\phi_j\dd s=-M_{ji}.
\]
Given $f_0\in L^{q_0}(\Om)$, the equation $Lw-\sum_is_iLg_i=f_0$ requires $f_0+\sum_is_iLg_i\in N^\perp$, that is, $\sum_iM_{ji}s_i=\int_\Om\phi_jf_0$ for all $j$. By Lemma~\ref{lem:fields} this determines $s$ uniquely, and then $w\in E_0$ is uniquely determined.

(d) By (b) and (c), the implicit function theorem applies to $\mathfrak F$ at $(0,0,0)$, with $t$ as parameter and $(w,s)\in E_0\times\R^d$ as unknown.
\end{proof}

\begin{proof}[Proof of Theorem~\ref{thm:smooth}]
For $t\in(0,t_1)$ let $T=T_{t,s(t)}$, $\widehat\Om_t=T(\Om)$ and $\hat u_t=(u+w(t))\circ T^{-1}$, with $(w(t),s(t))$ from Lemma~\ref{lem:cont}\,(d). As $t\to0$, $T\to\mathrm{id}$ in $C^3(\overline{B_*})$ and $w(t)\to0$ in $W^{2,q_0}(\Om)$.

\emph{Step 1: for small $t>0$, $\widehat\Om_t$ is a bounded convex domain whose boundary is of class $C^{3,\alpha}$ and has positive curvature.} $\pd\widehat\Om_t=T(\pd\Om)$ is a Jordan curve of class $C^{3,\alpha}$. Let $x\in\pd\Om\setminus\mathcal I_0$. Then $x\notin\supp Y_i$ for all $i$, so $T=T_t$ near $x$, and near $T(x)$ the curve $\pd\widehat\Om_t$ coincides with $\pd\Om^t$, whose curvature is positive by Lemma~\ref{lem:Tt}\,(c). Let $x\in\mathcal I_0$. The curvature of $T(\pd\Om)$ at $T(x)$ is a continuous function of the derivatives of $T$ up to order two at $x$; as $T\to\mathrm{id}$ in $C^2$, it converges to $\kappa(x)\ge k_0$ uniformly on $\mathcal I_0$. Hence it is at least $k_0/2$ on $T(\mathcal I_0)$ for small $t$. A Jordan curve of class $C^2$ with positive curvature bounds a convex domain.

\emph{Step 2: for small $t>0$, $\hat u_t$ is a solution of \eqref{LE} on $\widehat\Om_t$.} By Lemma~\ref{lem:cont}\,(a), $\hat u_t\in W^{2,q_0}(\widehat\Om_t)\cap W_0^{1,q_0}(\widehat\Om_t)$ and $-\Delta \hat u_t=((\hat u_t)_+)^p\ge0$ a.e.; by the maximum principle $\hat u_t\ge0$. Since $\|\hat u_t\circ T-u\|_{C^0(\overline\Om)}=\|w(t)\|_{C^0(\overline\Om)}\to0$, $\hat u_t\not\equiv0$ for small $t$. Thus $\hat u_t\in H_0^1(\widehat\Om_t)$ is a nonnegative, nonzero weak solution of $-\Delta \hat u_t=\hat u_t^p$, hence a solution of \eqref{LE} by Lemma~\ref{lem:reg}\,(a).

\emph{Step 3: $\cR_\Om(u)=S(\Om)$.} By Steps 1--2 and Theorem~\ref{thm:poscurv}, $\cR_{\widehat\Om_t}(\hat u_t)=S(\widehat\Om_t)$. Let $J=\det DT$ and $\mathcal A=J\,(DT)^{-1}(DT)^{-T}$. For $v\in H_0^1(\Om)\setminus\{0\}$, the function $v\circ T^{-1}$ belongs to $H_0^1(\widehat\Om_t)$ and
\[
\cR_{\widehat\Om_t}(v\circ T^{-1})=\frac{\int_\Om\nabla v\cdot\mathcal A\nabla v\dd x}{\bigl(\int_\Om|v|^mJ\dd x\bigr)^{2/m}} .
\]
Since $DT\to I$ uniformly, there are $\eta_t\to0$ with $1-\eta_t\le J\le1+\eta_t$ and $(1-\eta_t)|\xi|^2\le\xi\cdot\mathcal A\xi\le(1+\eta_t)|\xi|^2$. Hence
\[
\frac{1-\eta_t}{(1+\eta_t)^{2/m}}\,\cR_\Om(v)\le \cR_{\widehat\Om_t}(v\circ T^{-1})\le\frac{1+\eta_t}{(1-\eta_t)^{2/m}}\,\cR_\Om(v)\qquad(v\in H_0^1(\Om)\setminus\{0\}).
\]
Taking the infimum over $v$ gives the same bounds for $S(\widehat\Om_t)$ in terms of $S(\Om)$. With $v=u+w(t)$,
\[
\cR_\Om(u+w(t))\le\frac{(1+\eta_t)^{2/m}}{1-\eta_t}\,\cR_{\widehat\Om_t}(\hat u_t)=\frac{(1+\eta_t)^{2/m}}{1-\eta_t}\,S(\widehat\Om_t)\le\Bigl(\frac{1+\eta_t}{1-\eta_t}\Bigr)^{1+2/m}S(\Om).
\]
As $t\to0$, $w(t)\to0$ in $H_0^1(\Om)$ and in $L^m(\Om)$, so $\cR_\Om(u)\le S(\Om)$. Hence $u$ is a ground state of $\Om$.
\end{proof}

\section{A boundary comparison on an annulus}\label{sec:annulus}

This section and the next one do not use Section~\ref{sec:smooth}. Let $\Om$, $K$, $V$ be as in \eqref{bdrysetting}: $\pd\Om\in C^{3,\alpha}$ with $\kappa>0$, and \eqref{standing} holds. Let $\Gamma\subset\Om$ be a positively oriented Jordan curve of class $C^1$, $U_\Gamma\subset\Om$ the bounded component of $\R^2\setminus\Gamma$, and
\[
A=\Om\setminus\overline{U_\Gamma},\qquad\overline A=A\cup\Gamma\cup\pd\Om ,
\]
the annulus between $\Gamma$ and $\pd\Om$.

\begin{theorem}[Comparison on an annulus]\label{thm:annulus}
Let $u\in C^3(A)$ have derivatives up to order two continuous on $\overline A$ and derivatives up to order three continuous on $A\cup\pd\Om$, with
\[
u>0\ \text{ on }A\cup\Gamma,\qquad-\Delta u=u^p\ \text{ in }A,\qquad u=0\ \text{ on }\pd\Om .
\]
Assume that \eqref{tiltmeas} holds for some $\ell\in\R^2$, that is, $\mu_V=e^{\ell\cdot n}\mu_u$ for the flux measure $\mu_u$ of $u$ on $\pd\Om$. Then $F=F[u,V]$ does not satisfy both
\[
F\neq0\ \text{ on }\Gamma\qquad\text{and}\qquad\wind_\Gamma(F,0)\ge0 .
\]
\end{theorem}

The data \eqref{bdrysetting} hold with $\mathcal O=A$. The set $\{(u(x),\nabla u(x)):x\in\overline A\}$ is a compact subset of the set $\cU$ of Lemma~\ref{lem:bdryB}, because $u>0$ on $A\cup\Gamma$ and $\pd_\nu u<0$ on $\pd\Om$. As in the proof of Lemma~\ref{lem:bdryB}\,(c) it follows that
\begin{equation}\label{CRannulus}
F\in C^0(\overline A)\cap C^1(A),\qquad|\dbar F|\le C_A\,|F|\quad\text{in }A .
\end{equation}
The proof of Theorem~\ref{thm:annulus} uses three lemmas.

\subsection{The winding number of the outer trace}

\begin{lemma}\label{lem:outer}
Let $X\in C^2(\T)$ be real-valued, $\ell\in\R^2$, and $g(\theta)=X(\theta)+i\bigl(X'(\theta)-\ell\cdot\tau(\theta)\bigr)$. There is a set $\mathcal Z\subset\C$ of measure zero, containing $g(\T)$, such that for every $\xi\in\C\setminus\mathcal Z$
\[
\wind(g,\xi)\le1,\qquad\text{and}\qquad\wind(g,\xi)\le0\ \text{ if }\ell=0 .
\]
\end{lemma}

\begin{proof}
The curve $g$ is of class $C^1$, so $g(\T)$ has measure zero. The set $Z_X\subset\R$ of critical values of $X$ has measure zero. Let $\mathcal Z=g(\T)\cup(Z_X\times\R)$ and $\xi=\lambda_0+iy\notin\mathcal Z$. The set $\{X=\lambda_0\}$ is finite, because $X'\ne0$ at each of its points.

\emph{Crossings.} Let $\Lambda_\xi=\{\lambda_0+is:\ s>y\}$. We have $g(\theta)\in\Lambda_\xi$ if and only if $X(\theta)=\lambda_0$ and $X'(\theta)-\ell\cdot\tau(\theta)>y$. At such a point $\re g-\lambda_0=X-\lambda_0$ changes sign: the curve crosses $\Lambda_\xi$ from right to left if $X'(\theta)<0$ and from left to right if $X'(\theta)>0$. Let $\arg_\xi$ be the branch of the argument of $w-\xi$ on $\C\setminus(\Lambda_\xi\cup\{\xi\})$ with values in $(-\frac{3\pi}2,\frac\pi2)$. The function $\theta\mapsto\arg_\xi g(\theta)$ is continuous except at the crossings, where it jumps by $-2\pi$ (right to left) or by $+2\pi$ (left to right). Since it is periodic, the increment of a continuous argument of $g-\xi$ over one period is minus the sum of these jumps. Hence
\begin{equation}\label{crosscount}
\wind(g,\xi)=\#\{\theta:\ g(\theta)\in\Lambda_\xi,\ X'(\theta)<0\}-\#\{\theta:\ g(\theta)\in\Lambda_\xi,\ X'(\theta)>0\}.
\end{equation}

\emph{Comparison with a level set of $X$.} Let $I_y=\{\theta\in\T:\ -\ell\cdot\tau(\theta)>y\}$. If $g(\theta)\in\Lambda_\xi$ and $X'(\theta)<0$, then $-\ell\cdot\tau(\theta)>y-X'(\theta)>y$, so $\theta\in I_y$. Conversely, if $\theta\in I_y$, $X(\theta)=\lambda_0$ and $X'(\theta)>0$, then $X'(\theta)-\ell\cdot\tau(\theta)>y$, so $g(\theta)\in\Lambda_\xi$. By \eqref{crosscount},
\begin{equation}\label{crossIy}
\wind(g,\xi)\le\#\{\theta\in I_y:\ X=\lambda_0,\ X'<0\}-\#\{\theta\in I_y:\ X=\lambda_0,\ X'>0\}.
\end{equation}

\emph{Alternation.} Writing $\ell=|\ell|\,n(\theta_\ell)$, we have $-\ell\cdot\tau(\theta)=|\ell|\sin(\theta-\theta_\ell)$. Hence $I_y$ is empty, or all of $\T$, or an open arc; if $\ell=0$ it is empty or all of $\T$. Along $\T$, consecutive points of the finite set $\{X=\lambda_0\}$ have opposite signs of $X'$, because $X-\lambda_0$ has a constant sign between them and changes sign at each of them. Therefore the right-hand side of \eqref{crossIy} is $0$ if $I_y=\T$, belongs to $\{-1,0,1\}$ if $I_y$ is an arc, and is $0$ if $I_y$ is empty.
\end{proof}

\begin{remark}
The bound in Lemma~\ref{lem:outer} is one-sided, and it is sharp. For $X(\theta)=\frac12\cos(k\theta)$, $k\ge1$, and $\ell=0$, the curve $g(\theta)=\frac12\bigl(\cos(k\theta)-ik\sin(k\theta)\bigr)$ runs $k$ times clockwise along an ellipse and has winding number $-k$ about its centre. For $X(\theta)=\frac12\cos\theta$ and $\ell=(1,0)$ one has $g(\theta)=\frac12e^{i\theta}$, with winding number $1$ about $0$.
\end{remark}

\subsection{Degree and area}

\begin{lemma}
Let $G\in C^0(\overline A;\R^2)\cap C^1(A;\R^2)$ and let $\xi\in\R^2\setminus G(\Gamma\cup\pd\Om)$ be a regular value of $G$, that is, $J_G=\det DG\ne0$ at every point of $G^{-1}(\xi)\cap A$. Then $G^{-1}(\xi)\cap A$ is finite and, with $\Gamma$ and $\pd\Om$ positively oriented,
\begin{equation}\label{degree}
\begin{aligned}
\#\{x\in A:\ G(x)=\xi,\ J_G(x)>0\}&-\#\{x\in A:\ G(x)=\xi,\ J_G(x)<0\}\\
&=\wind_{\pd\Om}(G,\xi)-\wind_\Gamma(G,\xi).
\end{aligned}
\end{equation}
\end{lemma}

\begin{proof}
The set $G^{-1}(\xi)\cap\overline A$ is compact and contained in $A$; its points are isolated by the inverse function theorem, so it is finite: $\{x_1,\dots,x_k\}$. Choose disjoint closed discs $B_i\subset A$ centred at $x_i$, each contained in an open set on which $G$ is a diffeomorphism onto its image. Then $\wind_{\pd B_i}(G,\xi)=\pm1$ according to the sign of $J_G(x_i)$. On the compact set $A'=\overline A\setminus\bigcup_i B_i^\circ$ the continuous function $G-\xi$ does not vanish. Subdivide $A'$ into finitely many closed cells with piecewise $C^1$ boundaries, so small that the image under $G$ of each cell lies in a disc not containing $\xi$. Then the winding number of $G$ about $\xi$ along the boundary of each cell is zero. Adding over all cells, the contributions of the interior edges cancel, and there remains $\wind_{\pd\Om}(G,\xi)-\wind_\Gamma(G,\xi)-\sum_i\wind_{\pd B_i}(G,\xi)=0$.
\end{proof}

\begin{lemma}\label{lem:area}
Let $G\in C^1(A;\R^2)$ and $N_-(\xi)=\#\{x\in A:\ G(x)=\xi,\ J_G(x)<0\}$.
\begin{enumerate}[label=\textup{(\alph*)},leftmargin=*]
\item Almost every $\xi\in\R^2$ is a regular value of $G$.
\item For every Borel set $\mathcal S\subset\R^2$, with $(J_G)_-=\max\{-J_G,0\}$,
\[
\int_{\mathcal S}N_-(\xi)\dd\xi=\int_{A\cap G^{-1}(\mathcal S)}(J_G)_-\dd x .
\]
\end{enumerate}
\end{lemma}

\begin{proof}
By the area formula \cite[Chapter~3]{EG15}, applied on an increasing sequence of compact subsets of $A$ on which $G$ is Lipschitz, and by monotone convergence, every measurable set $\mathcal E\subset A$ satisfies $\int_{\mathcal E}|J_G|\dd x=\int_{\R^2}\#(\mathcal E\cap G^{-1}(\xi))\dd\xi$. Take $\mathcal E=\{J_G=0\}$ for (a) and $\mathcal E=\{J_G<0\}\cap G^{-1}(\mathcal S)$ for (b).
\end{proof}

\subsection{Proof of Theorem~\ref{thm:annulus}}

\emph{Step 1: change of frame.} Fix $o\in U_\Gamma$. For $x\ne o$ let $x_b(x)$ be the point where the ray from $o$ through $x$ meets $\pd\Om$, and $\theta(x)\in\T$ the normal angle of $\pd\Om$ at $x_b(x)$. Since $\pd\Om\in C^{3,\alpha}$ and $(x_b-o)\cdot\nu(x_b)>0$, the function $\theta$ is of class $C^2$ on $\R^2\setminus\{o\}$, and $\theta(\xO(\theta_0))=\theta_0$. Let $\psi(\theta)=\ell\cdot n(\theta)$, so that $\psi'=\ell\cdot\tau$, and for $x\in\overline A$ let
\begin{equation}\label{defM}
M(x)=\frac{1}{Q(\theta)\,\kappa(\theta)}\begin{pmatrix}1&0\\-\omega(\log Q)'(\theta)-\psi'(\theta)&\omega\end{pmatrix}\begin{pmatrix}\cos2\theta&-\sin2\theta\\ \sin2\theta&\cos2\theta\end{pmatrix},\qquad\theta=\theta(x),
\end{equation}
\[
G(x)=M(x)\begin{pmatrix}\re F(x)\\ \im F(x)\end{pmatrix}\in\R^2\cong\C .
\]
Since $Q\in C^2(\T)$ and $\kappa\in C^1(\T)$, $M\in C^1(\overline A)$; moreover $\det M=\omega/(Q\kappa)^2>0$. By \eqref{CRannulus}, $G\in C^0(\overline A)\cap C^1(A)$. The rotation in \eqref{defM} is multiplication by $e^{2i\theta}$. By \eqref{bdryF} and \eqref{tiltid}, at $x=\xO(\theta)$,
\begin{equation}
G(\xO(\theta))=\begin{pmatrix}1&0\\-\omega(\log Q)'-\psi'&\omega\end{pmatrix}\begin{pmatrix}X\\Y\end{pmatrix}=\begin{pmatrix}X\\X'-\ell\cdot\tau\end{pmatrix}=g(\theta),
\end{equation}
with $g$ as in Lemma~\ref{lem:outer}; $X\in C^2(\T)$ by Lemma~\ref{lem:tilt}. As $\theta\mapsto\xO(\theta)$ parametrizes $\pd\Om$ counterclockwise, $\wind_{\pd\Om}(G,\xi)=\wind(g,\xi)$ for $\xi\notin g(\T)$.

\emph{Step 2: the winding number on $\Gamma$.} Assume $F\ne0$ on $\Gamma$. For $s\in[0,1]$ let $M_s(x)$ be defined as in \eqref{defM}, with the scalar factor replaced by $1-s+s/(Q\kappa)$ and the triangular matrix replaced by its convex combination with the identity, with weights $s$ and $1-s$. These matrices are invertible, so $M_s(\re F,\im F)^T$ does not vanish on $\Gamma$, and by homotopy $\wind_\Gamma(G,0)=\wind_\Gamma(e^{2i\theta(x)}F(x),0)$. On $\Gamma$ the map $x\mapsto(x-o)/|x-o|$ has degree $\wind(\Gamma,o)=1$. The map $x\mapsto e^{i\theta(x)}$ is its composition with the radial parametrization of $\pd\Om$ from $o$ and with the Gauss map of $\pd\Om$, which are orientation-preserving homeomorphisms between circles. Thus a continuous determination of $\theta$ along $\Gamma$ increases by $2\pi$ over one circuit. Hence
\begin{equation}\label{innerwind}
\wind_\Gamma(G,0)=2+\wind_\Gamma(F,0).
\end{equation}

\emph{Step 3: the negative part of the Jacobian.} We claim that there is $C_1$ such that
\begin{equation}\label{negjac}
(J_G)_-\le C_1\,|G|^2\qquad\text{in }A .
\end{equation}
Identify $\R^2$ with $\C$. For $x\in A$ and $\zeta\in\C$, the derivative of $F$ is $DF(x)[\zeta]=(\pd_zF)\zeta+(\dbar F)\bar\zeta$, and therefore
\[
M^{-1}DG(x)[\zeta]=(\pd_zF)\,\zeta+\mathcal L_x[\zeta],\qquad\mathcal L_x[\zeta]=(\dbar F)\,\bar\zeta+M^{-1}\bigl(DM(x)[\zeta]\bigr)F(x).
\]
By \eqref{CRannulus}, $\|\mathcal L_x\|\le C_0|F(x)|$ with $C_0=C_A+\sup_A\|M^{-1}\|\,\|DM\|$. If $|\pd_zF(x)|>C_0|F(x)|$, then for every $s\in[0,1]$ the real-linear map $\zeta\mapsto(\pd_zF)\zeta+s\mathcal L_x[\zeta]$ is injective; its determinant is continuous in $s$, does not vanish, and equals $|\pd_zF|^2>0$ at $s=0$. Hence $\det(M^{-1}DG)>0$ and $J_G(x)>0$. If $|\pd_zF(x)|\le C_0|F(x)|$, then $\|DG(x)\|\le2C_0\|M\|\,|F(x)|$ and $|J_G(x)|\le\|DG(x)\|^2\le4C_0^2\|M\|^2\|M^{-1}\|^2|G(x)|^2$. This proves \eqref{negjac}.

\emph{Step 4: conclusion.} Suppose that $F\ne0$ on $\Gamma$ and $\wind_\Gamma(F,0)\ge0$. By \eqref{innerwind}, $\wind_\Gamma(G,0)\ge2$. Let $\eps_0=\min_\Gamma|G|>0$. For $|\xi|<\eps_0$ the curves $G\circ\Gamma-s\xi$, $0\le s\le1$, avoid $0$, so $\wind_\Gamma(G,\xi)=\wind_\Gamma(G,0)\ge2$. By Step~1, Lemma~\ref{lem:outer} and Lemma~\ref{lem:area}\,(a), for almost every $\xi$ with $|\xi|<\eps_0$ we have $\xi\notin G(\pd\Om)$, $\wind_{\pd\Om}(G,\xi)\le1$, and $\xi$ is a regular value of $G$. For such $\xi$, \eqref{degree} gives
\[
\#\{G=\xi,\ J_G>0\}-N_-(\xi)\le1-2=-1,\qquad\text{hence}\qquad N_-(\xi)\ge1 .
\]
Let $0<\eps<\eps_0$. By Lemma~\ref{lem:area}\,(b) with $\mathcal S=B_\eps(0)$ and by \eqref{negjac}, in which the right-hand side vanishes where $G=0$,
\[
\pi\eps^2\le\int_{|\xi|<\eps}N_-(\xi)\dd\xi=\int_{A\cap\{|G|<\eps\}}(J_G)_-\dd x\le C_1\,\eps^2\,\bigl|A\cap\{0<|G|<\eps\}\bigr| .
\]
The sets $A\cap\{0<|G|<\eps\}$ decrease to the empty set as $\eps\downarrow0$, so their measure tends to $0$. Dividing by $\eps^2$ gives $\pi\le C_1\,o(1)$, a contradiction. \qed

\section{Arbitrary convex domains}\label{sec:general}

\begin{theorem}\label{thm:general}
Let $\Om\subset\R^2$ be a bounded convex domain. Then every solution of \eqref{LE} is a ground state of $\Om$.
\end{theorem}

Throughout this section $\Om$ is a bounded convex domain with $0\in\Om$, and $u$ is a fixed solution of \eqref{LE}. By Lemma~\ref{lem:reg}, $u\in H^2(\Om)\cap C^\infty(\Om)\cap C^0(\overline\Om)$ and $\nabla u\in L^\infty(\Om)$. We fix $0<r<R$ with $\overline{B_{2r}(0)}\subset\Om\subset B_{R/2}(0)$, and we put
\[
\sigma_1=\|u\|_\infty+1,\qquad\Lambda_u=p\,\sigma_1^{\,p-1} .
\]
Let $\mathfrak g\in C^1(\R)$ be a bounded function with $\mathfrak g(\sigma)=(\sigma_+)^p$ for $\sigma\le\sigma_1$ and $0\le\mathfrak g'\le\Lambda_u$; for instance $\mathfrak g(\sigma)=\sigma_1^p+p\sigma_1^{p-1}\int_{\sigma_1}^{\sigma}(1-(s-\sigma_1))_+\dd s$ for $\sigma\ge\sigma_1$.

\subsection{Approximating domains and thin annuli}

\begin{lemma}[Poincar\'e inequality on a thin annulus]\label{lem:thin}
Let $D\subset\mathcal O$ be bounded convex domains with $B_r(0)\subset D$ and $\mathcal O\subset B_R(0)$, whose radial functions \eqref{polar} satisfy $R_{\overline{\mathcal O}}-R_{\overline D}\le w$ on $\T$. Then
\[
\int_{\mathcal O\setminus\overline D}z^2\dd x\le\frac{R\,w^2}{2r}\int_{\mathcal O\setminus\overline D}|\nabla z|^2\dd x\qquad\text{for all }z\in H_0^1(\mathcal O\setminus\overline D).
\]
\end{lemma}

\begin{proof}
By density it suffices to take $z\in C_c^\infty(\mathcal O\setminus\overline D)$. Fix $\vartheta$ and write $e=e(\vartheta)$, $R_1=R_{\overline D}(\vartheta)\ge r$, $R_2=R_{\overline{\mathcal O}}(\vartheta)\le R$. For $R_1\le\rho\le R_2$, since $z(R_1e)=0$,
\[
z(\rho e)^2=\Bigl(\int_{R_1}^{\rho}\pd_\rho z(\rho'e)\dd\rho'\Bigr)^2\le(\rho-R_1)\int_{R_1}^{R_2}|\nabla z(\rho'e)|^2\dd\rho'\le\frac{\rho-R_1}{r}\int_{R_1}^{R_2}|\nabla z(\rho'e)|^2\rho'\dd\rho' .
\]
Multiply by $\rho\le R$ and integrate over $\rho\in(R_1,R_2)$, using $\int_{R_1}^{R_2}(\rho-R_1)\dd\rho\le w^2/2$; then integrate over $\vartheta$.
\end{proof}

\begin{lemma}[Approximating domains]\label{lem:domains}
There are convex domains $D$ and $\Om_j$, $j\ge1$, with $C^\infty$ boundaries of positive curvature, such that:
\begin{enumerate}[label=\textup{(\alph*)},leftmargin=*]
\item $\overline{\Om_j}\to\overline\Om$ in Hausdorff distance, and $B_r(0)\subset D$, $\overline D\subset\Om\cap\Om_j$, $\Om_j\subset B_R(0)$ for all $j$;
\item with $A=\Om\setminus\overline D$ and $A_j=\Om_j\setminus\overline D$,
\begin{equation}\label{gap}
\int z^2\dd x\le\frac{1}{2\Lambda_u}\int|\nabla z|^2\dd x\qquad\text{for all }z\in H_0^1(A)\text{ and all }z\in H_0^1(A_j),\ j\ge1 .
\end{equation}
\end{enumerate}
\end{lemma}

\begin{proof}
Let $q=g_{\overline\Om}$ be the gauge of $\overline\Om$; it is convex, positively homogeneous of degree one and $1/(2r)$-Lipschitz (Lemma~\ref{lem:polar}). For $\eps,t>0$ let $q_\eps=q*\eta_\eps$, where $\eta_\eps\ge0$ is a smooth function supported in $B_\eps(0)$ with integral one, and
\[
G_{\eps,t}(y)=q_\eps(y)+t|y|^2,\qquad\Om(\eps,t)=\{y:\ G_{\eps,t}(y)<1\}.
\]
Then $G_{\eps,t}\in C^\infty$, $D^2G_{\eps,t}\ge2t\,I$, and $|q_\eps-q|\le\eps/(2r)$. Assume $\eps\le r$ and $tR^2\le1/4$. From $q-\eps/(2r)\le G_{\eps,t}\le q+\eps/(2r)+t|y|^2$ we get
\begin{equation}\label{sandwich}
\bigl(1-\tfrac{\eps}{2r}-tR^2\bigr)\,\Om\ \subset\ \Om(\eps,t)\ \subset\ \bigl(1+\tfrac{\eps}{2r}\bigr)\,\Om ,
\end{equation}
because $|y|<R$ on $\Om$. In particular $\Om(\eps,t)$ is a bounded convex domain and $G_{\eps,t}(0)<1$. If $G_{\eps,t}(y)=1$, convexity gives $G_{\eps,t}(0)\ge1-y\cdot\nabla G_{\eps,t}(y)$, hence $\nabla G_{\eps,t}(y)\ne0$. So $\pd\Om(\eps,t)=\{G_{\eps,t}=1\}$ is a $C^\infty$ curve with outward normal $\nu=\nabla G_{\eps,t}/|\nabla G_{\eps,t}|$. If $y(s)$ is its counterclockwise arclength parametrization, then $y'=\tau$, $y''=-\kappa\,\nu$, and differentiating $G_{\eps,t}(y(s))=1$ twice gives $0=D^2G_{\eps,t}[\tau,\tau]-\kappa\,|\nabla G_{\eps,t}|$. Hence the curvature is $\kappa=D^2G_{\eps,t}[\tau,\tau]/|\nabla G_{\eps,t}|\ge2t/|\nabla G_{\eps,t}|>0$.

Choose $\delta\in(0,\frac18)$ with $9\,\delta^2R^3\Lambda_u\le r$, then $\eps_*,t_*$ so small that $\frac{\eps_*}{2r}+t_*R^2\le\frac\delta2$, and let
\[
D=(1-\delta)\,\Om(\eps_*,t_*),\qquad\Om_j=\Om(\eps_j,t_j)\quad\text{with }\eps_j,t_j\downarrow0,\ \ \tfrac{\eps_j}{2r}+t_jR^2\le\tfrac\delta8 .
\]
By \eqref{sandwich}, $(1-2\delta)\Om\subset D\subset(1-\frac\delta2)\Om$ and $(1-\frac\delta8)\Om\subset\Om_j\subset(1+\delta)\Om$, and $\overline{\Om_j}\to\overline\Om$. This gives (a). The radial functions satisfy $R_{\overline{\Om_j}}-R_{\overline D}\le3\delta R_{\overline\Om}\le3\delta R$ and $R_{\overline\Om}-R_{\overline D}\le2\delta R$. Lemma~\ref{lem:thin} with $w=3\delta R$ gives \eqref{gap}, since $R\,(3\delta R)^2/(2r)\le1/(2\Lambda_u)$.
\end{proof}

We fix $D$, $\Om_j$, $A$, $A_j$ as in Lemma~\ref{lem:domains}, a function $\chi_0\in C_c^\infty\bigl((1-\frac\delta4)\Om\bigr)$ with $\chi_0=1$ on a neighbourhood of $\overline D$, and
\[
\zeta=\chi_0\,u\in C_c^\infty(\Om),\qquad\supp\zeta\subset\Om\cap\Om_j\ \text{ for all }j .
\]

\subsection{The annular problems}

\begin{lemma}\label{lem:fixed}
Let $\mathcal A$ be one of the sets $A$, $A_j$. There is exactly one $z\in H_0^1(\mathcal A)$ such that
\begin{equation}\label{weakann}
\int_{\mathcal A}\nabla z\cdot\nabla\phi\dd x=\int_{\mathcal A}\bigl(\mathfrak g(z+\zeta)+\Delta\zeta\bigr)\phi\dd x\qquad\text{for all }\phi\in H_0^1(\mathcal A).
\end{equation}
For $\mathcal A=A$ this function is $z=(u-\zeta)|_A$.
\end{lemma}

\begin{proof}
For $z_1\in L^2(\mathcal A)$ let $\mathfrak S(z_1)\in H_0^1(\mathcal A)$ be the weak solution of $-\Delta z=\mathfrak g(z_1+\zeta)+\Delta\zeta$. If $z=\mathfrak S(z_1)$ and $z'=\mathfrak S(z_1')$, testing the difference of the equations with $z-z'$ and using \eqref{gap},
\[
2\Lambda_u\|z-z'\|_2^2\le\int|\nabla(z-z')|^2=\int\bigl(\mathfrak g(z_1+\zeta)-\mathfrak g(z_1'+\zeta)\bigr)(z-z')\le\Lambda_u\|z_1-z_1'\|_2\,\|z-z'\|_2 .
\]
So $\mathfrak S$ is a contraction of $L^2(\mathcal A)$ with constant $\frac12$; its unique fixed point is the unique solution of \eqref{weakann}. Let $\mathcal A=A$. The function $(1-\chi_0)u$, extended by zero, belongs to $H^1(\R^2)$ and vanishes outside $\Om$ and on a neighbourhood of $\overline D$; by Lemma~\ref{lem:zeroext}\,(b), $z:=u-\zeta\in H_0^1(A)$. For $\phi\in H_0^1(A)\subset H_0^1(\Om)$ we have $\int\nabla u\cdot\nabla\phi=\int u^p\phi=\int\mathfrak g(u)\phi$, because $0\le u\le\sigma_1$; subtracting $\int\nabla\zeta\cdot\nabla\phi=-\int\Delta\zeta\,\phi$ gives \eqref{weakann}.
\end{proof}

Let $z_j\in H_0^1(A_j)$ be the solution of \eqref{weakann} for $\mathcal A=A_j$, extended by zero to $\R^2$, and $z=u-\zeta$ on $A$, extended by zero. Put
\[
u_j=z_j+\zeta\quad\text{on }\overline{A_j}.
\]

\begin{lemma}[The annular solutions]\label{lem:uj}
There is $C_*$ such that, for all sufficiently large $j$:
\begin{enumerate}[label=\textup{(\alph*)},leftmargin=*]
\item $u_j\in C^2(\overline{A_j})$, $-\Delta u_j=\mathfrak g(u_j)$ and $u_j>0$ in $A_j$, $u_j=u$ on $\pd D$, $u_j=0$ on $\pd\Om_j$;
\item $0<u_j(x)\le C_*\dist(x,\pd\Om_j)$ for $x\in A_j$, and $0<-\pd_\nu u_j\le C_*$ on $\pd\Om_j$;
\item $z_j\to z$ in $H^1(\R^2)$; consequently $\mathbf 1_{A_j}\nabla u_j\to\mathbf 1_A\nabla u$ in $L^2(\R^2)$ and $\mathbf 1_{A_j}u_j\to\mathbf 1_Au$ in $L^m(\R^2)$;
\item $u_j\to u$ in $C^2(\mathcal C)$ for every compact set $\mathcal C\subset A$, and uniformly on every compact set $\mathcal C\subset A\cup\pd D$;
\item $u_j\le\sigma_1$ on $\overline{A_j}$; hence $-\Delta u_j=u_j^p$ in $A_j$, and $u_j\in C^{3,\beta}(\overline{A_j})$ for some $\beta\in(0,1)$.
\end{enumerate}
\end{lemma}

\begin{proof}
(a) The right-hand side $f_j=\mathfrak g(u_j)+\Delta\zeta$ of the equation for $z_j$ is bounded, and $\pd A_j=\pd\Om_j\cup\pd D$ is smooth. Hence $z_j\in W^{2,s}(A_j)$ for all $s<\infty$ \cite[Theorem~9.15]{GT01}, so $z_j\in C^{1,\beta}(\overline{A_j})$; then $f_j$ is Lipschitz and $z_j\in C^{2,\beta}(\overline{A_j})$ \cite[Theorem~6.14]{GT01}. On $\pd D$, $\zeta=u$ and on $\pd\Om_j$, $\zeta=0$; this gives the boundary values. Since $-\Delta u_j=\mathfrak g(u_j)\ge0$ in $A_j$, $u_j\ge0$ on $\pd A_j$ and $u_j>0$ on $\pd D$, the strong maximum principle gives $u_j>0$ in $A_j$.

(b) Let $d_0=\dist(\overline D,\pd\Om)>0$ and $D_1=\diam\Om+1$. For large $j$, $\dist(\overline D,\pd\Om_j)\ge d_0/2$ and $\diam\Om_j\le D_1$. Let $C_*=\|\mathfrak g\|_\infty D_1+2\|u\|_\infty/d_0$. For a supporting line $\ell$ of $\Om_j$ let $t=\dist(\cdot,\ell)$ and $w_*=C_*t-\frac12\|\mathfrak g\|_\infty t^2$. In $A_j$, $-\Delta w_*=\|\mathfrak g\|_\infty\ge\mathfrak g(u_j)=-\Delta u_j$. On $\overline{\Om_j}$ we have $0\le t\le D_1$, hence $w_*\ge t\,(C_*-\frac12\|\mathfrak g\|_\infty D_1)\ge0$; in particular $w_*\ge0=u_j$ on $\pd\Om_j$. On $\pd D$, $t\ge d_0/2$ and $w_*\ge\frac{d_0}2\cdot\frac{2\|u\|_\infty}{d_0}\ge u=u_j$. By the maximum principle $u_j\le w_*\le C_*t$ in $A_j$. Choosing $\ell$ at a point of $\pd\Om_j$ nearest to $x$, as in the proof of Lemma~\ref{lem:reg}\,(c), gives the first claim. The bound $-\pd_\nu u_j\le C_*$ follows, and $-\pd_\nu u_j>0$ by Hopf's lemma.

(c) Testing \eqref{weakann} with $z_j$ and using \eqref{gap}, $\int|\nabla z_j|^2\le(\|\mathfrak g\|_\infty+\|\Delta\zeta\|_\infty)|B_R(0)|^{1/2}\|z_j\|_2\le C\|\nabla z_j\|_2$. So $(z_j)$ is bounded in $H^1(\R^2)$; along a subsequence $z_j\rightharpoonup z_*$ in $H^1$ and $z_j\to z_*$ in $L^2$. Since $z_j=0$ in $D$ and outside $\Om_j$, the limit vanishes a.e.\ in $D$ and outside $\overline\Om$, so $z_*\in H_0^1(A)$ by Lemma~\ref{lem:zeroext}\,(b). Let $\phi\in C_c^\infty(A)$; then $\supp\phi\subset A_j$ for large $j$, and passing to the limit in \eqref{weakann} (using that $\mathfrak g$ is Lipschitz) shows that $z_*$ satisfies \eqref{weakann} on $A$ for all $\phi\in C_c^\infty(A)$, hence for all $\phi\in H_0^1(A)$. By Lemma~\ref{lem:fixed}, $z_*=z$, and the whole sequence converges. Moreover
\[
\int|\nabla z_j|^2=\int\bigl(\mathfrak g(z_j+\zeta)+\Delta\zeta\bigr)z_j\ \longrightarrow\ \int\bigl(\mathfrak g(z+\zeta)+\Delta\zeta\bigr)z=\int|\nabla z|^2 ,
\]
so the convergence is strong in $H^1$. Since $\mathbf 1_{A_j}\to\mathbf 1_A$ a.e., $\mathbf 1_{A_j}\nabla u_j=\nabla z_j+\mathbf 1_{A_j}\nabla\zeta\to\nabla z+\mathbf 1_A\nabla\zeta=\mathbf 1_A\nabla u$ in $L^2$, and likewise $\mathbf 1_{A_j}u_j\to\mathbf 1_Au$ in $L^2$. By (b), $0\le u_j\le C_*D_1$, so the last convergence also holds in $L^m$.

(d) Let $\mathcal C\subset A$ be compact. For large $j$, a fixed neighbourhood of $\mathcal C$ is contained in $A_j$, where $0\le u_j\le C_*D_1$ and $-\Delta u_j=\mathfrak g(u_j)$ with $\mathfrak g$ Lipschitz. Interior $W^{2,s}$ and Schauder estimates \cite{GT01} bound $u_j$ in $C^{2,\beta}(\mathcal C)$, uniformly in $j$. By the Arzel\`a--Ascoli theorem and (c), $u_j\to u$ in $C^2(\mathcal C)$. Near the smooth curve $\pd D$, where $z_j=0$, the local boundary $W^{2,s}$ estimate \cite[Theorem~9.13]{GT01} bounds $z_j$ in $C^{1,\beta}$ on compact subsets of $A\cup\pd D$, uniformly in $j$; this gives the uniform convergence.

(e) Suppose $u_j(x_j)>\sigma_1$ for infinitely many $j$, with $x_j\in\overline{A_j}$. By (b), $\dist(x_j,\pd\Om_j)\ge d_1:=\sigma_1/C_*$. For a convex body $P$ put $d_P(x)=\min_{n\in\Sone}(h_P(n)-x\cdot n)$; by considering the supporting half-planes of $P$, $d_P$ is positive exactly on $P^\circ$, where it equals the distance to $\pd P$. Since $|d_{\overline{\Om_j}}-d_{\overline\Om}|\le\|h_{\overline{\Om_j}}-h_{\overline\Om}\|_\infty\to0$, for large $j$ the points $x_j$ lie in the compact set $\mathcal C=\{x\in\overline\Om\setminus D:\ \dist(x,\pd\Om)\ge d_1/2\}\subset A\cup\pd D$, on which $u_j\to u\le\|u\|_\infty$ uniformly by (d). This is a contradiction. Hence $\mathfrak g(u_j)=u_j^p$. As in the proof of Lemma~\ref{lem:reg}\,(d), $u_j^p\in C^{1,\beta}(\overline{A_j})$, and since the boundary values of $u_j$ are smooth on the smooth boundary of $A_j$, $u_j\in C^{3,\beta}(\overline{A_j})$ \cite[Theorem~6.19]{GT01}.
\end{proof}

\subsection{The outer flux measures and their tilt}

For large $j$ the function $u_j$ satisfies \eqref{collarclass} with $D=\Om_j$, $\mathcal N=\overline{\Om_j}\setminus\overline D$ and $\sigma=1$. Let $\mu_j$ be its flux measure on $\pd\Om_j$, and let $\mu=\mu_u$ be the flux measure of $u$ on $\pd\Om$:
\[
\int_{\Sone}g\dd\mu_j=\int_{\pd\Om_j}g(\nu)\,(\pd_\nu u_j)^2\dd s,\qquad\int_{\Sone}g\dd\mu=\int_{\pd\Om}g(\nu)\,(\pd_\nu u)^2\dd s .
\]

\begin{lemma}\label{lem:muj}
\begin{enumerate}[label=\textup{(\alph*)},leftmargin=*]
\item $\mu_j\rightharpoonup\mu$ weakly.
\item $\mu$ is centered: $\int_{\Sone}n\dd\mu(n)=0$.
\item $\int_{\Sone}(e\cdot n)_+\dd\mu(n)>0$ for every unit vector $e$.
\end{enumerate}
\end{lemma}

\begin{proof}
(a) Apply Lemma~\ref{lem:fluxconv} with $P_j=\overline{\Om_j}$, $P=\overline\Om$, $Z=\overline D$, $v_j=u_j$, $v=u$ and $\sigma_j=\sigma=1$. The stress tensors $T_j$ of $u_j$ on $A_j$ and $T$ of $u$ on $A$, extended by zero, satisfy $T_j\to T$ in $L^1(\R^2)$ by Lemma~\ref{lem:uj}\,(c), with the two estimates used in the proof of Lemma~\ref{lem:limit}\,(a). The normal derivatives are bounded by Lemma~\ref{lem:uj}\,(b).

(b) This is \eqref{center} for $v=u$.

(c) Suppose $\int(e\cdot n)_+\dd\mu=0$ for some unit vector $e$. Use coordinates $x=y\,e^\perp+t\,e$. There are an interval $(y_1,y_2)$ and a concave Lipschitz function $\mathfrak b$ on it such that $\mathcal G=\{y\,e^\perp+\mathfrak b(y)e:\ y_1<y<y_2\}$ is a relatively open arc of $\pd\Om$ with $\Om$ below it. At almost every point of $\mathcal G$, $e\cdot\nu=(1+\mathfrak b'^2)^{-1/2}>0$, so $\pd_\nu u=0$ a.e.\ on $\mathcal G$. Let $B$ be a disc centred at a point of $\mathcal G$ with $B\cap\pd\Om\subset\mathcal G$, and let $\tilde u=u$ in $B\cap\Om$, $\tilde u=0$ in $B\setminus\Om$. Then $\tilde u\in H^1(B)$, and for every $\phi\in C_c^\infty(B)$ with $\phi\ge0$, Green's formula in $B\cap\Om$ gives
\[
\int_B\nabla\tilde u\cdot\nabla\phi\dd x=\int_{B\cap\Om}u^p\phi\dd x+\int_{B\cap\pd\Om}(\pd_\nu u)\,\phi\dd s=\int_{B\cap\Om}u^p\phi\dd x\ge0 .
\]
So $\tilde u\ge0$ is weakly superharmonic in $B$ and vanishes on the nonempty open set $B\setminus\overline\Om$. By the strong maximum principle \cite[Theorem~8.19]{GT01}, $\tilde u\equiv0$ in $B$, which contradicts $u>0$ in $\Om$.
\end{proof}

In the notation of Section~\ref{subsec:normal} for $\Om_j$, let $Q_j(\theta)=-\pd_\nu u_j(x_{\Om_j}(\theta))$ and let $\kappa_j(\theta)$ be the curvature of $\pd\Om_j$; by \eqref{fluxdens}, $\dd\mu_j=(Q_j^2/\kappa_j)\dd\theta$. By Lemma~\ref{lem:uj}\,(b),(e), $Q_j$ is positive and of class $C^2$, and $\kappa_j$ is positive and smooth.

\begin{lemma}[Centering by a tilt]\label{lem:tiltj}
For every large $j$ there is exactly one $\ell_j\in\R^2$ such that the measure $\hat\mu_j=e^{\ell_j\cdot n}\mu_j$ is centered. Moreover $\ell_j\to0$, $\hat\mu_j\rightharpoonup\mu$, and
\begin{equation}\label{fhat}
\dd\hat\mu_j=\hat f_j\dd\theta,\qquad\hat f_j(\theta)=e^{\ell_j\cdot n(\theta)}\,\frac{Q_j(\theta)^2}{\kappa_j(\theta)},\qquad\hat f_j\in C^{1,\beta}(\T),\quad\hat f_j>0 .
\end{equation}
\end{lemma}

\begin{proof}
Let $\Phi_j(\ell)=\int_{\Sone}e^{\ell\cdot n}\dd\mu_j(n)$ for $\ell\in\R^2$. Then
\[
\nabla\Phi_j(\ell)=\int_{\Sone}n\,e^{\ell\cdot n}\dd\mu_j,\qquad D^2\Phi_j(\ell)[v,v]=\int_{\Sone}(v\cdot n)^2e^{\ell\cdot n}\dd\mu_j>0\quad(v\ne0),
\]
since $\mu_j$ has a positive density. So $\Phi_j$ is strictly convex. For $\ell\ne0$, on the arc $\{n:\ n\cdot\ell\ge|\ell|/2\}$, of length $2\pi/3$, we have $e^{\ell\cdot n}\ge e^{|\ell|/2}$; hence $\Phi_j(\ell)\ge\frac{2\pi}3\,e^{|\ell|/2}\min(Q_j^2/\kappa_j)\to\infty$ as $|\ell|\to\infty$. Therefore $\Phi_j$ has a unique critical point $\ell_j$, its minimum point, and $\nabla\Phi_j(\ell_j)=0$ says that $\hat\mu_j$ is centered.

Let $\Phi(\ell)=\int e^{\ell\cdot n}\dd\mu$. By Lemma~\ref{lem:muj}\,(a), $\Phi_j\to\Phi$ pointwise and $\mu_j(\Sone)$ is bounded; since $|\nabla\Phi_j(\ell)|\le e^{|\ell|}\mu_j(\Sone)$, the convergence is locally uniform. By Lemma~\ref{lem:muj}\,(b), $\nabla\Phi(0)=0$. By Lemma~\ref{lem:muj}\,(c), applied to $e=\pm v/|v|$, the measure $\mu$ charges $\{n:\ v\cdot n\ne0\}$ for every $v\ne0$, so $D^2\Phi(\ell)[v,v]=\int(v\cdot n)^2e^{\ell\cdot n}\dd\mu>0$: $\Phi$ is strictly convex with minimum point $0$. Let $\eps>0$ and $m_\eps=\min_{|\ell|=\eps}\Phi-\Phi(0)>0$. For large $j$, $|\Phi_j-\Phi|<m_\eps/3$ on $\overline{B_\eps(0)}$, hence $\Phi_j>\Phi_j(0)$ on $\{|\ell|=\eps\}$. If $|\ell_j|\ge\eps$, the point $\ell'=\eps\,\ell_j/|\ell_j|$ of the segment $[0,\ell_j]$ would satisfy $\Phi_j(\ell')\le\max\{\Phi_j(0),\Phi_j(\ell_j)\}=\Phi_j(0)$ by convexity, a contradiction. So $|\ell_j|<\eps$ for large $j$.

For $g\in C(\Sone)$, $\int g\dd\hat\mu_j-\int g\dd\mu=\int g\,(e^{\ell_j\cdot n}-1)\dd\mu_j+\int g\dd\mu_j-\int g\dd\mu\to0$. Finally \eqref{fhat} follows from \eqref{fluxdens} and the regularity of $Q_j$ and $\kappa_j$.
\end{proof}

\subsection{The comparison bodies}

For large $j$ the density $\hat f_j$ satisfies the hypotheses of Proposition~\ref{prop:presc}. Let $K_j$, $V_j$, $P_j$, $v_j$ and $\rho_j$ be the objects given by that proposition for $f=\hat f_j$. Thus $K_j=\rho_jP_j$ has a boundary of class $C^{3,\delta_j}$ with positive curvature, $V_j$ is the ground state of $K_j^\circ$, and by \eqref{measK}
\begin{equation}\label{tiltj}
\frac{Q_{K_j}(\theta)^2}{\kappa_{K_j}(\theta)}=e^{\ell_j\cdot n(\theta)}\,\frac{Q_j(\theta)^2}{\kappa_j(\theta)}\qquad\text{for all }\theta\in\T .
\end{equation}
Let $B_j(t,\xi)$ be the function \eqref{defB} for the pair $(K_j,V_j)$.

\begin{lemma}[Compactness of the comparison bodies]\label{lem:Kj}
After translations of the $K_j$ and passing to a subsequence, there is a convex body $K$, with ground state $V$ and associated function $B$ from \eqref{defB}, such that:
\begin{enumerate}[label=\textup{(\alph*)},leftmargin=*]
\item $K_j\to K$ in Hausdorff distance, and $V_j\to V$ in $C^2(\mathcal C)$ for every compact set $\mathcal C\subset K^\circ$;
\item $B_j\to B$ uniformly on every compact subset of $(0,\infty)\times\R^2$.
\end{enumerate}
\end{lemma}

\begin{proof}
\emph{Step 1: uniform bounds.} Let $m_j(e)=\int(e\cdot n)_+\dd\hat\mu_j$ and $m(e)=\int(e\cdot n)_+\dd\mu$ for unit vectors $e$. Since $\hat\mu_j\rightharpoonup\mu$ and $|m_j(e)-m_j(e')|\le|e-e'|\,\hat\mu_j(\Sone)$, $m_j\to m$ uniformly; by Lemma~\ref{lem:muj}\,(c) and continuity, $m_*:=\min m>0$, so $m_j\ge m_*/2$ for large $j$. By Proposition~\ref{prop:presc}\,(iii), $\int h_{P_j}\dd\hat\mu_j=1$. This constraint is invariant under translations of $P_j$, because $\hat\mu_j$ is centered. Translate $P_j$ so that one endpoint of a diameter is $0$, and let $L\,e$ be the other endpoint, with $|e|=1$ and $L=\diam P_j$. As in the proof of Lemma~\ref{lem:apriori}\,(a), $h_{P_j}(n)\ge L(e\cdot n)_+$, and therefore $1\ge L\,m_j(e)$. Hence $\diam P_j\le D_2:=2/m_*$ and $S(P_j)\ge S(B_{D_2}(0))$. The disc of radius $1/\hat\mu_j(\Sone)$ satisfies the constraint in Proposition~\ref{prop:presc}\,(iii), so by minimality and \eqref{scalingS}, $S(P_j)\le\hat\mu_j(\Sone)^{4/m}S(B_1(0))$, which is bounded because $\hat\mu_j(\Sone)\to\mu(\Sone)$. By \eqref{rhoformula}, the numbers $\rho_j$ lie in a compact subset of $(0,\infty)$.

\emph{Step 2: convergence.} As in the proofs of Lemmas~\ref{lem:exist} and \ref{lem:limit}, along a subsequence $P_j\to P$ in Hausdorff distance, $\rho_j\to\rho$, $v_j\to v$ in $L^m(\R^2)$ and $\nabla v_j\to\nabla v$ in $L^2(\R^2)$, where $P$ is a convex body, $S(P_j)\to S(P)$, and $v$ is a minimizer on $P$ as in Lemma~\ref{lem:min}\,(a). Let $K=\rho P$ and $V(y)=\rho^{-\gamma}S(P)^{1/(p-1)}v(y/\rho)$; $V$ is the ground state of $K^\circ$ (Lemma~\ref{lem:min}\,(c),(e) and Theorem~\ref{thm:known}). Then $K_j\to K$, and $V_j(y)=\rho_j^{-\gamma}S(P_j)^{1/(p-1)}v_j(y/\rho_j)\to V$ in $L^m(\R^2)$. By Remark~\ref{rem:uniform}, $\sup_j\|V_j\|_\infty<\infty$. Let $\mathcal C\subset K^\circ$ be compact. For large $j$ a fixed neighbourhood of $\mathcal C$ is contained in $K_j^\circ$; there $-\Delta V_j=V_j^p$ with uniform bounds, so interior Schauder estimates bound $V_j$ in $C^{2,\beta}(\mathcal C)$, and $V_j\to V$ in $C^2(\mathcal C)$. This proves (a).

\emph{Step 3: convergence of the inverse gradient maps.} Let $W_j=V_j^{-a}$ and $W=V^{-a}$. Since $V>0$ on compact subsets of $K^\circ$, (a) gives $W_j\to W$ in $C^2(\mathcal C)$ for compact $\mathcal C\subset K^\circ$. Fix $q_0\in\R^2$, let $\eta_0=(\nabla W)^{-1}(q_0)$, and let $s>0$ be so small that $\overline{B_s(\eta_0)}\subset K^\circ$. The function $y\mapsto W(y)-q_0\cdot y$ is strictly convex with critical point $\eta_0$, hence
\[
\delta_1:=\min_{|y-\eta_0|=s}\bigl(W(y)-q_0\cdot y\bigr)-\bigl(W(\eta_0)-q_0\cdot\eta_0\bigr)>0 .
\]
Let $|q-q_0|<\delta_1/(8s)$ and let $j$ be so large that $\overline{B_s(\eta_0)}\subset K_j^\circ$ and $|W_j-W|<\delta_1/8$ on $\overline{B_s(\eta_0)}$. For $|y-\eta_0|=s$,
\[
\bigl(W_j(y)-q\cdot y\bigr)-\bigl(W_j(\eta_0)-q\cdot\eta_0\bigr)\ge\delta_1-2\cdot\tfrac{\delta_1}8-|q-q_0|\,s>0 .
\]
So $W_j-q\cdot y$ has a minimum point in the open disc $B_s(\eta_0)$; there $\nabla W_j=q$, and by Lemma~\ref{lem:fit}\,(a) this point is $(\nabla W_j)^{-1}(q)$. The same holds for $W$. Hence $|(\nabla W_j)^{-1}(q)-(\nabla W)^{-1}(q)|<2s$ for $|q-q_0|<\delta_1/(8s)$ and large $j$. Covering a compact set $\mathcal Q\subset\R^2$ by finitely many such discs, we obtain that $(\nabla W_j)^{-1}\to(\nabla W)^{-1}$ uniformly on $\mathcal Q$, and that the points $(\nabla W_j)^{-1}(q)$, $q\in\mathcal Q$, lie in a compact subset of $K^\circ$ for large $j$.

\emph{Step 4: proof of \textup{(b)}.} Let $\mathcal T\subset(0,\infty)\times\R^2$ be compact; then $q=-a\,t^{-a-1}\xi$ ranges in a compact set $\mathcal Q$ for $(t,\xi)\in\mathcal T$. By Step~3, the functions $\eta_j(t,\xi)=(\nabla W_j)^{-1}(q)$ converge uniformly on $\mathcal T$ to $\eta(t,\xi)$ and take values in a compact subset of $K^\circ$. By \eqref{fit} and \eqref{defB}, $r_j=t^{-a}/W_j(\eta_j)\to r$ and $B_j=r_j^{-\gamma-2}D^2V_j(\eta_j)\to B$ uniformly on $\mathcal T$.
\end{proof}

\subsection{Proof of Theorem~\ref{thm:general}}

Let $K$, $V$, $B$ be as in Lemma~\ref{lem:Kj}, and let $F=F[u,V]$ on $\Om$ (Definition~\ref{def:B} with $\mathcal O=\Om$). If $F\equiv0$, then $u$ is a ground state of $\Om$ by Lemma~\ref{lem:rigid}. Suppose $F\not\equiv0$.

\emph{Step 1: a curve around $D$.} By Corollary~\ref{cor:index}\,(a) the zeros of $F$ in $\Om$ are isolated. Let $s_0=\dist(\overline D,\pd\Om)$ and, for $0<s<s_0$, $D^s=\{x:\ \dist(x,\overline D)<s\}$. Then $\overline{D^s}\subset\Om$, and $\pd D^s=\{x+s\,\nu(x):x\in\pd D\}$ is a $C^\infty$ Jordan curve contained in $A$. Only finitely many zeros of $F$ lie in the compact set $\{s_0/4\le\dist(\cdot,\overline D)\le s_0/2\}$, so there is $s\in(s_0/4,s_0/2)$ such that $F\ne0$ on $\Gamma:=\pd D^s$. By Corollary~\ref{cor:index}\,(b) with $U=D^s$,
\begin{equation}\label{windGamma}
\min_\Gamma|F|>0,\qquad\wind_\Gamma(F,0)\ge0 .
\end{equation}

\emph{Step 2: the approximating fields.} For large $j$ we have $\Gamma\subset A_j$. Let $F_j=F[u_j,V_j]$ on $A_j$ (Definition~\ref{def:B} with $\mathcal O=A_j$). By Lemma~\ref{lem:uj}\,(d), $u_j\to u$ in $C^2(\Gamma)$, so the data $(u_j(x),\nabla u_j(x))$ and $(u(x),\nabla u(x))$, $x\in\Gamma$, lie in a compact subset of $(0,\infty)\times\R^2$. By Lemma~\ref{lem:Kj}\,(b) and the continuity of $B$,
\[
\sup_\Gamma|F_j-F|\le\sup_\Gamma|D^2u_j-D^2u|+\sup_\Gamma\bigl|B_j(u_j,\nabla u_j)-B(u,\nabla u)\bigr|\longrightarrow0 .
\]
Fix $j$ so large that $\sup_\Gamma|F_j-F|<\min_\Gamma|F|$ and that Lemmas~\ref{lem:uj} and \ref{lem:tiltj} apply. Then $(1-s)F+sF_j$ does not vanish on $\Gamma$ for $0\le s\le1$, and by \eqref{windGamma}
\[
F_j\ne0\ \text{ on }\Gamma,\qquad\wind_\Gamma(F_j,0)=\wind_\Gamma(F,0)\ge0 .
\]

\emph{Step 3: contradiction.} Apply Theorem~\ref{thm:annulus} to the domain $\Om_j$, the body $K_j$ with ground state $V_j$, the curve $\Gamma$, the function $u_j$ on the closed annulus between $\Gamma$ and $\pd\Om_j$, and $\ell=\ell_j$. The hypotheses hold: $\pd\Om_j$ is smooth with positive curvature (Lemma~\ref{lem:domains}); $K_j$ satisfies \eqref{standing}; $u_j\in C^{3,\beta}(\overline{A_j})$ is positive, solves $-\Delta u_j=u_j^p$ and vanishes on $\pd\Om_j$ (Lemma~\ref{lem:uj}); and \eqref{tiltmeas} is \eqref{tiltj}. The theorem excludes $F_j\ne0$ on $\Gamma$ with $\wind_\Gamma(F_j,0)\ge0$. This contradicts Step~2. Hence $F\equiv0$, and Lemma~\ref{lem:rigid} gives $r>0$ and $c\in\R^2$ with $u=V_{r,c}$ and $\Om=c+rK^\circ$. In particular $u$ is a ground state of $\Om$.

\emph{Step 4: $r=1$.} This step is not needed for Theorem~\ref{thm:general}; it identifies $\Om$ with a translate of the limit body $K$. Since $K_j\to K$ in Hausdorff distance, $h_{K_j}\to h_K$ uniformly, and $\mu_{V_j}=\hat\mu_j\rightharpoonup\mu_u$ by Lemma~\ref{lem:tiltj}. The functions $V_j$, extended by zero, converge to $V$ in $L^m(\R^2)$ (Step~2 of the proof of Lemma~\ref{lem:Kj}). Applying \eqref{center} on $K_j^\circ$ and on $K^\circ$, with $\sigma=1$, we obtain
\[
\int_{\Sone}h_K\dd\mu_u=\lim_j\int_{\Sone}h_{K_j}\dd\mu_{V_j}=\frac4m\lim_j\int_{K_j}V_j^m\dd x=\frac4m\int_KV^m\dd x=\int_{\Sone}h_K\dd\mu_V>0 .
\]
On the other hand, $\mu_u=\mu_{V_{r,c}}=r^{-2\gamma-1}\mu_V$ by \eqref{scaleflux}. Hence $r^{-2\gamma-1}=1$, that is, $r=1$, so that $\Om=c+K^\circ$ and $u=V(\cdot-c)$. \qed

\section{Proofs of the main results}\label{sec:proofs}

\begin{proof}[Proof of Theorem~\ref{thm:gs}]
This is Theorem~\ref{thm:general}. If $\pd\Om$ is of class $C^{3,\alpha}$, it is also Theorem~\ref{thm:smooth}.
\end{proof}

\begin{proof}[Proof of Theorem~\ref{thm:main}]
A ground state of $\Om$ exists by Lemma~\ref{lem:min}\,(a)--(c); it is a solution of \eqref{LE} by Lemma~\ref{lem:reg}\,(a). By Theorem~\ref{thm:gs} every solution is a ground state of $\Om$, and by Theorem~\ref{thm:known}\,(i) the ground state of $\Om$ is unique.
\end{proof}

\begin{proof}[Proof of Corollary~\ref{cor:convex}]
By Theorem~\ref{thm:gs} the solution $u$ is the ground state of $\Om$, so Theorem~\ref{thm:known}\,(ii) gives the positive definiteness of $D^2(u^{-a})$. A strictly convex function has convex sublevel sets and at most one critical point; the sublevel sets of $u^{-a}$ are the superlevel sets of $u$, the critical points of $u^{-a}$ are those of $u$, and $u$ has a maximum point.
\end{proof}

\appendix

\section{Morse index and nondegeneracy}\label{app:morse}

We prove Corollary~\ref{cor:morse}. For ground states on convex plane domains the two assertions are known; see \cite{Lin94} and \cite[Lemma~A and the proof of Theorem~4.5]{BF20}. We include a complete proof, which uses the same boundary identity. Let $\Om$ be a bounded convex domain with $\overline{B_r(0)}\subset\Om\subset B_R(0)$ and let $u$ be the solution of \eqref{LE}; by Theorem~\ref{thm:gs} it is a ground state. For $\phi\in H_0^1(\Om)$ let
\[
\mathcal Q(\phi)=\int_\Om|\nabla\phi|^2\dd x-p\int_\Om u^{p-1}\phi^2\dd x .
\]
The operator $L=-\Delta-p\,u^{p-1}$ with domain $H^2(\Om)\cap H_0^1(\Om)$ is self-adjoint in $L^2(\Om)$ with compact resolvent \cite[Theorem~3.2.1.2]{Gri85}. Let $\lambda_1<\lambda_2\le\dots$ be its eigenvalues and $e_1>0$ a first eigenfunction. Eigenfunctions belong to $H^2(\Om)\subset C^0(\overline\Om)$.

\begin{lemma}\label{lem:indexone}
$\lambda_1<0\le\lambda_2$.
\end{lemma}

\begin{proof}
Testing \eqref{LE} with $u$ gives $I:=\int|\nabla u|^2=\int u^m$, hence $\mathcal Q(u)=(1-p)\int u^{p+1}<0$ and $\lambda_1<0$. Let $\phi\in H_0^1(\Om)$ with $\int u^p\phi=0$, and let $N(t)=\int|\nabla(u+t\phi)|^2$, $M(t)=\int|u+t\phi|^m$. Then $N(0)=M(0)=I$,
\[
N'(0)=2\int\nabla u\cdot\nabla\phi=2\int u^p\phi=0,\qquad M'(0)=m\int u^{m-1}\phi=0,
\]
$N''(0)=2\int|\nabla\phi|^2$ and $M''(0)=m(m-1)\int u^{m-2}\phi^2$. Since $u$ is a ground state, $t\mapsto \cR_\Om(u+t\phi)=N(t)M(t)^{-2/m}$ has a minimum at $t=0$, so
\[
0\le\frac{\dd^2}{\dd t^2}\Big|_{t=0}\frac{N}{M^{2/m}}=\frac{N''(0)}{I^{2/m}}-\frac2m\,\frac{I\,M''(0)}{I^{2/m+1}}=\frac{2}{I^{2/m}}\Bigl(\int|\nabla\phi|^2-(m-1)\int u^{m-2}\phi^2\Bigr)=\frac{2\,\mathcal Q(\phi)}{I^{2/m}} .
\]
Thus $\mathcal Q\ge0$ on the hyperplane $\{\phi:\int u^p\phi=0\}$ of $H_0^1(\Om)$. If $\lambda_2<0$, the span of two eigenfunctions for $\lambda_1,\lambda_2$ would contain a nonzero $\phi$ in this hyperplane, with $\mathcal Q(\phi)<0$.
\end{proof}

It remains to show that $0$ is not an eigenvalue. \emph{From now on we argue by contradiction: let $\phi\in H^2(\Om)\cap H_0^1(\Om)$, $\phi\ne0$, with $L\phi=0$.} By Lemma~\ref{lem:indexone}, $\lambda_2=0$.

\begin{lemma}[Two nodal domains]\label{lem:nodal}
The open sets $\Om_+=\{\phi>0\}$ and $\Om_-=\{\phi<0\}$ are nonempty and connected.
\end{lemma}

\begin{proof}
Since $\int\phi\,e_1=0$ and $e_1>0$, both sets are nonempty. Let $\mathcal D$ be a connected component of $\{\phi\ne0\}$ and $\psi_{\mathcal D}=\phi\,\mathbf 1_{\mathcal D}$. For $\eps>0$ the function $\mathrm{sign}(\phi)(|\phi|-\eps)_+\mathbf 1_{\mathcal D}$ coincides near every point of $\Om$ with $\mathrm{sign}(\phi)(|\phi|-\eps)_+$ or with $0$, because $\phi$ is continuous and vanishes on $\Om\cap\pd\mathcal D$; hence it belongs to $H_0^1(\Om)$, and letting $\eps\to0$ we get $\psi_{\mathcal D}\in H_0^1(\Om)$ with $\nabla\psi_{\mathcal D}=\mathbf 1_{\mathcal D}\nabla\phi$. Testing $L\phi=0$ with $\psi_{\mathcal D}$ gives $\mathcal Q(\psi_{\mathcal D})=\int\nabla\phi\cdot\nabla\psi_{\mathcal D}-p\int u^{p-1}\phi\,\psi_{\mathcal D}=0$. Suppose $\{\phi\ne0\}$ had three components $\mathcal D_1,\mathcal D_2,\mathcal D_3$. Choose $(c_1,c_2)\ne0$ such that $\psi=c_1\psi_{\mathcal D_1}+c_2\psi_{\mathcal D_2}$ satisfies $\int\psi\,e_1=0$. Then $\psi\ne0$ and $\mathcal Q(\psi)=c_1^2\mathcal Q(\psi_{\mathcal D_1})+c_2^2\mathcal Q(\psi_{\mathcal D_2})=0=\lambda_2\|\psi\|_2^2$. So $\psi$ minimizes $\mathcal Q/\|\cdot\|_2^2$ on the orthogonal complement of $e_1$, and therefore $L\psi=0$. But $\psi$ vanishes on the open set $\mathcal D_3$, so $\psi\equiv0$ by unique continuation \cite{Aro57}; a contradiction.
\end{proof}

\subsection*{Boundary traces}

Let $x(\vartheta)=R(\vartheta)e(\vartheta)$ be the polar parametrization \eqref{polar} of $\pd\Om$, and $\nu(\vartheta)$ the outward normal at $x(\vartheta)$, defined for a.e.\ $\vartheta$; then $x\cdot\nu\ge r$ and $e\cdot\nu=x\cdot\nu/R(\vartheta)\ge r/R$ (Lemma~\ref{lem:polar}). Recall \eqref{tracegrad}: for $w\in H^2(\Om)\cap H_0^1(\Om)$ the trace of $\nabla w$ on $\pd\Om$ is $(\pd_\nu w)\nu$, with $\pd_\nu w\in L^2(\pd\Om)$.

\begin{lemma}\label{lem:slices}
\begin{enumerate}[label=\textup{(\alph*)},leftmargin=*]
\item Let $w\in H^2(\Om)\cap H_0^1(\Om)$. For a.e.\ $\vartheta$, the function $f_\vartheta(\sigma)=w\bigl((R(\vartheta)-\sigma)e(\vartheta)\bigr)$ is of class $C^1$ on $[0,r/2)$, with
\[
f_\vartheta(0)=0,\qquad f_\vartheta'(0)=-\pd_\nu w(x(\vartheta))\,\bigl(e(\vartheta)\cdot\nu(\vartheta)\bigr).
\]
\item $\pd_\nu u<0$ a.e.\ on $\pd\Om$.
\item $\pd_\nu\phi$ does not vanish a.e.\ on any open arc of $\pd\Om$.
\end{enumerate}
\end{lemma}

\begin{proof}
(a) The map $\Theta(\sigma,\vartheta)=(R(\vartheta)-\sigma)e(\vartheta)$ is bi-Lipschitz from $(0,r/2)\times\T$ onto a neighbourhood of $\pd\Om$ in $\Om$: it is Lipschitz with $|\det D\Theta|=R-\sigma\ge r/2$, and its inverse $y\mapsto(R(\arg y)-|y|,\arg y)$ is Lipschitz because $R$ is Lipschitz and $|y|\ge r/2$ on the image. Hence $\tilde w=w\circ\Theta$ and $\tilde g=(\nabla w\cdot e)\circ\Theta$ belong to $H^1((0,r/2)\times\T)$, and $\pd_\sigma\tilde w=-\tilde g$. By the characterization of Sobolev functions on lines \cite[Chapter~4]{EG15}, for a.e.\ $\vartheta$ the functions $\tilde w(\cdot,\vartheta)$ and $\tilde g(\cdot,\vartheta)$ are absolutely continuous on $[0,r/2)$, $\pd_\sigma\tilde w(\cdot,\vartheta)=-\tilde g(\cdot,\vartheta)$, and their values at $\sigma=0$ are the traces of $w$ and of $\nabla w\cdot e$ at $x(\vartheta)$. The trace of $w$ is $0$, and that of $\nabla w\cdot e$ is $\pd_\nu w\,(\nu\cdot e)$.

(b) By (a) for $w=u$: $f_\vartheta\ge0$ and $f_\vartheta(0)=0$, so $f_\vartheta'(0)\ge0$ and $\pd_\nu u\le0$ a.e. To prove strictness we use that for a.e.\ $\vartheta$ there is a disc $B_\rho(c_0)\subset\Om$ with $x(\vartheta)\in\pd B_\rho(c_0)$. Indeed, $\pd\Om$ is a finite union of graphs $\{y\,e_*^\perp+\mathfrak b(y)e_*\}$ of concave functions $\mathfrak b$, with $\Om$ below the graph. The derivative $\mathfrak b'$ is monotone, hence differentiable a.e.; at such a point $y_0$, integrating $\mathfrak b'(y)=\mathfrak b'(y_0)+\mathfrak b''(y_0)(y-y_0)+o(|y-y_0|)$ gives $\mathfrak b(y)\ge\mathfrak b(y_0)+\mathfrak b'(y_0)(y-y_0)-C_0(y-y_0)^2$ near $y_0$, with $C_0=|\mathfrak b''(y_0)|/2+1$. The region below this parabola is contained in $\Om$ near the boundary point and contains a disc tangent to the parabola at that point.

Let $\vartheta$ be such that (a) holds for $w=u$, $\nu(\vartheta)$ is unique and such a disc exists; then $x(\vartheta)-c_0=\rho\,\nu(\vartheta)$. Let $m_0=\min_{\pd B_{\rho/2}(c_0)}u>0$. The function $h(x)=\frac{m_0}{\log2}\log\frac{\rho}{|x-c_0|}$ is harmonic in $B_\rho(c_0)\setminus\overline{B_{\rho/2}(c_0)}$, equals $m_0\le u$ on the inner circle and $0\le u$ on the outer circle. As $u$ is superharmonic, $u\ge h\ge\frac{m_0}{\rho\log2}(\rho-|x-c_0|)$ in this annulus. With $e=e(\vartheta)$, $\nu=\nu(\vartheta)$ and $0<\sigma\le\rho\,(e\cdot\nu)$,
\[
|x(\vartheta)-\sigma e-c_0|^2=\rho^2-2\rho\sigma(e\cdot\nu)+\sigma^2\le\Bigl(\rho-\frac{\sigma(e\cdot\nu)}2\Bigr)^2,
\]
hence $f_\vartheta(\sigma)\ge\frac{m_0(e\cdot\nu)}{2\rho\log2}\,\sigma$ for small $\sigma>0$, so $f_\vartheta'(0)>0$ and $\pd_\nu u(x(\vartheta))<0$.

(c) Suppose $\pd_\nu\phi=0$ a.e.\ on an open arc $\mathcal I\subset\pd\Om$. Let $B$ be a disc centred on $\mathcal I$ with $B\cap\pd\Om\subset\mathcal I$, and $\tilde\phi=\phi$ in $B\cap\Om$, $\tilde\phi=0$ in $B\setminus\Om$. Then $\tilde\phi\in H^1(B)$, and for $\psi\in C_c^\infty(B)$ Green's formula in $B\cap\Om$ gives
\[
\int_B\nabla\tilde\phi\cdot\nabla\psi=\int_{B\cap\Om}(-\Delta\phi)\psi+\int_{B\cap\pd\Om}(\pd_\nu\phi)\psi\dd s=\int_B\tilde c\,\tilde\phi\,\psi,\qquad\tilde c=p\,u^{p-1}\mathbf 1_\Om\in L^\infty(B).
\]
So $\tilde\phi\in H^2_{\mathrm{loc}}(B)$ solves $-\Delta\tilde\phi=\tilde c\,\tilde\phi$ and vanishes on the open set $B\setminus\overline\Om$. By unique continuation \cite{Aro57}, $\tilde\phi\equiv0$ in $B$, and then $\phi\equiv0$ in $\Om$; a contradiction.
\end{proof}

\subsection*{Moment identities}

Define on $\pd\Om$, almost everywhere,
\begin{equation}\label{rhoz}
\varrho(x)=(x\cdot\nu)\,(\pd_\nu u)\,(\pd_\nu\phi),\qquad z(x)=\frac{\nu(x)}{x\cdot\nu(x)} .
\end{equation}
Then $\varrho\in L^2(\pd\Om)$ and $|z|\le1/r$.

\begin{lemma}\label{lem:moments}
\begin{enumerate}[label=\textup{(\alph*)},leftmargin=*]
\item $\displaystyle\int_{\pd\Om}\varrho\dd s=0$ and $\displaystyle\int_{\pd\Om}z\,\varrho\dd s=0$.
\item $\int_{\mathcal I}|\varrho|\dd s>0$ for every open arc $\mathcal I\subset\pd\Om$.
\end{enumerate}
\end{lemma}

\begin{proof}
(a) Let $\alpha\in\R$, $\beta\in\R^2$ and $Z=(\alpha x+\beta)\cdot\nabla u+\alpha\gamma\,u$. Then $Z\in H^1(\Om)\cap C^\infty(\Om)$. In $\Om$ we have $L(\pd_iu)=0$, $L(x\cdot\nabla u)=-2\Delta u-x\cdot\nabla\Delta u-p\,u^{p-1}x\cdot\nabla u=2u^p$ and $L(\gamma u)=\gamma(1-p)u^p=-2u^p$; hence $LZ=0$. Integrating by parts against $\psi\in C_c^\infty(\Om)$ and using density, $\int\nabla Z\cdot\nabla\psi=p\int u^{p-1}Z\psi$ for all $\psi\in H_0^1(\Om)$, in particular for $\psi=\phi$. On the other hand, Green's formula for $\phi\in H^2(\Om)$ and $Z\in H^1(\Om)$ gives
\[
\int_\Om\nabla\phi\cdot\nabla Z\dd x=\int_\Om(-\Delta\phi)Z\dd x+\int_{\pd\Om}(\pd_\nu\phi)\,Z\dd s=p\int_\Om u^{p-1}\phi\,Z\dd x+\int_{\pd\Om}(\pd_\nu\phi)\,Z\dd s .
\]
Therefore $\int_{\pd\Om}(\pd_\nu\phi)\,Z\dd s=0$. On $\pd\Om$, $u=0$ and $\nabla u=(\pd_\nu u)\nu$, so $Z=((\alpha x+\beta)\cdot\nu)\,\pd_\nu u=(\alpha+\beta\cdot z)(x\cdot\nu)\,\pd_\nu u$, and
\[
\int_{\pd\Om}(\alpha+\beta\cdot z)\,\varrho\dd s=0\qquad\text{for all }\alpha\in\R,\ \beta\in\R^2 .
\]

(b) follows from $x\cdot\nu\ge r$ and Lemma~\ref{lem:slices}\,(b),(c).
\end{proof}

\subsection*{Separation of the signs}

\begin{lemma}\label{lem:separation}
There are two distinct points $\mathbf a,\mathbf b\in\pd\Om$ such that $\varrho\ge0$ a.e.\ on the open arc from $\mathbf a$ to $\mathbf b$ (counterclockwise) and $\varrho\le0$ a.e.\ on the open arc from $\mathbf b$ to $\mathbf a$.
\end{lemma}

\begin{proof}
Let $\mathcal G\subset\T$ be the set of $\vartheta$ for which $\nu(\vartheta)$ is unique, Lemma~\ref{lem:slices}\,(a) holds for $w=\phi$, and $\pd_\nu u(x(\vartheta))<0$; its complement has measure zero. Let $\vartheta\in\mathcal G$ with $\varrho(x(\vartheta))\ne0$. By \eqref{rhoz} the sign of $\varrho(x(\vartheta))$ is the sign of $-\pd_\nu\phi(x(\vartheta))$, which by Lemma~\ref{lem:slices}\,(a) is the sign of $f_\vartheta'(0)$. Hence there is $\sigma_\vartheta>0$ such that
\begin{equation}\label{inwardseg}
\bigl\{x(\vartheta)-\sigma e(\vartheta):\ 0<\sigma<\sigma_\vartheta\bigr\}\subset\Om_+\ \text{ if }\varrho(x(\vartheta))>0,\qquad\subset\Om_-\ \text{ if }\varrho(x(\vartheta))<0 .
\end{equation}

\emph{No alternation.} There are no $\vartheta_1<\vartheta_2<\vartheta_3<\vartheta_4<\vartheta_1+2\pi$ in $\mathcal G$ with $\varrho(x(\vartheta_1)),\varrho(x(\vartheta_3))>0$ and $\varrho(x(\vartheta_2)),\varrho(x(\vartheta_4))<0$. Indeed, by \eqref{inwardseg} and Lemma~\ref{lem:nodal}, the points $x(\vartheta_1),x(\vartheta_3)$ could be joined by a simple arc $c_+$ contained in $\Om_+$ except for its endpoints, and $x(\vartheta_2),x(\vartheta_4)$ by a simple arc $c_-$ contained in $\Om_-$ except for its endpoints. These arcs are disjoint. But $c_+$ is a crosscut of the Jordan domain $\Om$; it separates $\Om$ into two domains, each of which has only one of the two boundary arcs between $x(\vartheta_1)$ and $x(\vartheta_3)$ in its closure \cite[Section~2.4]{Pom92}. Since $x(\vartheta_2)$ and $x(\vartheta_4)$ lie on different arcs, $c_-$ must meet $c_+$; a contradiction.

\emph{The two points.} Let $\mathcal G_\pm=\{\vartheta\in\mathcal G:\ \pm\varrho(x(\vartheta))>0\}$. By Lemma~\ref{lem:moments}, $\int\varrho\dd s=0$ and $\varrho\not\equiv0$, so both sets have positive measure. Fix $\vartheta_*\in\mathcal G_-$ and let
\[
\vartheta_a=\inf\bigl(\mathcal G_+\cap(\vartheta_*,\vartheta_*+2\pi)\bigr),\qquad\vartheta_b=\sup\bigl(\mathcal G_+\cap(\vartheta_*,\vartheta_*+2\pi)\bigr).
\]
If some $\vartheta'\in\mathcal G_-$ satisfied $\vartheta_a<\vartheta'<\vartheta_b$, there would be $\vartheta''\in\mathcal G_+\cap[\vartheta_a,\vartheta')$ and $\vartheta'''\in\mathcal G_+\cap(\vartheta',\vartheta_b]$, and $\vartheta''<\vartheta'<\vartheta'''<\vartheta_*+2\pi$ would be an alternation. Hence $\varrho\ge0$ a.e.\ on $x((\vartheta_a,\vartheta_b))$, and $\varrho\le0$ a.e.\ on the complementary arc, which contains no point of $\mathcal G_+$. As $\mathcal G_+$ and $\mathcal G_-$ have positive measure, $\vartheta_a<\vartheta_b<\vartheta_a+2\pi$. Take $\mathbf a=x(\vartheta_a)$ and $\mathbf b=x(\vartheta_b)$.
\end{proof}

\subsection*{Conclusion}

\begin{proof}[Proof of Corollary~\ref{cor:morse}]
By Lemma~\ref{lem:indexone} it remains to exclude the function $\phi$ fixed above. Let $h=h_{\overline\Om}\ge r$ be the support function of $\overline\Om$ and
\[
\zeta(\theta)=\frac{n(\theta)}{h(\theta)},\qquad K^*=\{z\in\R^2:\ z\cdot x\le1\ \text{ for all }x\in\overline\Om\}.
\]
$K^*$ is a convex body with $0$ in its interior, and $\theta\mapsto\zeta(\theta)$ parametrizes $\pd K^*$ counterclockwise, since $1/h$ is the radial function of $K^*$. If $x\in\pd\Om$ has the unique normal $n(\theta)$, then $x\cdot\nu(x)=h(\theta)$ and $z(x)=\zeta(\theta)$.

\emph{Step 1: an affine function.} Let $\mathbf a,\mathbf b$ be as in Lemma~\ref{lem:separation}. The normal angle is nondecreasing along $\pd\Om$. Hence there are $\theta_1\le\theta_2\le\theta_1+2\pi$ such that the points of the arc from $\mathbf a$ to $\mathbf b$ with a unique normal have normal angles in $[\theta_1,\theta_2]$, and those of the arc from $\mathbf b$ to $\mathbf a$ have normal angles in $[\theta_2,\theta_1+2\pi]$. We claim that there are $(\alpha,\beta)\in\R\times\R^2$, not both zero, such that $\Lambda(z)=\alpha+\beta\cdot z$ satisfies
\begin{equation}\label{Lambdasign}
\Lambda(z(x))\,\varrho(x)\ge0\qquad\text{for a.e.\ }x\in\pd\Om .
\end{equation}

\emph{Case $\theta_1<\theta_2<\theta_1+2\pi$.} Then $\zeta(\theta_1)\ne\zeta(\theta_2)$. The line through these two points of the convex curve $\pd K^*$ separates its two arcs $\zeta([\theta_1,\theta_2])$ and $\zeta([\theta_2,\theta_1+2\pi])$. Let $\Lambda$ be an affine function vanishing on this line, nonnegative on the first arc and nonpositive on the second.

\emph{Case $\theta_2=\theta_1$ or $\theta_2=\theta_1+2\pi$.} Choose $x_0\in\pd\Om$ with $x_0\cdot n(\theta_1)=h(\theta_1)$ and let $\Lambda_0(z)=1-z\cdot x_0$. Then $\Lambda_0\ge0$ on $K^*$ and $\Lambda_0(\zeta(\theta_1))=0$. If $\theta_2=\theta_1$, then $\Lambda_0(z(x))=0$ on the arc from $\mathbf a$ to $\mathbf b$, and $\Lambda=-\Lambda_0$ satisfies \eqref{Lambdasign}; if $\theta_2=\theta_1+2\pi$, then $\Lambda_0(z(x))=0$ on the arc from $\mathbf b$ to $\mathbf a$, and $\Lambda=\Lambda_0$ satisfies \eqref{Lambdasign}.

\emph{Step 2: contradiction.} Lemma~\ref{lem:moments}\,(a) gives $\int_{\pd\Om}\Lambda(z)\,\varrho\dd s=0$. Together with \eqref{Lambdasign}, the product $\Lambda(z(x))\,\varrho(x)$ vanishes for a.e.\ $x\in\pd\Om$. By \eqref{rhoz},
\[
\Lambda(z(x))\,(x\cdot\nu(x))=(\alpha x+\beta)\cdot\nu(x).
\]
This function does not vanish a.e.\ on $\pd\Om$: otherwise the divergence theorem would give
\[
0=\int_{\pd\Om}(\alpha x+\beta)\cdot\nu\dd s=2\alpha|\Om|,\qquad\text{and then}\qquad0=\int_{\pd\Om}(\beta\cdot x)(\beta\cdot\nu)\dd s=|\beta|^2|\Om| ,
\]
so $\alpha=0$ and $\beta=0$. Hence there is a point $x_0\in\pd\Om$ with a unique normal and $(\alpha x_0+\beta)\cdot\nu(x_0)\ne0$. Normals at nearby points converge to $\nu(x_0)$, so there is an open arc $\mathcal I\ni x_0$ on which $|\Lambda(z(x))|\ge c>0$ a.e. Then $\varrho=0$ a.e.\ on $\mathcal I$, which contradicts Lemma~\ref{lem:moments}\,(b). Therefore $0$ is not an eigenvalue of $L$.
\end{proof}

\end{document}